\documentclass[11pt,letterpaper]{amsart}

\usepackage{amssymb, amsmath, amsfonts, latexsym}
\usepackage{enumerate}
\usepackage{enumitem}

\usepackage{color}
\usepackage{diagbox}
\newtheorem{thm}{Theorem}[]
\newtheorem{lem}{Lemma}[section]

\newtheorem{prop}{Proposition}[section]

\newtheorem{rmk}{Remark}[section]
\newtheorem{corollary}{Corollary}
\theoremstyle{definition}

\newtheorem{claim}{Claim}
\usepackage{graphicx}
\usepackage{subcaption}
\numberwithin{equation}{section} \theoremstyle{remark}

\title[Dynamics and noise sensitivity of the spectral radius]{Dynamics and noise sensitivity of the spectral radius of the complex Ginibre ensemble}

\author{Y\MakeLowercase{utao} M\MakeLowercase{a} and X\MakeLowercase{ujia} M\MakeLowercase{eng}}
\address{School of Mathematical Sciences $\&$ Laboratory  of Mathematics and Complex Systems of Ministry of Education, Beijing Normal University, 100875 Beijing, China.}
\thanks{The research of Yutao Ma was supported in part by NSFC 12571149 and 985 Projects.}
\email{mayt@bnu.edu.cn, 202321130122@mail.bnu.edu.cn}
	
\begin{document}

		\begin{abstract}
				We study the spectral radius of the normalized complex Ginibre ensemble
			evolving under stochastic matrix dynamics. Let $(\boldsymbol{X}_n(t))_{t\ge0}$ be the
			stationary matrix Ornstein--Uhlenbeck process defined by
			$d\boldsymbol{X}_n(t)=n^{-1/2}d\boldsymbol{B}_n(t)-\frac12 \boldsymbol{X}_n(t)\,dt$, where $\boldsymbol{B}_n$ is an $n\times n$
			matrix of independent standard complex Brownian motions and the entries of
			$\boldsymbol{X}_n(0)$ are independent $ N_{\mathbb C}(0,1/n)$ random variables, and
			let $\lambda_1(t),\dots,\lambda_n(t)$ denote the eigenvalues of $\boldsymbol{X}_n(t)$.
			Consider the rescaled spectral-radius process
			$\mathcal R_n(s)=\max_{1\le i\le n}\bigl(|\lambda_i(s/\omega_n)|-a_n\bigr)/b_n$, where
			$a_n$ and $b_n$ are the centering and scaling of the static Gumbel limit and
			where $\omega_n=\sqrt{n\gamma_n}$ with
			$\gamma_n=\log n-2\log\log n-\log(2\pi)$; the time contraction by $\omega_n$
			is the scale on which the extremal eigenvalues undergo nontrivial motion.
				
				 We
				prove that for every fixed $T>0$, the process $(R_n(s))_{0\le s\le T}$
				converges in distribution in $C([0,T])$ to a Brown--Resnick type max-stable
				process $M(s)=\sup_{j\ge1}\{u_j+\sqrt2\,W_j(s)-s\}$, where
				$\sum_j\delta_{u_j}$ is a Poisson point process with intensity $e^{-u}du$ and
				$(W_j)_{j\ge1}$ are independent standard Brownian motions. This identifies
				the limit of the entire rescaled spectral-radius path and yields, in
				particular, an explicit Gumbel limit for the supremum of the spectral radius
				over finite time windows. As an application, we determine the sensitivity of
				the spectral radius to independent Gaussian perturbations: adding an
				independent noise of strength $\varepsilon_n$, the rescaled spectral radii
				before and after the perturbation are asymptotically identical for
				$\varepsilon_n\ll(n\log n)^{-1/4}$ and asymptotically independent for
				$\varepsilon_n\gg(n\log n)^{-1/4}$, while at the critical scale
				$\varepsilon_n\sim\sqrt{\tau}(n\log n)^{-1/4}$ their joint law converges to an
				explicit max-stable family $J_\tau$ interpolating continuously between
				complete dependence and independence.
				
				 The proof combines Poisson point process
				convergence at the spectral edge, sharp eigenvector-overlap estimates, and a
				martingale functional central limit theorem for the rescaled radial
				trajectories.
				\end{abstract}
		\maketitle
		
		\textbf{Keywords}:  complex Ginibre ensemble, spectral radius, matrix
			Ornstein--Uhlenbeck process, Brown--Resnick process,
			noise sensitivity
		
		\textbf{Mathematics Subject Classification (2020):} 60B20, 60G70, 60G55, 60F17
\section{Introduction}
\label{sec:introduction}

% Introduction/literature-review passage; paste into an existing LaTeX manuscript.
% Requires amsmath; citation keys are defined in the companion standalone file.

The spectral edge of Hermitian random matrices provides a classical paradigm
for both static and dynamical extreme-value limits. At a fixed time, the
suitably rescaled top eigenvalues of the Gaussian unitary ensemble converge
to the Airy point process, with the largest eigenvalue governed by the
Tracy--Widom distribution. For Dyson-type matrix dynamics, Adler and van
Moerbeke derived explicit equations for the joint distributions of the
Dyson, Airy and Sine processes at finitely many times
\cite{AdlerVanMoerbeke05}, and Ferrari's lecture notes describe the
extended determinantal structure underlying these finite-dimensional laws
\cite{Ferrari13}. This finite-dimensional picture was subsequently
strengthened to path-space convergence: Corwin and Hammond established the
Brownian Gibbs property and uniform-on-compact convergence to the Airy line
ensemble in the nonintersecting Brownian bridge formulation
\cite{CorwinHammond14}. In the Dyson Brownian motion scaling, for every
fixed $k$ and every compact interval $[c,d]$, the first $k$ edge-rescaled
lines restricted to $[c,d]$ converge in distribution, in the uniform
topology, to the corresponding lines of the parabolic Airy line ensemble
\cite{CorwinHammond14,DauvergneVirag21}. In particular, after the
corresponding parabolic shift, the rescaled largest-eigenvalue process
converges uniformly on compact time intervals to the
$\operatorname{Airy}_2$ process.

The situation is different for non-Hermitian random matrices, whose spectra
are genuinely two-dimensional and whose extremal eigenvalues are selected
by modulus rather than by a real ordering. For the complex Ginibre
ensemble, Rider proved that the spectral radius converges, after suitable
centering and scaling, to the Gumbel distribution \cite{Rider2003}.
Cipolloni, Erd\H{o}s, and Xu subsequently established the universality of
extremal eigenvalue statistics for broad classes of non-Hermitian random
matrices and proved convergence of the rescaled extremal eigenvalues to a
Poisson point process \cite{CipolloniErdosXu2023}. These results determine
the static extremal structure at the circular spectral edge. They do not,
however, describe the evolution of extremal eigenvalues under stochastic
matrix dynamics or provide a path-space limit for the spectral-radius
process. The purpose of the present paper is to establish such a functional
limit for the stationary complex Ginibre Ornstein--Uhlenbeck flow and to
identify the resulting non-Hermitian counterpart of the Airy-type dynamical
edge limit.

We consider the stationary complex Ginibre Ornstein--Uhlenbeck matrix process $(\boldsymbol{X}_n(t))_{t\ge0}$ defined by
\begin{equation}\label{eq:OU}
	d\boldsymbol{X}_n(t)=\frac{1}{\sqrt n}\,d\boldsymbol{B}_n(t)-\frac12 \boldsymbol{X}_n(t)\,dt,\qquad t\ge0,
\end{equation}
where $\boldsymbol{B}_n(t)=(B_{ij}(t))_{1\le i,j\le n}$ is a matrix of independent complex Brownian motions. The initial matrix $\boldsymbol{X}_n(0)$ follows the normalized complex Ginibre distribution, i.e.\ its entries are independent $N_{\mathbb C}(0, 1/n)$ random variables, and is independent of $\boldsymbol{B}_n$. Under this normalization, the complex Ginibre distribution is stationary for the dynamics \eqref{eq:OU}. Thus, for every fixed $t\ge0,$ the matrix $\boldsymbol{X}_n(t)$ has the same law as $\boldsymbol{X}_n(0)$.

We denote by $\lambda_1(t),\dots,\lambda_n(t)$ the eigenvalues of $\boldsymbol{X}_n(t)$ and define the spectral radius
\[
\rho(\boldsymbol{X}_n(t))=\max_{1\le i\le n}|\lambda_i(t)|.
\]
Although the eigenvalue distribution is invariant at each fixed time, the
eigenvalues at different times are not independent. Stationarity only
identifies the one-time marginal distributions, while the spectral radius
retains non-trivial two-time dependence on the time scale considered here.
A key difficulty comes from the non-orthogonality of eigenvectors in non-Hermitian matrices, which can make the eigenvalues highly sensitive to small perturbations of the matrix. The eigenvalue dynamics are driven by local
martingales whose quadratic covariations are determined by eigenvector
overlaps. Diagonal overlaps are the squared eigenvalue condition numbers
and measure the sensitivity of the corresponding eigenvalues to matrix
perturbations, while off-diagonal overlaps govern correlations between the
random fluctuations of distinct eigenvalues
\cite{BourgadeDubach2020, ChalkerMehlig1998}. Consequently, the martingale
fluctuations of distinct extremal eigenvalues cannot be assumed to be
independent at finite $n$. Independence of the Brownian motions in the
limiting process is obtained only after showing that diagonal overlaps
provide the correct local variance scale and that the cross-variations
generated by off-diagonal overlaps vanish at the spectral edge.

To describe the limiting dynamics, introduce
\[
\gamma_n=\log n-2\log\log n-\log(2\pi),
\qquad
\omega_n=\sqrt{n\gamma_n},
\]
and
\[
a_n=1+\sqrt{\frac{\gamma_n}{4n}},
\qquad
b_n=\frac{1}{2\omega_n}.
\]
The centering $a_n$ and the spatial scale $b_n$ are those of the static
Gumbel limit, while contraction by $\omega_n$ gives the time scale on
which the extremal eigenvalues undergo non-trivial motion. For $s\ge0$,
define
\[
\xi_{i,n}(s)
=
\frac{|\lambda_i(s/\omega_n)|-a_n}{b_n},
\qquad
\mathcal R_n(s)=\max_{1\le i\le n}\xi_{i,n}(s).
\]
Our first main result identifies the functional scaling limit of the
rescaled spectral-radius process.
\begin{thm}\label{th:dynamic}
	Let $\mathcal N=\sum_{j\ge1}\delta_{u_j}$
	be a Poisson point process on $\mathbb R$ with intensity measure
	$e^{-u}\,du.$
	Let $(W_j)_{j\ge1}$ be independent standard real Brownian motions,
	independent of $\mathcal N$, and define
	\[
	M_i(s)=u_i+\sqrt2 W_i(s)-s,\qquad M(s)=\sup_{i\ge1}M_i(s),
	\qquad s\ge0.
	\]
	Then, for every fixed $T>0$,
	\[
	\bigl(\mathcal R_n(s)\bigr)_{0\le s\le T}
	\Rightarrow
	\bigl(M(s)\bigr)_{0\le s\le T}
	\]
	in $C([0,T],\mathbb R)$. Here, \(\Rightarrow\) denotes weak convergence in \(C([0,T],\mathbb R)\) equipped with the uniform norm.
\end{thm}
The process $M(t)$ is the Brown--Resnick max-stable process arising
from the classical Poissonian construction driven by centered Gaussian
processes with stationary increments
\cite{Kabluchko2009}. The Brownian case of this construction goes back
to Brown and Resnick \cite{BrownResnick1977}: taking the Gaussian marks
to be $\sqrt2 W_j$, where $(W_j)_{j\ge1}$ are independent standard
Brownian motions, gives $M(t)$, since
$\frac12\operatorname{Var}(\sqrt2 W_j(s))=s$. In the present
setting, the Poissonian marks encode the limiting static extremal
point process, while the independent Brownian marks describe the temporal
fluctuations of the extremal particles. Taking $s=0$ gives
\[
M(0)=\sup_{j\ge1}u_j,
\]
which has the standard Gumbel distribution. Thus, Theorem~1 reduces at $t=0$
to the well- known Gumbel limit for the spectral radius.

 Theorem~1  identifies the limit of the entire
 rescaled spectral-radius path, rather than only its marginal
 distribution at a fixed time. Consequently, it yields the joint limits
 at any finite collection of times as well as limits of continuous path
 functionals. In particular, applying the continuous mapping theorem to
 the supremum functional on $C([0,T],\mathbb R)$ gives the following
 finite-time-window limit.
 
 \begin{corollary}\label{cor:finite-time-supremum}
	For every fixed $T>0$,
	\[
	\sup_{0\le s\le T}\mathcal R_n(s)-\log c_T
	\Longrightarrow \Lambda,
	\]
	where $\Lambda$ has the standard Gumbel distribution,
	\[
	\mathbb P(\Lambda\le x)=e^{-e^{-x}},
	\qquad x\in\mathbb R,
	\]
	and
	\[
	c_T
	=
	(T+2)\,\Phi(\sqrt{T/2})
	+\sqrt{\frac{T}{\pi}}\,e^{-T/4}.
	\]
	Here $\Phi$ denotes the standard normal distribution function.
\end{corollary}
Next we present the sensitivity of the spectral radius to an independent Gaussian perturbation, which is a byproduct of Theorem~\ref{th:dynamic}. Let $A_n$ and $Q_n$ be independent random matrices, both distributed
according to the normalized complex Ginibre law. For $0\le\varepsilon_n\le1$, define the perturbed matrix
\[
{\boldsymbol Y}_n=\sqrt{1-\varepsilon_n^2}\, {\boldsymbol A}_n+\varepsilon_n {\boldsymbol Q}_n,
\]
and the corresponding rescaled spectral radii
\[
U_n=\frac{\rho({\boldsymbol A}_n)-a_n}{b_n},
\qquad
V_n=\frac{\rho({\boldsymbol Y}_n)-a_n}{b_n}.
\]
The parameter $\varepsilon_n$ measures the strength of the independent
noise added to the original matrix. 

This perturbation problem has a natural interpretation in terms of the
stability of discrete-time linear systems. For the system
\[
x_{k+1}={\boldsymbol A}_n x_k,
\qquad x_k\in\mathbb C^n,
\]
the zero solution is asymptotically stable if and only if
\[
\rho({\boldsymbol A}_n)<1.
\]
Since the spectral radius of the normalized complex Ginibre ensemble
approaches the unit circle \cite{Rider2003}, its extremal fluctuations
describe the distance of such a system from the stability boundary.
Comparing $U_n$ and $V_n$ therefore asks whether this information is
preserved under an independent Gaussian perturbation. When the
perturbation is sufficiently weak, the extremal eigenvalues of ${\boldsymbol Y}_n$
should remain governed by those of ${\boldsymbol A}_n$; when it is sufficiently strong,
the spectral radius should be regenerated by the independent noise. The
critical perturbation scale identifies where this transition occurs and
how much dependence remains between the original and perturbed stability
margins.

This perturbation problem can be transformed exactly into a two-time
extremal problem for the OU dynamics. Indeed, the OU transition formula
gives
\[
\bigl({\boldsymbol X}_n(0), {\boldsymbol X}_n(t)\bigr)
\overset{d}{=}
\left(
{\boldsymbol A}_n,\,
e^{-t/2}{\boldsymbol A}_n+\sqrt{1-e^{-t}}\,{\boldsymbol Q}_n
\right).
\]
Hence, for $0\le\varepsilon_n<1$, setting
\[
t_n=-\log(1-\varepsilon_n^2)
\]
yields
\[
({\boldsymbol A}_n, {\boldsymbol Y}_n)
\overset{d}{=}
\bigl({\boldsymbol X}_n(0), {\boldsymbol X}_n(t_n)\bigr)  \quad\text{and}\quad  (U_n, V_n)\overset{d}{=}(\mathcal{R}_n(0), \mathcal{R}_n(\omega_nt_n)).
\]
The noise sensitivity of the spectral radius is thus the two-time behavior
of the rescaled spectral-radius process, which is read off from
Theorem~\ref{th:dynamic}.
On the time scale of Theorem~1, the separation between 
these two times is
\[
s_n:=\omega_n t_n=-\omega_n\log(1-\varepsilon_n^2).
\]
For $\varepsilon_n\to 0$, we have
\[
s_n=\varepsilon_n^2\sqrt{n\log n}\,(1+o(1)).
\]
Consequently, the critical scale of the perturbation 
strength is
\[
\varepsilon_n\asymp(n\log n)^{-1/4}.
\]

\begin{thm}\label{th:noise}
	Let $U_n$ and $V_n$ be as defined above. Then the following three regimes
	hold.
	\begin{enumerate}[label=(\roman*)]
		\item  If
		$\varepsilon_n\ll(n\log n)^{-1/4}$, then
		\[
		V_n-U_n\xrightarrow{\mathbb P}0,
		\qquad
		(U_n,V_n)\Rightarrow(\Lambda,\Lambda).
		\]
		
		\item  If
		$\varepsilon_n\sim\sqrt{\tau}\,(n\log n)^{-1/4}$ for some fixed
		$\tau\in(0,\infty)$, then, for all $x,y\in\mathbb R$,
		\begin{equation}\label{eq:H}
			\mathbb P(U_n\le x,V_n\le y)
			\longrightarrow J_\tau(x,y)
			:=
			\exp\!\left\{
			-e^{-x}\Phi\!\left(\tfrac{y-x+\tau}{\sqrt{2\tau}}\right)
			-e^{-y}\Phi\!\left(\tfrac{x-y+\tau}{\sqrt{2\tau}}\right)
			\right\},
		\end{equation}
		where $\Phi$ denotes the standard normal distribution function.
		
		\item  If
		$(n\log n)^{-1/4}\ll\varepsilon_n<1$, then
		\[
		(U_n,V_n)\Rightarrow(\Lambda_1,\Lambda_2),
		\]
		where $\Lambda_1$ and $\Lambda_2$ are independent copies of $\Lambda$.
	\end{enumerate}
\end{thm}
The critical limiting joint distributions $J_\tau$, $0<\tau<\infty$,
connect the two extreme regimes. As $\tau\to0$,
\[
J_\tau(x,y)\longrightarrow G(\min\{x,y\}),
\]
which is the joint distribution of $(\Lambda,\Lambda)$, while as
$\tau\to\infty$,
\[
J_\tau(x,y)\longrightarrow G(x)G(y),
\]
which is the joint distribution of two independent Gumbel variables.
Thus, increasing $\tau$ produces a continuous transition from complete
dependence to asymptotic independence.

\paragraph{Proof strategy.}
At a methodological level, the argument follows the classical
\emph{truncation method} for weak convergence
(Billingsley~\cite[Theorem~3.2]{Billingsley99};
Resnick~\cite[Chapters~3--5]{Resnick87}):
one introduces truncated processes, establishes their convergence
for fixed truncations, verifies convergence of the truncated
limit, and controls the truncation error.

Concretely, the proof of Theorem~\ref{th:dynamic} proceeds in three stages.
First, we establish overlap estimates (Section~\ref{sec:overlaps}):
diagonal overlaps concentrate at the scale~$\sqrt{n/\gamma_n}$,
and off-diagonal overlaps are negligible when particles are spatially separated.
These estimates justify the martingale functional central limit theorem.
Second, we prove joint convergence of finitely many stopped trajectories
(Section~\ref{sec:stopped-trajectories}) by combining the eigenvalue SDE,
square-integrability, and the overlap estimates.
Third, we remove the truncation (Section~\ref{sec:removal}) by controlling
exceptional events: particles initially outside the window, particles entering
from below, and exit counts.

For Theorem~2, parts (i) and (ii) follow from Theorem~1 through a
continuous-mapping argument at moving times. Part~(iii) is different
because the time separation diverges and escapes every fixed time window.
In this regime, we use the monotonicity of the OU autocorrelation
semigroup to show that the covariance between the two centered extremal
indicators vanishes asymptotically, which gives the desired independence.

The paper is organized as follows.
Section~\ref{sec:overlaps} establishes the overlap estimates in the
extreme window: the concentration of diagonal overlaps and the negligibility of off-diagonal overlaps.
Building on these estimates, Section~\ref{sec:stopped-trajectories}
proves the joint convergence of finitely many stopped rescaled
trajectories to independent drifted Brownian motions.
Section~\ref{sec:removal} removes the truncations and completes the
proof of Theorem~\ref{th:dynamic}; it also contains the proof of
Corollary~\ref{cor:finite-time-supremum}.
Section~\ref{sec:proof-thm2} contains the proof of Theorem~\ref{th:noise}: parts~(i)
and~(ii) follow from Theorem~\ref{th:dynamic} via a continuous-mapping
argument at moving times, while part~(iii) uses an autocorrelation bound
for the Ornstein--Uhlenbeck semigroup.
Appendix~\ref{app:claim-proofs} proves the two claims behind the
diagonal-overlap concentration, Appendix~\ref{app:SDE} derives the SDE
for the rescaled radial dynamics, and Appendix~\ref{app:maximal}
establishes the maximal inequality for continuous martingales and proves
the uniform-entrance lemma.

\medskip
\noindent\textbf{AI Use Statement.} During the preparation of this paper, the authors used Kimi and DeepSeek V4 Pro as auxiliary tools for literature search and comprehension, language translation and polishing, and checking the manuscript for possible issues, including those in the proofs and other details. These tools were also used as interactive aids for discussing certain specific steps in the proofs. All content provided or suggested by these tools was reviewed, verified, and revised as necessary by the authors, who take full responsibility for the accuracy, integrity, and originality of the paper.

\section{Overlap estimates in the extreme window}
\label{sec:overlaps}

The goal of this section is to establish the two overlap
estimates behind the martingale functional central limit
theorem of Section~\ref{sec:stopped-trajectories}. In the extreme window, diagonal
overlaps concentrate at the scale $\sqrt{\frac{n}{\gamma_n}}$
(Proposition~\ref{prop:diag-overlap}); since the diagonal overlap is the local
variance rate of the corresponding eigenvalue martingale,
this identifies the variance rate of the limiting Brownian
motions. Off-diagonal overlaps are negligible at the same
scale (Lemma~\ref{lem:D2}); since they govern the cross-variations
between distinct eigenvalue martingales, this yields the
independence of the limiting Brownian motions.

We first state two inputs as two lemmas, which will be used repeatedly
throughout the paper. The proofs to these two lemmas are omitted here. 

\begin{lem}
\label{lem:static}
Set \(
\mathcal N_n:=\sum_{k=1}^n\delta_{\xi_{k,n}(0)},\) with
\(
\xi_{k,n}(0)=\frac{|\lambda_k(0)|-a_n}{b_n}.
\)
Then the following statements hold.
\begin{enumerate}
\item[(i)]
In the space $\mathcal M_p(\mathbb R)$ of locally finite
point measures equipped with the vague topology,
\[
\mathcal N_n\Rightarrow\mathcal N,
\]
where $\mathcal N$ is a Poisson point process with intensity
$e^{-u}\,du$.

\item[(ii)]
For every fixed $x\in\mathbb R$,
\[
\lim_{n\to\infty}\mathbb E[\mathcal N_n((x,\infty))]
=e^{-x},
\qquad
\mathbb E\big[(\mathcal N_n((x,\infty)))^2\big]=O(1);
\]
and for every bounded interval $J\subset\mathbb R$,
\[
\lim_{n\to\infty}\mathbb E[\mathcal N_n(J)]
=\int_J e^{-u}\,du,
\qquad
\mathbb E\big[(\mathcal N_n(J))^2\big]=O(1).
\]
\end{enumerate}
\end{lem}

\begin{lem}[Stationarity and time reversibility]
\label{lem:OUreversibility}
Let $\boldsymbol{X}_n(t)$ be the matrix OU process defined above,
with $\boldsymbol{X}_n(0)$ distributed according to the normalized
complex Ginibre law and independent of the driving
Brownian motions. Then for $t\ge 0$
\[
\boldsymbol{X}_n(t)\stackrel d=\boldsymbol{X}_n(0).
\]
Moreover, for any $h\ge0$ and $T>0$,
\[
(\boldsymbol{X}_n(h+t))_{0\le t\le T}
\stackrel d=(\boldsymbol{X}_n(t))_{0\le t\le T},
\qquad
(\boldsymbol{X}_n(T-t))_{0\le t\le T}
\stackrel d=(\boldsymbol{X}_n(t))_{0\le t\le T},
\]
as random elements of
$C([0,T],\mathbb C^{n\times n})$.
\end{lem}

Next, we work on the eigenvector overlaps. 
For each fixed $t\ge0$, the eigenvalues of $\boldsymbol{X}_n(t)$ admit a
joint density with respect to Lebesgue measure on
$\mathbb C^n$ and are therefore almost surely distinct.
Let $L_k(t)$ and $R_k(t)$ denote the left and right
eigenvectors associated with $\lambda_k(t)$, normalized so
that $L_k(t)^*R_j(t)=\delta_{kj}$. The eigenvector overlaps
are defined by
\begin{equation}\label{eq:overlaps}
	O_{kj}(t)=(L_k(t)^*L_j(t))(R_j(t)^*R_k(t)),
	\qquad 1\le k, j\le n.
\end{equation}
In particular,
\[
O_{kk}(t)=\|L_k(t)\|^2\|R_k(t)\|^2\ge 1,
\]
since $1=|L_k(t)^*R_k(t)|\le\|L_k(t)\|\,\|R_k(t)\|$ by
the normalization $L_k(t)^*R_j(t)=\delta_{k j}$ and
Cauchy--Schwarz.

%Throughout, we use the scales
%\begin{equation}\label{eq:kappa-dn}
%	\kappa_n:=\sqrt{\frac{n}{\gamma_n}},
%	\qquad
%	d_n:=\frac12\,\kappa_n^{-1}=\frac12\sqrt{\frac{\gamma_n}{n}},
%\end{equation}
%so that $a_n=1+d_n$.

All estimates in this section concern the eigenvalues at a
single time; by stationarity
(Lemma~\ref{lem:OUreversibility}), it suffices to establish
them at $t=0$, and we suppress the time argument throughout.
At this fixed time, the joint law of
$(\lambda_k, O_{kk})_{1\le k\le n}$ is invariant under
permutations of the indices, so we may label the eigenvalues
exchangeably, with $\lambda_1$ standing for a generic
eigenvalue. For $z\in\mathbb C$, let $\mathbb P_z$ and
$\mathbb E_z$ denote the Palm probability and expectation at
$z$, i.e., a regular version of the conditional distribution
given $\lambda_1=z$:
\[
\mathbb P_z(A)=\mathbb P(A\mid\lambda_1=z),
\qquad
\mathbb E_z[H]=\mathbb E[H\mid\lambda_1=z],
\]
for any measurable event $A$ and integrable random variable
$H$ (see \cite{OsadaShirai2016} for Palm measures of the
Ginibre point process). Under $\mathbb P_z$, we write
$O_{11}$ for the diagonal overlap associated with the
eigenvalue at $z$. The remaining eigenvalues
$\lambda_2,\dots,\lambda_n$ form a determinantal point
process with kernel
\begin{equation}\label{eq:palm-kernel}
	K_n^z(w,v)=K_n(w,v)
	-\frac{K_n(w,z)\,K_n(z,v)}{K_n(z,z)},
\end{equation}
see, e.g., \cite[Theorem~1.7]{ShiraiTakahashi2003}; in
particular,
\begin{equation}\label{eq:palm-diagonal}
	0\le K_n^z(w,w)\le K_n(w,w)\le \frac{n}{\pi}.
\end{equation}
Consequently, for every nonnegative measurable function \(g\),
\begin{equation}\label{Ez2}
	\mathbb{E}_z \sum_{j=2}^n g(\lambda_j) = \int_{\mathbb{C}} g(w)K_n^z(w,w) \, d^2w \le \int_{\mathbb{C}} g(w)K_n(w,w) \, d^2w.
\end{equation}
\subsection{Palm integral formula}

The following identity expresses expectations of diagonal-overlap
functionals as integrals against the Palm distribution.
It is the starting point for all overlap estimates in this section.

\begin{lem}[Integration formula for diagonal overlaps]
\label{lem:overlap-palm}
Let $K_n(z,z)$ denote the one-point density of the
Ginibre eigenvalue process. For any nonnegative measurable
functions $\varphi:\mathbb C\to[0,\infty)$ and
$F:[0,\infty)\to[0,\infty)$, we have
\begin{equation}\label{EOii}
\mathbb E\left[
\sum_{k=1}^n \varphi(\lambda_k)F(O_{kk})
\right]
=
\int_{\mathbb C}
\varphi(z)K_n(z,z)\mathbb E_z[F(O_{11})]\,d^2z.
\end{equation}
\end{lem}

\begin{proof}
Since the pairs $(\lambda_k, O_{kk})$, $1\le k\le n$,
are exchangeable, we have
\[
\mathbb E\left[
\sum_{k=1}^n \varphi(\lambda_k)F(O_{kk})
\right]
=
n\mathbb E[\varphi(\lambda_1)F(O_{11})].
\]
Moreover, the one-point density formula implies that
$\lambda_1$ has density $K_n(z,z)/n$. Conditioning on
$\lambda_1$ therefore yields
\[
\begin{aligned}
n\mathbb E[\varphi(\lambda_1)F(O_{11})]
&=
n\mathbb E\left[
\varphi(\lambda_1)
\mathbb E[F(O_{11})\mid\lambda_1]
\right]\\
&=
\int_{\mathbb C}
\varphi(z)K_n(z,z)\mathbb E_z[F(O_{11})]\,d^2z.
\end{aligned}
\]
Combining the preceding identities proves
\eqref{EOii}.
\end{proof}

\subsection{Concentration of diagonal overlaps}
\label{subsec:diag-overlap}

We now show that diagonal overlaps concentrate at the scale
\begin{equation}\label{eq:kappa-dn}
	\kappa_n:=\sqrt{\frac{n}{\gamma_n}}
\end{equation}
uniformly over eigenvalues in the extreme window. Set $d_n:=\frac12\,\kappa_n^{-1}=\frac12\sqrt{\frac{\gamma_n}{n}}.$ Note that
$a_n=1+d_n$, so $d_n$ is the typical distance of an eigenvalue
in the window from the unit circle.

The proof of Proposition~\ref{prop:diag-overlap} below relies
on two claims, proved in Appendix~A. Both are based on the
following representation of the diagonal overlap under
$\mathbb P_z$ (see \cite[Theorem 2.2]{BourgadeDubach2020}): conditionally
on the Palm eigenvalue process,
\begin{equation}\label{eq:O11-product}
	O_{11}\overset{d}{=}
	\prod_{j=2}^n\Bigl(1+\frac{\eta_j}{n|z-\lambda_j|^2}\Bigr),
\end{equation}
where $\eta_j\overset{\mathrm{iid}}{\sim}\mathrm{Exp}(1)$
are independent of the eigenvalues. Define
\begin{equation}\label{eq:hz-Sz}
	h_z(w)=\frac{1}{n|z-w|^2}\,
	\mathbf 1_{\{|z-w|\ge d_n/2\}},
	\qquad
	S_z=\sum_{j=2}^n\eta_j\,h_z(\lambda_j),
\end{equation}
and the exceptional event
\begin{equation}\label{eq:Bz}
	\mathcal B_z:=\{\exists\,j\ge2:\ |z-\lambda_j|<d_n/2\}.
\end{equation}
On $\mathcal B_z^c$, the truncation in $h_z$ is inactive, so
$S_z=\sum_{j\ge2}^n\eta_j/(n|z-\lambda_j|^2)$, which by
\eqref{eq:O11-product} is the natural approximation of
$\log O_{11}$ since $nd_n=\sqrt{n\gamma_n}\gg 1$.

\begin{claim}\label{claim:log-approx}
	For every fixed bounded interval $J\subset\mathbb R$ and
	every $\epsilon>0$,
	\[
	\sup_{z\in {\mathcal W}_n(J)}
	\mathbb P_z\bigl(|\log O_{11}-S_z|>\epsilon\bigr)
	\longrightarrow 0.
	\] 
	Here, for a Borel set $A\subset\mathbb R$, 
\[
\mathcal W_n(A):=\bigl\{z\in\mathbb C:\ b_n^{-1}(|z|-a_n)\in A\bigr\}.
\]
\end{claim}

\begin{claim}\label{claim:Sz-mean2}
	For every fixed bounded interval $J\subset\mathbb R$,
	\[
	\sup_{z\in \mathcal W_n(J)}
	\bigl|\mathbb E_z S_z-\log\kappa_n\bigr|
	\longrightarrow 0.
	\]
\end{claim}

With these two claims in hand, the proof proceeds in three
steps: a variance estimate for $S_z$ upgrades the claims to
convergence in probability of $O_{11}/\kappa_n$ (Step~1);
a first-moment bound, based on an explicit formula for
$\mathbb E_z O_{11}$, yields $L^1$ convergence (Step~2);
the Palm formula (Lemma~\ref{lem:overlap-palm}) and stationarity then give the
time-integrated statement (Step~3).

\begin{prop}[Concentration of diagonal overlaps]
\label{prop:diag-overlap}
Let $J\subset\mathbb R$ be a fixed bounded interval. Then
\begin{equation}\label{eq:overlap-Palm-L1}
\sup_{z\in\mathcal W_n(J)}
\mathbb E_z
\bigl|\kappa_n^{-1}\,O_{11}-1\bigr|
\longrightarrow 0
\end{equation}
and
\[
\mathbb E
\sum_{\xi_{k,n}(0)\in J}
\bigl|\kappa_n^{-1} O_{kk}-1\bigr|\longrightarrow 0.
\]
Moreover, for every fixed $T>0$, we have
\begin{equation}\label{eq:timeL1}
\mathbb E\int_0^T
\sum_{\xi_{k, n}(s)\in J}
\bigl|\kappa_n^{-1}O_{kk}(\frac{s}{\omega_n})-1\bigr|
\,ds
\longrightarrow 0.
\end{equation}
\end{prop}
\begin{proof}
	\textit{Step~1. Convergence in probability.}
	We first show that $O_{11}/\kappa_n$ converges to one in
	probability, uniformly for $z\in\mathcal W_n(J)$.
	Conditioning on the Palm eigenvalue process and using
	$\mathbb E\eta_j=\operatorname{Var}(\eta_j)=1$, we obtain
	\[
	\mathbb E_z[S_z\mid\lambda_2,\ldots,\lambda_n]
	=
	\sum_{j=2}^n h_z(\lambda_j),
	\qquad
	\operatorname{Var}_z(S_z\mid\lambda_2,\ldots,\lambda_n)
	=
	\sum_{j=2}^n h_z^2(\lambda_j).
	\]
	The conditional variance formula therefore gives
	\[
	\operatorname{Var}_z(S_z)
	=
	\mathbb E_z\sum_{j=2}^n h_z^2(\lambda_j)
	+
	\operatorname{Var}_z
	\biggl(\sum_{j=2}^n h_z(\lambda_j)\biggr).
	\]
	By the standard variance formula for determinantal point
	processes, expressed in terms of the one- and two-point
	correlation functions, we have
	\begin{align*}
		\operatorname{Var}_z
		\biggl(\sum_{j=2}^n h_z(\lambda_j)\biggr)
		&=
		\int_{\mathbb C}
		h_z^2(w) K_n^z(w,w)\,d^2w-
		\int_{\mathbb C^2}
		h_z(w)h_z(v)| K_n^z(w,v)|^2
		\,d^2w\,d^2v\\
		&\le
		\int_{\mathbb C}
		h_z^2(w) K_n^z(w,w)\,d^2w,
	\end{align*}
	where we used $h_z\ge0$. Consequently, by
	\eqref{eq:palm-diagonal},
	\[
	\operatorname{Var}_z(S_z)
	\le
	2\int_{\mathbb C}
	h_z^2(w)K_n^z(w,w)\,d^2w\le
	\frac{2}{\pi n}
	\int_{|w-z|\ge d_n/2}|w-z|^{-4}\,d^2w=
	\frac{8}{nd_n^2}
	=
	\frac{32}{\gamma_n}
	\longrightarrow0,
	\]
	uniformly in $z$, since $h_z^2(w)=
	n^{-2}|w-z|^{-4}\mathbf 1_{\{|w-z|\ge d_n/2\}}$.
	Chebyshev's inequality therefore gives, for every
	$\epsilon>0$,
	\[
	\sup_{z\in\mathbb C}\,
	\mathbb{P}_z\bigl(|S_z-\mathbb E_zS_z|>\epsilon\bigr)
	\le\frac{32}{\epsilon^2\gamma_n}
	\longrightarrow0.
	\]
	Combining this with Claims~\ref{claim:log-approx} and
	\ref{claim:Sz-mean2}, for every $\epsilon>0$,
	\[
	\begin{aligned}
		&\mathbb{P}_z(|\log O_{11}-\log\kappa_n|>3\epsilon)\\
		\le&\mathbb{P}_z(|\log O_{11}-S_z|>\epsilon)
		+\mathbb{P}_z(|S_z-\mathbb E_zS_z|>\epsilon)+\mathbb P_z(|E_z S_z-\log\kappa_n|>\epsilon)\longrightarrow 0
	\end{aligned}
	\]
	where the last term vanishes for all sufficiently large $n$
	by Claim~\ref{claim:Sz-mean2}. Since
	$\log(O_{11}/\kappa_n)=\log O_{11}-\log\kappa_n$ and
	$|e^{\pm\epsilon}-1|\le\widetilde{\epsilon}$ for $\epsilon$ small enough,
	this yields, for every $\widetilde{\epsilon}>0$,
	\begin{equation}\label{eq:overlap-Palm-prob}
		\sup_{z\in\mathcal W_n(J)}
		\mathbb P_z\biggl(
		\biggl|\frac{O_{11}}{\kappa_n}-1\biggr|>\widetilde{\epsilon}
		\biggr)
		\longrightarrow0.
	\end{equation}
	
	\textit{Step~2. First-moment bound.}
	We first express the expected diagonal overlap in terms of
	the eigenvalue modulus. By \cite[Eq.~(2.11)]{BourgadeDubach2020},
	\[
	\mathbb E_zO_{11}=\mathbb E[O_{11}\mid\lambda_1=z]
	=
	n\,\frac{e^{(n)}(n|z|^2)}{e^{(n-1)}(n|z|^2)}-n|z|^2,\]
	where 
	\(
	e^{(m)}(x):=\sum_{k=0}^{m}\frac{x^k}{k!}.
	\)
	A direct computation gives
	\[
	n e^{(n)}(s)-s e^{(n-1)}(s)
	=
	n\sum_{k=0}^{n}\frac{s^k}{k!}
	-\sum_{k=1}^{n}\frac{s^k}{(k-1)!}
	=
	n+\sum_{k=1}^{n}(n-k)\frac{s^k}{k!}
	=
	\sum_{k=0}^{n-1}(n-k)\frac{s^k}{k!},
	\]
	for any $s\in\mathbb{R}.$ 
Hence
	\begin{equation}\label{eq:EzO11}
		\mathbb E_zO_{11}=\frac{\sum_{k=0}^{n-1}(n-k) (n|z|^2)^k/k!}
		{\sum_{k=0}^{n-1}(n|z|^2)^k/k!}.
	\end{equation}
	For $z\in\mathcal W_n(J)$ we have $|z|>1$ once $n$ is large.
	Set
	\[
	\alpha_m=\frac{(n|z|^2)^{n-1-m}}{(n-1-m)!},
	\qquad 0\le m\le n-1.
	\]
	Then
	\[
	\mathbb E_z O_{11}
	=
	\frac{\sum_{m=0}^{n-1}(m+1)\alpha_m}
	{\sum_{m=0}^{n-1}\alpha_m}.
	\]
	Now, $$\frac{\alpha_{m+\ell}}{\alpha_m}=\frac{(n-1-m)!}{n^{\ell}(n-1-m-\ell)!}|z|^{-2\ell}\le |z|^{-2\ell}$$ for $0\le\ell\le n-1-m$, whence 
	\[
	\sum_{m=\ell}^{n-1}\alpha_m
	=
	\sum_{m=0}^{n-1-\ell}\alpha_{m+\ell}
	\le
	|z|^{-2\ell}\sum_{m=0}^{n-1}\alpha_m.
	\]
	Using the tail-sum identity $m+1=\sum_{\ell=0}^m1$, we
	conclude that
	\begin{align*}
		\mathbb E_z O_{11}
		=
		\sum_{\ell=0}^{n-1}
		\frac{\sum_{m=\ell}^{n-1}\alpha_m}
		{\sum_{m=0}^{n-1}\alpha_m}\le
		\sum_{\ell=0}^{n-1}|z|^{-2\ell}
		\le\frac{|z|^2}{|z|^2-1}.
	\end{align*}
	Uniformly for $z\in\mathcal W_n(J)$, 
	$|z|^2=1+2d_n(1+o(1)),$ so
	\[
	\frac{|z|^2}{|z|^2-1}=\frac{1+o(1)}{2d_n}.
	\]
	Since $d_n=\frac12\kappa_n^{-1}$, the preceding estimate
	implies
	\begin{equation}\label{eq:overlap-mean-limsup}
		\limsup_{n\to\infty}
		\sup_{z\in\mathcal W_n(J)}
		\kappa_n^{-1}\,
		\mathbb E_z O_{11}
		\le1.
	\end{equation}
	
	\textit{Step~3. $L^1$ convergence and the time-integrated
		statement.} 
	It is ready to see 
	\begin{equation}\label{eq:Y-L1-decomp}
		\mathbb E_z|\kappa_n^{-1}O_{11}-1|
		=
		\bigl(\mathbb E_z\kappa_n^{-1}O_{11}-1\bigr)
		+2\,\mathbb E_z(1-\kappa_n^{-1}O_{11})^+.
	\end{equation}
	For every $\widetilde{\epsilon}\in(0,1)$, since $0\le (1-\kappa_n^{-1}O_{11})^{+}\le 1,$
	\[
	\mathbb E_z(1-\kappa_n^{-1}O_{11})^+
	\le
	\widetilde{\epsilon}+\mathbb P_z(|\kappa_n^{-1}O_{11}-1|>\widetilde{\epsilon}).
	\]
	Consequently, with the help of \eqref{eq:overlap-Palm-prob}, it holds that 
	\begin{align*}
		0\leq \sup_{z\in\mathcal W_n(J)}
		\mathbb E_z|\kappa_n^{-1}O_{11}-1|
		&\le
		\sup_{z\in\mathcal W_n(J)}
		\bigl(
		\kappa_n^{-1}\,
		\mathbb E_z O_{11}-1
		\bigr)+2\widetilde{\epsilon}
		+o(1),
	\end{align*}
	which ensures that 
	$$\sup_{z\in\mathcal W_n(J)}
		\kappa_n^{-1}\,
		\mathbb E_z O_{11}\ge 1
		-2\widetilde{\epsilon}+o(1).$$
		The arbitrariness of $\widetilde{\epsilon},$ together with    
	the upper bound 
	\eqref{eq:overlap-mean-limsup} proves $$\sup_{z\in\mathcal W_n(J)}
		\kappa_n^{-1}\,
		\mathbb E_z O_{11}=1+o(1)$$ and then verifies
	\eqref{eq:overlap-Palm-L1}.
	
	Now \eqref{EOii} leads that 
	\[\aligned 
	\mathbb E
\sum_{\xi_{k, n}(0)\in J}
\bigl|\kappa_n^{-1} O_{kk}-1\bigr|
	&=
	\int_{\mathcal W_n(J)}
	K_n(z,z)\,
	\mathbb E_z
	\left|
	\kappa_n^{-1}\,O_{11}-1
	\right|
	\,d^2z\\
	&\le
	\sup_{z\in\mathcal W_n(J)}
	\mathbb E_z|\kappa_n^{-1}O_{11}-1|
	\int_{\mathcal W_n(J)}
	K_n(z,z)\,d^2z.
	\endaligned 
	\]
	The one-point correlation formula gives
	$\int_{\mathcal W_n(J)}K_n(z,z)\,d^2z
	=\mathbb E[\mathcal N_n(J)]$,
	which is $O(1)$ by Lemma~\ref{lem:static}(ii).
	Together with \eqref{eq:overlap-Palm-L1}, this yields
	the left?hand
	side tends to zero.
	
	Finally, the stationarity of $\boldsymbol{X}_n(t)$  implies that
	\[
	\mathbb E
	\sum_{\xi_{k,n}(s)\in J}
	\left|
	\kappa_n^{-1}\,
	O_{kk}\Bigl(\frac{s}{\omega_n}\Bigr)-1
	\right|
	=\mathbb E
	\sum_{\xi_{k,n}(0)\in J}
	\big|
	\kappa_n^{-1}\,
	O_{kk}-1
	\big|
	\]
	for every $s\ge0$. Tonelli's theorem therefore gives
	\[
	\mathbb E\int_0^T
	\sum_{\xi_{k,n}(s)\in J}
	\left|
	\kappa_n^{-1}\,
	O_{kk}\Bigl(\frac{s}{\omega_n}\Bigr)-1
	\right|\,ds
	=
	T \mathbb E
	\sum_{\xi_{k,n}(0)\in J}
	\left|
	\kappa_n^{-1}\,
	O_{kk}-1
	\right|
	\longrightarrow0,
	\]
	as claimed.
\end{proof}
\subsection{Off-diagonal overlaps}
\label{subsec:off-diag-overlap}
We now turn to the off-diagonal overlaps. The following
estimate shows that, at the scale $\kappa_n$, they are
negligible whenever the two eigenvalues are macroscopically
separated. This is the input that kills the
cross-variations in the martingale functional central limit
theorem of Section~3, and hence yields the independence of
the limiting Brownian motions. The key external ingredient
is the optimal decay of off-diagonal overlaps proved in
\cite{CipolloniErdosXu2026}.

\begin{lem}
\label{lem:D2}
	For every fixed bounded interval $J\subset\mathbb R$ and
	every $\delta,T>0$,
	\begin{equation}\label{eq:off-diag}
		\mathbb E\int_0^T
		\sup_{\substack{k\ne j,\ \xi_{k,n}(s),\xi_{j,n}(s)\in J\\
				|\lambda_k(s/\omega_n)-\lambda_j(s/\omega_n)|\ge\delta}}
		\frac{|O_{kj}(s/\omega_n)|}{\kappa_n}\,ds
		\longrightarrow0,
	\end{equation}
	where the supremum over the empty set is defined to be zero.
\end{lem}
\begin{proof} 
	By stationarity, it suffices to prove the estimate at the
	initial time. Indeed, set
	\[
	A_n(s):=
	\sup_{\substack{k\ne j,\ \xi_{k,n}(s),\xi_{j,n}(s)\in J\\
			|\lambda_k(s/\omega_n)-\lambda_j(s/\omega_n)|\ge\delta}}
	\frac{|O_{kj}(s/\omega_n)|}{\kappa_n}.
	\]
	Lemma~\ref{lem:OUreversibility} gives
	$\mathbb E A_n(s)=\mathbb E A_n(0)$ for every $s\ge0$, so by
	Tonelli's theorem
	\[
	\mathbb E\int_0^T A_n(s)\,ds=T\,\mathbb E A_n(0),
	\]
	and it is enough to show that $\mathbb E F_n(0)\to0$.
	
Set
\[
\mathcal S_n(J):=\sum_{\xi_{k,n}(0)\in J}\frac{O_{kk}(0)}{\kappa_n}.
\]
By Proposition~\ref{prop:diag-overlap},
\[
\mathbb E|\mathcal S_n(J)-\mathcal N_n(J)|
\le
\mathbb E\sum_{\xi_{k,n}(0)\in J}
\bigl|\kappa_n^{-1} O_{kk}(0)-1\bigr|
\longrightarrow0,
\]
	and by Lemma~\ref{lem:static}(ii),
	$\mathbb E\mathcal N_n(J)=O(1)$. In particular,
	\[
	\mathbb E \mathcal S_n(J)
	\le
	\mathbb E\mathcal N_n(J)
	+
	\mathbb E|\mathcal S_n(J)-\mathcal N_n(J)|
	=O(1).
	\]
	
	We now invoke \cite[Theorem~2.2]{CipolloniErdosXu2026}.
	Since ${\boldsymbol X}_n(0)$ is a complex Ginibre matrix, it satisfies
	Assumption~2.1 there. Thus, for any fixed sufficiently small
	$\epsilon\in(0,1)$, there exists an event $\Xi_n$ such that
	$\mathbb P(\Xi_n^c)\le n^{-D}$ for some $D>0$ and, on
	$\Xi_n$,
	\[
	\sup_{k,j}
	\frac{\bigl(n|\lambda_k(0)-\lambda_j(0)|^2+1\bigr)
		|O_{kj}(0)|}{\sqrt{O_{kk}(0)O_{jj}(0)}}
	\le n^\epsilon.
	\]
	On $\Xi_n$, for every pair entering the definition of
	$A_n(0)$, the condition
	$|\lambda_k(0)-\lambda_j(0)|\ge\delta$ gives
\[
\begin{aligned}
	|O_{kj}(0)|
	\le
	\frac{n^\varepsilon}{n\delta^2+1}\sqrt{O_{kk}(0)O_{jj}(0)}
	\le
	\frac{n^\varepsilon}{2(n\delta^2+1)}
	\left(
	O_{kk}(0)
	+
	O_{jj}(0)
	\right)
\end{aligned}
\]
	and consequently
	$$A_n(0)\mathbf 1_{\Xi_n}
	\le\frac{n^\epsilon}{2(n\delta^2+1)}\,\mathcal S_n(J).$$
	On $\Xi_n^c$, the Cauchy--Schwarz inequality gives
	$|O_{kj}(0)|\le\sqrt{O_{kk}(0)O_{jj}(0)}\le O_{kk}+O_{jj}$, and hence
	$$A_n(0)\mathbf 1_{\Xi_n^c}\le S_n(J)\mathbf 1_{\Xi_n^c}.$$
	Combining the two estimates,
	\begin{align*}
		\mathbb E A_n(0)
		&\le
		\frac{n^\epsilon}{2(n\delta^2+1)}\,\mathbb E \mathcal S_n(J)
		+
		\mathbb E\bigl[\mathcal S_n(J)\mathbf 1_{\Xi_n^c}\bigr]\\
		&\le
		\frac{n^\epsilon}{2(n\delta^2+1)}\,\mathbb E \mathcal S_n(J)
		+
		\mathbb E|\mathcal S_n(J)-\mathcal N_n(J)|
		+
		\mathbb E\bigl[\mathcal N_n(J)\mathbf 1_{\Xi_n^c}\bigr].
	\end{align*}
	By Cauchy--Schwarz and Lemma~\ref{lem:static}(ii),
	\[
	\mathbb E\bigl[\mathcal N_n(J)\mathbf 1_{\Xi_n^c}\bigr]
	\le
	\bigl(\mathbb E[\mathcal N_n(J)^2]\bigr)^{1/2}\,
	\mathbb P(\Xi_n^c)^{1/2}
	=o(1),
	\]
	since $\mathbb P(\Xi_n^c)\le n^{-D}.$ 
	As $\epsilon<1$ and $\delta>0$ is fixed, the first term is
	$O(n^{\epsilon-1})$; collecting the estimates gives
	$\mathbb E A_n(0)=O(n^{\epsilon-1})+o(1)\longrightarrow0$,
	which completes the proof.
\end{proof}
\section{Convergence of finitely many stopped trajectories}
\label{sec:stopped-trajectories}

This section contains the core of the proof of
Theorem~\ref{th:dynamic}.  We show that any fixed finite
collection of particles with initial positions in a compact
interval converges jointly to independent Brownian motions with
drift, stopped upon exiting a larger safety interval.
The argument combines three ingredients: the SDE representation
for the rescaled radial processes (Lemma~\ref{lem:eigenvalue-dynamics}),
the square-integrability of the associated martingales
(Lemma~\ref{lem:stopped-square-integrability}), and the overlap
estimates from Section~\ref{sec:overlaps}.

Fix positive parameters $a,c$ and real numbers $b,d$ such that
$0<a<c$ and $-a<b<d$, and set
\[
J_1:=(-a,b)\Subset J:=(-c,d).
\]
We also fix $T>0$. Recall that
\[
N_n(J_1)
=
\#\{i:\xi_{i,n}(0)\in J_1\}.
\]
On the event $N_n(J_1)=m$, let
\[
\ell_1,\ldots,\ell_m
\]
denote the labels of the eigenvalues whose initial rescaled radial
positions lie in $J_1$, ordered so that
\[
\xi_{\ell_1,n}(0)>
\cdots>
\xi_{\ell_m,n}(0).
\]
The dependence of $\ell_1,\ldots,\ell_m$ on $n$ is suppressed from
the notation.

Let
\[
\mathcal N=\sum_{j\ge1}\delta_{u_j}
\]
be the Poisson point process on $\mathbb R$ with intensity
$e^{-u}\,du$, where the $u_j$ denote the locations of its points.
On the event $\mathcal N(J_1)=m$, let
\[
u_1>\cdots>u_m
\]
be the $m$ points of $\mathcal N$ lying in $J_1$.

We first record several consequences of the static point process
convergence at the initial time. By Lemma~\ref{lem:static},
\[
\sum_{k=1}^n\delta_{\xi_{k,n}(0)}\Rightarrow\mathcal N
\qquad\text{in }\mathcal M_p(\mathbb R).
\]
Since $\mathcal N(\partial J_1)=0$ almost surely and $\mathcal N$ is simple,
the mapping $\mu\mapsto\mathbf 1_{\{\mu(J_1)=m\}}$ is continuous at
$\mathcal N$ for every fixed $m\ge0$.  Hence, by the continuous mapping
theorem,
\begin{equation}\label{eq:count-probability}
\mathbb P(N_n(J_1)=m)
\longrightarrow
\mathbb P(\mathcal N(J_1)=m)
>0.
\end{equation}
Next, fix $m\ge0$. For $\mu\in\mathcal M_p(\mathbb R)$, set
\[
F(\mu):=
\begin{cases}
	(u_{(1)},\dots,u_{(m)}),&\mu(J_1)=m,\\[2pt]
	0,&\mu(J_1)\ne m,
\end{cases}
\]
where $u_{(1)}>\cdots>u_{(m)}$ are the ordered points of $\mu$ in $J_1$. Since
$\mathcal N(\partial J_1)=0$ and $\mathcal N$ is simple almost surely, $F$ is
continuous at $\mathcal N$: if $\mu(\partial J_1)=0$ and $\mu$ is simple, then
every sufficiently close $\mu'$ satisfies $\mu'(J_1)=\mu(J_1)$, and the ordered
points in $J_1$ vary continuously. The continuous mapping theorem therefore gives
\begin{equation}\label{eq:cond-map}
	\bigl(\xi_{\ell_1,n}(0),\dots,\xi_{\ell_m,n}(0)\bigr)\,
	\mathbf 1_{\{N_n(J_1)=m\}}
	\;\Rightarrow\;
	(u_1,\dots,u_m)\,\mathbf 1_{\{\mathcal N(J_1)=m\}}
	\qquad\text{in }\mathbb R^m.
\end{equation}
In particular, for every bounded continuous $g:\mathbb R^m\to\mathbb R$,
\[
\mathbb E\bigl[g(\xi_{\ell_1,n}(0),\dots,\xi_{\ell_m,n}(0))\,
\mathbf 1_{\{N_n(J_1)=m\}}\bigr]
\longrightarrow
\mathbb E\bigl[g(u_1,\dots,u_m)\,\mathbf 1_{\{\mathcal N(J_1)=m\}}\bigr].
\]
Dividing both sides by the probabilities in \eqref{eq:count-probability} yields, for
every such $g$,
\[
\mathbb E\bigl[g(\xi_{\ell_1,n}(0),\dots,\xi_{\ell_m,n}(0))\,\big|\,N_n(J_1)=m\bigr]
\longrightarrow
\mathbb E\bigl[g(u_1,\dots,u_m)\,\big|\,\mathcal N(J_1)=m\bigr],
\]
which is precisely the weak convergence of the conditional distributions:
\begin{equation}\label{eq:cond-law}
	\mathcal L\bigl((\xi_{\ell_1,n}(0),\dots,\xi_{\ell_m,n}(0))\,\big|\,N_n(J_1)=m\bigr)
	\Rightarrow
	\mathcal L\bigl((u_1,\dots,u_m)\,\big|\,\mathcal N(J_1)=m\bigr).
\end{equation}

We shall also use two elementary consequences of this conditioning. For every
random variable $\varsigma_n\ge 0$,
\begin{equation}\label{eq:cond-bound}
	\mathbb E\bigl[\varsigma_n\,\big|\,N_n(J_1)=m\bigr]
	\le\frac{\mathbb E\varsigma_n}{\mathbb P(N_n(J_1)=m)}.
\end{equation}
By \eqref{eq:count-probability}, the conditioning probabilities are bounded away from
zero for all sufficiently large $n$; consequently, if $\mathbb E\varsigma_n=o(1)$, then
$\mathbb E[\varsigma_n\,|\,N_n(J_1)=m]=o(1)$.
Moreover, $\{N_n(J_1)=m\}\in\mathcal F_0$, so conditioning on this event preserves
the martingale property: if $W$ is an $(\mathcal F_t)$-martingale,
$A\in\mathcal F_s$ and $s\le t$, then
\[
\mathbb E\bigl[(W_t-W_s)\mathbf 1_A\,\big|\,N_n(J_1)=m\bigr]
=\frac{\mathbb E\bigl[(W_t-W_s)\mathbf 1_{A\cap\{N_n(J_1)=m\}}\bigr]}
{\mathbb P(N_n(J_1)=m)}=0,
\]
since $A\cap\{N_n(J_1)=m\}\in\mathcal F_s$. Applied term by term along a localizing sequence, the same argument shows that
conditioning on $\{N_n(J_1)=m\}$ preserves locally square-integrable martingales.

We now turn to the evolution of these finitely many particles up to their first
exit from $J$. Let $W_1,\dots,W_m$ be independent standard Brownian motions,
independent of $(u_1,\dots,u_m)$, and set
\[
M_k(s)=u_k+\sqrt2\,W_k(s)-s,\qquad 1\le i\le m.
\]
Define the corresponding exit times
\[
\sigma_{k,n}=\inf\{s\ge0:\xi_{\ell_k, n}(s)\notin J\},
\qquad
\sigma_k=\inf\{s\ge0:M_k(s)\notin J\},
\]
with the convention $\inf\varnothing=\infty$.
\subsection{Scaled radial dynamics}
\label{subsec:scaled-dynamics}
We first record the eigenvalue dynamics.
By
\cite[Proposition~A.1 and Lemma~A.9]{BourgadeDubach2020},
almost surely the eigenvalues do not collide, and hence the initial
labeling can be continued continuously in time. Moreover, there
exist complex continuous local martingales $Z_k$, with
$Z_k(0)=0$, such that
\begin{equation}\label{eq:eig-SDE}
d\lambda_k(t)
=
dZ_k(t)-\frac12\lambda_k(t)\,dt,
\end{equation}
and, for all $1\le k,j\le n$,
\begin{equation}\label{eq:eig-bracket}
d\langle Z_k,\overline{Z_j}\rangle_t
=
\frac{O_{kj}(t)}{n}\,dt,
\qquad
d\langle Z_k, Z_j\rangle_t=0.
\end{equation}

The following lemma gives the SDE satisfied by the rescaled radial
processes.  Its proof is a lengthy but standard computation using
It\^o's formula and the explicit time-change; we defer it to
Appendix~\ref{app:SDE}.

\begin{lem}[Scaled radial dynamics]
\label{lem:eigenvalue-dynamics}
Keep the notations above. Set, on every time interval on which $|\lambda_k(t)|>0$, 
\[
H_k(t)
=
\int_0^t
\operatorname{Re}
\biggl(
\frac{\overline{\lambda_k(u)}}{|\lambda_k(u)|}
\,dZ_k(u)
\biggr).
\]
Set $\omega_n=\sqrt{n\gamma_n},$
\[
\xi_{k,n}(s)
=
\frac{|\lambda_k(s/\omega_n)|-a_n}{b_n},
\]
and 
\[
H_{k,n}(s)
=
b_n^{-1}H_k(s/\omega_n).
\]
Then the following hold.
\begin{enumerate}
\item[(i)] The rescaled radii satisfy
\begin{equation}\label{eq:scaled-radial-SDE}
d\xi_{k,n}(s)
=
dH_{k,n}(s)
+
\biggl(
-|\lambda_k(s/\omega_n)|
+
\frac{O_{kk}(s/\omega_n)}
{2n|\lambda_k(s/\omega_n)|}
\biggr)\,ds.
\end{equation}
\item[(ii)] The brackets of $H_{k,n}$ satisfy
\begin{equation}\label{eq:scaled-radial-bracket}
d\langle H_{k,n}\rangle_s
=
\frac{2O_{kk}(s/\omega_n)}{\kappa_n}\,ds,
\end{equation}
and, for $k\ne j$,
\begin{equation}\label{eq:scaled-cross-bracket}
|d\langle H_{k,n},H_{j,n}\rangle_s|
\le
\frac{2|O_{kj}(s/\omega_n)|}{\kappa_n}\,ds.
\end{equation}
\item[(iii)] For every fixed bounded interval $J$, whenever
$\xi_{k,n}(s)\in J$,
\[
|\lambda_k(s/\omega_n)|=a_n+b_n\xi_{k,n}(s)\longrightarrow1
\]
uniformly in $i$ and $s$. In particular, for all sufficiently
large $n$,
\[
|\lambda_k(s/\omega_n)|\ge\frac12
\qquad
\text{whenever }\xi_{k,n}(s)\in J.
\]
\end{enumerate}
\end{lem}

The next lemma shows that, after stopping while $\xi_{k,n}$ remains in $J$,
the martingale $Z_k$ is square-integrable. This will be used when applying
Doob's maximal inequality and the martingale functional central limit theorem
under the conditional measures introduced above.

\begin{lem}[Square-integrability of the stopped martingale]
\label{lem:stopped-square-integrability}
Keep the notations of Lemma~\ref{lem:eigenvalue-dynamics}.
Fix a bounded interval $J$ and $T>0$, and let $\tau$ be any
stopping time in the rescaled time variable such that
\[
\xi_{k,n}(s)\in J,
\qquad
0\le s<\tau.
\]
Then the stopped process
\[
Z_k\bigl((s\wedge\tau)/\omega_n\bigr),
\qquad 0\le s\le T,
\]
is a square-integrable martingale. Hence
\begin{equation}\label{eq:martingale-isometry}
\mathbb E
\left|
Z_k\bigl((s\wedge\tau)/\omega_n\bigr)
\right|^2
=
\mathbb E
\left\langle
Z_k,\overline{Z_k}
\right\rangle_{(s\wedge\tau)/\omega_n},
\qquad
0\le s\le T.
\end{equation}
\end{lem}

\begin{proof}
By \eqref{eq:overlap-mean-limsup},
\[
\sup_{z\in\mathcal W_n(J)}
\mathbb E_z O_{11}
\lesssim
\kappa_n.
\]
Together with Lemma~\ref{lem:overlap-palm}, this gives
\[
\begin{aligned}
\mathbb E
\sum_{\xi_{j, n}(0)\in J}O_{jj}(0)
=
\int_{\mathcal W_n(J)}
K_n(z,z)\,
\mathbb E_z O_{11}\,d^2z
\lesssim
\kappa_n
\int_{\mathcal W_n(J)}
K_n(z,z)\,d^2z
=
\kappa_n\,\mathbb E N_n(J)
\lesssim
\kappa_n,
\end{aligned}
\]
where the last step uses Lemma~\ref{lem:static}, which provides a
uniform bound on the expected number of eigenvalues in the window
$J$.
By stationarity, the same bound holds at every time $s/\omega_n$, and
since $T$ is finite, we conclude that
\begin{equation}\label{eq:window-overlap-bound}
\mathbb E
\int_0^T
\sum_{\xi_{j, n}(s)\in J}
O_{jj}(s/\omega_n)\,ds
\lesssim
\kappa_n.
\end{equation}

Using \eqref{eq:eig-bracket} and \eqref{eq:window-overlap-bound}, we obtain
\[
\begin{aligned}
\mathbb E
\left\langle Z_k,\overline{Z_k}\right\rangle_
{(T\wedge\tau)/\omega_n}
&=
\frac1{n\omega_n}
\mathbb E
\int_0^{T\wedge\tau}
O_{kk}(s/\omega_n)\,ds
&\lesssim
\frac{\kappa_n}{n\omega_n}
=
\frac1{\omega_n^2}
<\infty.
\end{aligned}
\]
Thus the stopped local martingale
$Z_k\bigl((s\wedge\tau)/\omega_n\bigr)$, $0\le s\le T$, is square
integrable. By It\^o's formula,
\[
|Z_k((s\wedge\tau)/\omega_n)|^2
-
\left\langle
Z_k,\overline{Z_k}
\right\rangle_{(s\wedge\tau)/\omega_n}
\]
is a martingale, and taking expectations therefore yields
\eqref{eq:martingale-isometry}.
\end{proof}

\subsection{Joint convergence}
\label{subsec:joint-convergence}

We now state and prove the main proposition of this section:
finite collections of stopped trajectories converge jointly to
independent stopped Brownian motions with drift.

\begin{prop}
\label{prop:stopped-trajectories}
Under the above notation, for every fixed \(m\ge0\),
\[
\mathcal L(
\bigl(
\xi_{\ell_{k},n}(\,\cdot\wedge\sigma_{k,n})
\bigr)_{k=1}^m
\,\mid\,
N_n(J_1)=m
)
\Rightarrow
\mathcal L(
\bigl(
M_k(\,\cdot\wedge\sigma_k)
\bigr)_{k=1}^m
\,\mid\,
 \mathcal N(J_1)=m
)
\]
in \(C([0,T],\mathbb R^m)\).
\end{prop}

\begin{proof}
	The proof proceeds in three steps: we truncate to avoid eigenvalue
	collisions, apply the martingale functional central limit theorem to
	auxiliary processes, and finally show that the drift errors vanish
	uniformly. The case $m=0$ is immediate, so fix $m\ge1$. Throughout,
	we freely use the conditioning facts established above; in particular,
	\eqref{eq:cond-bound} and \eqref{eq:count-probability} transfer
	unconditional estimates to the law conditional on $N_n(J_1)=m$.
	
	\medskip
	\noindent
	\textbf{Step 1. Separation of the selected eigenvalues.}
	Define
	\[
	\tau_{n,\delta}
	=
	\min_{1\le k<j\le m}
	\inf\{
	s\ge0:
	s\le\sigma_{k,n}\wedge\sigma_{j,n},\
	|
	\lambda_{\ell_k}(s/\omega_n)
	-
	\lambda_{\ell_j}(s/\omega_n)
	|
	\le\delta
	\},
	\]
	with the convention $\inf\varnothing=\infty$, and
	$\tau_{n,\delta}=\infty$ when $m=1$.
	In words, $\tau_{n,\delta}$ is the first time at which two of the selected eigenvalues, while both are still inside $J$, become $\delta$-close to one another; before $\tau_{n,\delta}$ every pair is separated by a physical distance larger than $\delta$. Our aim is to prove that
	\begin{equation}\label{aimofstep1}
	\lim_{\delta\downarrow0}
	\limsup_{n\to\infty}
	\mathbb P(
	\tau_{n,\delta}\le T
	\mid N_n(J_1)=m)
	=0.
	\end{equation}
	Set
	\[
	A_{n,\delta}
	=
	\{
	\exists\, k\ne j:
	\xi_{k,n}(0),\xi_{j,n}(0)\in J_1,\
	|\lambda_k(0)-\lambda_j(0)|\le 3\delta
	\}
	\]
	and
	\[
	D_{n,\delta}
	=
	\biggl\{
	\sum_{\xi_{k,n}(0)\in J_1}
	\sup_{s\le T\wedge\sigma_{k,n}}
	|\lambda_k(s/\omega_n)-\lambda_k(0)|^2
	\ge\delta^2
	\biggr\}.
	\]
	We first show that
	\begin{equation}\label{eq:tau-contained}
		\{\tau_{n,\delta}\le T\}
		\subset
		A_{n,\delta}\cup D_{n,\delta}.
	\end{equation}
	Indeed, on $A_{n,\delta}^c\cap D_{n,\delta}^c$, for every pair
	$k\ne j$ and every $s\le T\wedge\sigma_{k,n}\wedge\sigma_{j,n}$, the
	triangle inequality gives
	\[
	\begin{aligned}
		|
		\lambda_{\ell_k}(s/\omega_n)
		-
		\lambda_{\ell_j}(s/\omega_n)
		|
		&\ge
		|\lambda_{\ell_k}(0)-\lambda_{\ell_j}(0)|
		-
		|\lambda_{\ell_k}(s/\omega_n)-\lambda_{\ell_k}(0)|
		-
		|\lambda_{\ell_j}(s/\omega_n)-\lambda_{\ell_j}(0)|
		\\
		&>
		3\delta-\delta-\delta
		=
		\delta,
	\end{aligned}
	\]
	since on $D_{n,\delta}^c$ each individual displacement is $<\delta$.
	Hence no pair comes within $\delta$ before time $T$, which
	is \eqref{eq:tau-contained}. It therefore suffices to estimate
	$\mathbb P(A_{n,\delta})$ and $\mathbb P(D_{n,\delta})$ separately.
	
	\emph{Estimate of $A_{n,\delta}$.} Choose
	$\arg\lambda_k(0)\in[0,2\pi)$ and define the circular angular distance
	\[
	d_{\mathbb T}(\theta,\phi)
	=
	\min\bigl\{
	|\theta-\phi|,
	\,2\pi-|\theta-\phi|
	\bigr\},
	\qquad \theta,\phi\in[0,2\pi).
	\]
	Writing $\lambda_k(0)=r_ke^{i\theta_k}$ and $\lambda_j(0)=r_je^{i\theta_j}$,
	\[
	|\lambda_k(0)-\lambda_j(0)|^2
	=
	(r_k-r_j)^2
	+
	4r_kr_j\sin^2\frac{d_{\mathbb T}(\theta_k,\theta_j)}{2}.
	\]
	For eigenvalues in the window $J_1$, the moduli are bounded below by
	$1/2$ for all large $n$ by Lemma~\ref{lem:eigenvalue-dynamics}(iii),
	so $4r_k r_j\ge1$ and hence
	\[
	|\lambda_k(0)-\lambda_j(0)|
	\ge
	\sin\frac{d_{\mathbb T}(\theta_k,\theta_j)}{2}.
	\]
	For $3\delta\le1/2$, using $\arcsin x\le2x$ for $0\le x\le\frac12$,
	the condition $|\lambda_k(0)-\lambda_j(0)|\le3\delta$ implies
	$d_{\mathbb T}(\theta_k,\theta_j)\le12\delta$. Therefore
	\[
	A_{n,\delta}
	\subset
	\{
	\exists\, k\ne j:
	\lambda_k(0),\lambda_j(0)\in \mathcal W_n(J_1),\
	d_{\mathbb T}
	(\arg\lambda_k(0),\arg\lambda_j(0))
	\le12\delta\},
	\]
	and the two-point correlation function of the determinantal process
	gives
	\[
	\begin{aligned}
		\mathbb P(A_{n,\delta})
		&\le
		\int_{\mathcal W_n(J_1)}
		\int_{\mathcal W_n(J_1)}
		\mathbf 1_{\{d_{\mathbb T}(\arg z,\arg w)\le12\delta\}}
		\det
		\begin{pmatrix}
			K_n(z,z) &   K_n(z,w)\\
			K_n(w,z) &   K_n(w,w)
		\end{pmatrix}
		\,d^2z\,d^2w\\
		&\le
		\int_{\mathcal W_n(J_1)}
		\int_{\mathcal W_n(J_1)}
		\mathbf 1_{\{d_{\mathbb T}(\arg z,\arg w)\le12\delta\}}
		K_n(z, z) K_n(w, w)
		\,d^2z\,d^2w.
	\end{aligned}
	\]
	Since $K_n(z,z)$ depends only on $|z|$, the angular integral equals
	\[
	\int_0^{2\pi}\int_0^{2\pi}
	\mathbf 1_{\{d_{\mathbb T}(\theta,\phi)\le12\delta\}}
	\,d\theta\,d\phi
	=
	48\pi\delta,
	\]
	while the radial part factors:
	\[
	\mathbb P(A_{n,\delta})
	\le
	48\pi\delta
	\biggl(
	\int_{a_n-b_na}^{a_n+b_nb}
	K_n(r,r)\,r\,dr
	\biggr)^2
	=
	\frac{12}{\pi}\,
	\delta\,
	\bigl(\mathbb E N_n(J_1)\bigr)^2,
	\]
	using
	$$\mathbb E N_n(J_1)=\int_{\mathcal W_n(J_1)}K_n(z,z)\,d^2z
	=2\pi\int_{a_n-b_na}^{a_n+b_nb}K_n(r,r)\,r\,dr.$$
	Since $\mathbb E N_n(J_1)=O(1)$ by Lemma~\ref{lem:static}(ii), we
	conclude that $\mathbb P(A_{n,\delta})\lesssim\delta$, and
	\eqref{eq:cond-bound} together with \eqref{eq:count-probability} gives
	\begin{equation}\label{eq:initial-separation}
		\mathbb P(A_{n,\delta}\mid N_n(J_1)=m)
		\lesssim\delta
	\end{equation}
	for all sufficiently large $n$.
	
	\emph{Estimate of $D_{n,\delta}$.}
	Integrating \eqref{eq:eig-SDE},
	\begin{equation}\label{eq:lambda-displacement}
		\lambda_k(s/\omega_n)-\lambda_k(0)
		=
		Z_k(s/\omega_n)
		-\frac12\int_0^{s/\omega_n}\lambda_k(t)\,dt.
	\end{equation}
	By Lemma~\ref{lem:stopped-square-integrability} with
	$\tau=\sigma_{k, n}$, each process
	$Z_k((s\wedge\sigma_{k,n})/\omega_n)$ is a square-integrable
	martingale. Since $\{\xi_{k,n}(0)\in J_1\}\in\mathcal F_0$,
	the process
	\[
	\mathbf 1_{\{\xi_{k,n}(0)\in J_1\}}
	Z_k((s\wedge\sigma_{k, n})/\omega_n)
	\]
	is also a square-integrable martingale. Applying Doob's $L^2$
	maximal inequality and the martingale isometry to these processes,
	then summing over $i$ and using \eqref{eq:eig-bracket}, we obtain
	\begin{align}\label{doob}
		\mathbb E\sum_{\xi_{k,n}(0)\in J_1}
		\sup_{s\le T\wedge\sigma_{k,n}}
		\bigl|Z_k(s/\omega_n)\bigr|^2
		&\le 4\,\mathbb E\sum_{\xi_{k,n}(0)\in J_1}
		\bigl\langle Z_k,\overline{Z_k}\bigr\rangle_
		{(T\wedge\sigma_{k,n})/\omega_n}\notag\\
		&=\frac{4}{n\omega_n}\,
		\mathbb E\sum_{\xi_{k,n}(0)\in J_1}
		\int_0^{T\wedge\sigma_{k,n}}O_{kk}(s/\omega_n)\,ds
		\notag\\
		&\le \frac{4}{n\omega_n}\,
		\mathbb E\int_0^T
		\sum_{\xi_{k,n}(s)\in J}O_{kk}(s/\omega_n)\,ds
		\lesssim \omega_n^{-2},
	\end{align}
	where the enlargement uses that $\xi_{k, n}(s)\in J$ for
	$s<\sigma_{k, n}$, and the last step follows from
	\eqref{eq:window-overlap-bound} and
	$\kappa_n/(n\omega_n)=\omega_n^{-2}$.
 For the drift term,
	$|\lambda_k(s/\omega_n)|\sim1$ whenever $s<\sigma_{k,n}$ by
	Lemma~\ref{lem:eigenvalue-dynamics}(iii), so pathwise
	\begin{equation}\label{eq:drift-bound}
		\sup_{s\le T\wedge\sigma_{k,n}}
		\biggl|
		\frac12\int_0^{s/\omega_n}\lambda_k(t)\,dt
		\biggr|^2
		\lesssim
		\frac{1}{\omega_n^2}.
	\end{equation}
	Combining
	\eqref{eq:lambda-displacement}--\eqref{eq:drift-bound} via
	$(a+b)^2\le2(a^2+b^2)$ yields
	\[
	\mathbb E
	\sum_{\xi_{k,n}(0)\in J_1}
	\sup_{s\le T\wedge\sigma_{k,n}}
	|\lambda_k(s/\omega_n)-\lambda_k(0)|^2
	\lesssim
	\frac{1}{\omega_n^2}.
	\]
	Markov's inequality gives
	$$\mathbb P(D_{n,\delta})=\mathbb P(\sum_{\xi_{k,n}(0)\in J_1}
	\sup_{s\le T\wedge\sigma_{k,n}}
	|\lambda_k(s/\omega_n)-\lambda_k(0)|^2
	\ge\delta^2)\lesssim(\omega_n^2\delta^2)^{-1},$$ and
	\eqref{eq:cond-bound} with \eqref{eq:count-probability} transfers this
	to the conditional law:
	\begin{equation}\label{eq:small-displacement}
		\mathbb P(D_{n,\delta}\mid N_n(J_1)=m)
		\lesssim
		\frac{1}{\omega_n^2\delta^2}.
	\end{equation}
	
	Combining \eqref{eq:tau-contained}, \eqref{eq:initial-separation} and
	\eqref{eq:small-displacement},
	\[
	\mathbb P(
	\tau_{n,\delta}\le T
	\mid N_n(J_1)=m)
	\lesssim
	\delta
	+
	\frac{1}{\omega_n^2\delta^2}.
	\]
	For every fixed $\delta>0$, letting $n\to\infty$ gives
	\begin{equation}\label{eq:tau-small}
		\limsup_{n\to\infty}
		\mathbb P(
		\tau_{n,\delta}\le T
		\mid N_n(J_1)=m)
		\lesssim\delta,
	\end{equation}
	and letting $\delta\downarrow0$ completes the verification of \eqref{aimofstep1} in Step~1.
	
	\medskip
	\noindent
	\textbf{Step 2. Convergence before the separation cutoff.}
	Fix $\delta>0$ and put
	\[
	\nu_k=\sigma_{k,n}\wedge\tau_{n,\delta}.
	\]
	Let $ \widehat W_1,\ldots, \widehat W_m$ be independent standard real Brownian motions,
	independent of the matrix process, and define
	\[
	\widehat H_{k,n}(t)
	=
	H_{\ell_k, n}(t\wedge\nu_k)
	+\sqrt2\int_0^t\mathbf1_{\{s>\nu_k\}}\,d\widehat W_k(s),
	\]
	with $H_{\ell_k,n}$ being given in Lemma~\ref{lem:eigenvalue-dynamics}. Set
	\begin{equation}\label{eq:xihat-def}
		\widehat\xi_{\ell_k, n}(t)
		=
		\xi_{\ell_k,n}(0)+\widehat H_{k,n}(t)-t+R_{k,n}(t),	
	\end{equation}
	where $R_{k,n}(t)
		=
		\int_0^{t\wedge\nu_k}
		\bigl(
		1-r_{\ell_k}(s)
		+\frac{O_{\ell_k\ell_k}(s/\omega_n)}{2nr_{\ell_k}(s)}
		\bigr)\,ds$ and $r_{\ell_k}(s)=a_n+b_n\xi_{\ell_k,n}(s)$. Integrating \eqref{eq:scaled-radial-SDE} for $\ell_k$ gives
		\[
		\xi_{\ell_k,n}(t)
		=
		\xi_{\ell_k,n}(0)
		+
		H_{\ell_k,n}(t)
		+
		\int_0^t
		\bigl(-r_{\ell_k}(s)+O_{\ell_k\ell_k}(s/\omega_n)/(2nr_{\ell_k}(s))\bigr)\,ds.
		\]
		Since $\widehat H_{k,n}(t)=H_{\ell_k,n}(t)$ and $t\wedge\nu_k=t$ for $t\le\nu_k$,
		the two right-hand sides coincide, whence
		\begin{equation}\label{eq:xi-xihat}
			\widehat\xi_{\ell_k,n}(t)=\xi_{\ell_k,n}(t),
			\qquad 0\le t\le \nu_k.
		\end{equation} The goal of this step
	is 
	the following convergence 
	\begin{equation}\label{eq:auxiliary-path-convergence}
		\mathcal L\bigl(
		(\widehat\xi_{\ell_1,n},\ldots,\widehat\xi_{\ell_m,n})
		\mid N_n(J_1)=m
		\bigr)
		\Rightarrow
		\mathcal L\bigl(
		(M_1,\ldots,M_m)\mid\mathcal N(J_1)=m
		\bigr)
	\end{equation}
	in $C([0,T],\mathbb R^m)$. We prove in turn that
	the martingales $\widehat H_{k, n}$ converge to independent Brownian
	motions, that these are independent of the limiting initial positions,
	and that the drift errors $R_{k, n}$ vanish uniformly.
	
	Use the filtration generated by the matrix process together with the
	additional Brownian motions. By the conditioning facts established
	above, the $\widehat H_{k, n}$ are continuous locally
	square-integrable martingales under the conditional law, and
	\[
	d\langle\widehat H_{k,n}, \widehat H_{j,n}\rangle_s
	=
	\mathbf1_{\{s\le\nu_k\wedge\nu_j\}}
	\,d\langle H_{\ell_k, n},H_{\ell_j,n}\rangle_s
	+2\mathbf1_{\{k=j\}}\mathbf1_{\{s>\nu_k\}}\,ds,
	\]
	since the Brownian continuations are mutually orthogonal and
	orthogonal to the original martingales.
	
	For $k=j$, \eqref{eq:scaled-radial-bracket} gives
	$d\langle H_{\ell_k,n}\rangle_s
	=2O_{\ell_k\ell_k}(s/\omega_n)\kappa_n^{-1}\,ds$, and hence
	\[
	\sup_{t\le T}
	|\langle\widehat H_{k,n}\rangle_t-2t|
	\le
	2\int_0^T\mathbf1_{\{s<\nu_k\}}
	|O_{\ell_k\ell_k}(s/\omega_n)/\kappa_n-1|\,ds
	\le
	2\int_0^T
	\sum_{\xi_{j, n}(s)\in J}
	|O_{jj}(s/\omega_n)/\kappa_n-1|\,ds,
	\]
	because $s<\nu_k$ implies $\xi_{\ell_k,n}(s)\in J$. The right-hand
	side tends to $0$ in expectation by \eqref{eq:timeL1}, so by
	\eqref{eq:cond-bound} and Markov's inequality the diagonal bracket
	errors vanish in conditional probability.
	
	Now suppose $k\ne j$. Since the Brownian continuations are orthogonal,
	\[
	\langle\widehat H_{k,n},\widehat H_{j,n}\rangle_t
	=
	\int_0^t
	\mathbf 1_{\{s\le\nu_k\wedge\nu_j\}}
	\,d\langle H_{\ell_k,n},H_{\ell_j,n}\rangle_s.
	\]
	If $s<\nu_k\wedge\nu_j$, then both selected particles lie in $J$ and,
	by the definition of $\tau_{n,\delta}$,
	$|\lambda_{\ell_k}(s/\omega_n)-\lambda_{\ell_j}(s/\omega_n)|>\delta$.
	Hence \eqref{eq:scaled-cross-bracket} gives
	\[
	\sup_{t\le T}
	\left|
	\langle\widehat H_{k,n},\widehat H_{j,n}\rangle_t
	\right|
	\le
	2\int_0^T
	\sup_{\substack{q\ne q',\,
			\xi_{q,n}(s),\xi_{q',n}(s)\in J\\
			|\lambda_q(s/\omega_n)-\lambda_{q'}(s/\omega_n)|\ge\delta}}
	\frac{|O_{qq'}(s/\omega_n)|}{\kappa_n}\,ds.
	\]
	The right-hand side tends to zero in expectation by
	Lemma~\ref{lem:D2}, hence in conditional probability by
	\eqref{eq:cond-bound}. Consequently,
	\begin{equation}\label{eq:bracket-convergence}
		\sup_{t\le T}|
		\langle\widehat H_{k,n},\widehat H_{j,n}\rangle_t
		-2t\mathbf1_{\{k=j\}}|
		\longrightarrow0
	\end{equation}
	in probability conditionally on $N_n(J_1)=m$, for all $k, j$.
	
	We now apply the multidimensional martingale functional central limit
	theorem \cite[Theorem~2.1(ii)]{whitt}. Under
	$\mathbb P(\,\cdot\mid N_n(J_1)=m)$, the vector
	\[
	(\widehat H_{1,n},\ldots,\widehat H_{m,n})
	\]
	is an $m$-dimensional continuous locally square-integrable martingale
	starting from zero. Since all its components and their predictable
	quadratic covariations are continuous, the jump conditions in
	\cite[Theorem~2.1(ii)]{whitt} are automatically satisfied, and
	\eqref{eq:bracket-convergence} identifies the limiting covariance
	matrix as $2{\rm I}_m$. Hence, under $\mathbb P(\,\cdot\mid N_n(J_1)=m),$
	\[
	(\widehat H_{1,n},\ldots, \widehat H_{m,n})\Longrightarrow \sqrt2(W_1, \cdots, W_m),  
	\] where $(W_1, \cdots, W_m)$ is an $m$-dimensional standard Brownian motion. 
	
	We next prove joint convergence with the initial positions and the
	independence in the limit. By \eqref{eq:cond-law},
	\[
	\mathcal L\bigl(
	(\xi_{\ell_1,n}(0),\ldots,\xi_{\ell_m,n}(0))
	\mid N_n(J_1)=m
	\bigr)
	\Rightarrow
	\mathcal L\bigl(
	(u_1,\ldots,u_m)\mid\mathcal N(J_1)=m
	\bigr).
	\]
It remains only to show that the limiting initial configuration is independent of the limiting Brownian motions. To this end, let \(g\) be a bounded continuous function on \(\mathbb R^m\) with \(\inf g>0\), and define a probability measure \(\mathbb Q_{n,g}\) by
\[
\frac{d\mathbb Q_{n,g}}{d\widetilde{\mathbb P}}
=
\frac{g(\xi_{\ell_1,n}(0),\ldots,\xi_{\ell_m,n}(0))}
{\mathbb E_{\widetilde{\mathbb P}}[
	g(\xi_{\ell_1,n}(0),\ldots,\xi_{\ell_m,n}(0))]},
\qquad
\widetilde{\mathbb P}:=
\mathbb P(\,\cdot\mid N_n(J_1)=m).
\]
Since the Radon--Nikodym density \(d\mathbb Q_{n,g}/d\widetilde{\mathbb P}\) depends only on the initial configuration, it is \(\mathcal F_0\)-measurable. Consequently, the change of measure from \(\widetilde{\mathbb P}\) to \(\mathbb Q_{n,g}\) preserves the continuous local martingale property of the auxiliary processes. Furthermore, their quadratic covariations remain unchanged, since they are defined pathwise.

On the other hand, the Radon--Nikodym density is bounded above by the finite constant \(\|g\|_\infty/\inf g\). Hence, the probability under \(\mathbb Q_{n,g}\) of any event is bounded by \(\|g\|_\infty/\inf g\) times its probability under \(\widetilde{\mathbb P}\). It follows that the bracket convergence in \(\eqref{eq:bracket-convergence}\) also holds in \(\mathbb Q_{n,g}\)-probability. We may therefore apply the martingale functional central limit theorem under \(\mathbb Q_{n,g}\) to obtain
\[
(\widehat H_{1,n},\ldots,\widehat H_{m,n})
\Longrightarrow
\sqrt{2}\,(W_1,\ldots,W_m)
\qquad\text{under }\mathbb Q_{n,g},
\]
where \(W_1,\ldots,W_m\) are independent standard Brownian motions.
For a bounded continuous functional
	$F:C([0,T],\mathbb R^m)\to\mathbb R$, we thus have
	\begin{align}
		&\quad \mathbb E\bigl[g(\xi_{\ell_1,n}(0),\ldots,\xi_{\ell_m,n}(0))
		F(\widehat H_{1,n},\ldots,\widehat H_{m,n})
		\mid N_n(J_1)=m\bigr]\notag\\
		&=\mathbb E\bigl[g(\xi_{\ell_1,n}(0),\ldots,\xi_{\ell_m,n}(0))
		\mid N_n(J_1)=m\bigr]\,
		\mathbb E_{\mathbb Q_{n,g}}
		\bigl[F(\widehat H_{1,n},\ldots,\widehat H_{m,n})\bigr]\notag\\
		&\to
		\mathbb E\bigl[g(u_1,\ldots,u_m)\mid\mathcal N(J_1)=m\bigr]\,
		\mathbb E F(\sqrt2 W_1,\ldots,\sqrt2 W_m).
		\label{eq:factorization}
	\end{align}
	For a general bounded continuous $g$, pick $C>-\inf g$ and apply
	\eqref{eq:factorization} to $g+C$; subtracting the identity for the
	constant $C$ extends \eqref{eq:factorization} to all such $g$. Since
	both marginal sequences are tight, \eqref{eq:factorization} identifies
	every subsequential limit of the joint distribution as the product
	measure
	\[
	\mathcal L\bigl((u_1,\ldots,u_m)\mid\mathcal N(J_1)=m\bigr)
	\otimes
	\mathcal L\bigl(\sqrt2 W_1,\ldots,\sqrt2 W_m\bigr).
	\]
	Thus the joint sequence converges to this product, proving that the
	limiting Brownian motions are independent of the initial positions.	
	
	It remains to control the drift in \eqref{eq:xihat-def}. Since $J$ is
	bounded, $\sup_{u\in J}|1-a_n-b_nu|\to0$, and $r_{\ell_k}(s)\ge1/2$
	for large $n$ whenever $s<\nu_k$ by
	Lemma~\ref{lem:eigenvalue-dynamics}(iii). Pathwise, therefore,
	\[
	\sum_{k=1}^m\sup_{t\le T}|R_{k,n}(t)|
	\le
	mT\sup_{u\in J}|1-a_n-b_nu|
	+\frac1n\int_0^T
	\sum_{\xi_{j,n}(s)\in J}
	O_{jj}(s/\omega_n)\,ds.
	\]
	Taking conditional expectations via \eqref{eq:cond-bound} and using
	\eqref{eq:window-overlap-bound},
	\[
	\begin{aligned}
		\mathbb E\biggl[
		\sum_{k=1}^m\sup_{t\le T}|R_{k,n}(t)|
		\,\biggm|\,N_n(J_1)=m
		\biggr]
		&\lesssim
		mT\sup_{u\in J}|1-a_n-b_nu|
		+\frac{\kappa_n}{n\,\mathbb P(N_n(J_1)=m)}
		\longrightarrow0,
	\end{aligned}
	\]
	since $\kappa_n/n=\omega_n^{-1}\to0$ and
	$\mathbb P(N_n(J_1)=m)\to\mathbb P(\mathcal N(J_1)=m)>0$. By Markov's
	inequality,
	\[
	\max_{1\le k\le m}\sup_{t\le T}|R_{k,n}(t)|
	\longrightarrow0
	\quad\text{in probability, conditionally on }N_n(J_1)=m.
	\]
	Combining this with the joint convergence of the initial positions and
	the auxiliary martingales proved above, and applying Slutsky's theorem
	to the continuous addition map on $C([0,T],\mathbb R^m)$, we obtain
	\begin{equation}\label{eq:auxiliary-path-convergence}
		\mathcal L\bigl(
		(\widehat\xi_{\ell_1,n},\ldots,\widehat\xi_{\ell_m,n})
		\mid N_n(J_1)=m
		\bigr)
		\Rightarrow
		\mathcal L\bigl(
		(M_1,\ldots,M_m)\mid\mathcal N(J_1)=m
		\bigr)
	\end{equation}
	in $C([0,T],\mathbb R^m)$.

	\medskip
	\noindent
	\textbf{Step 3. Stopping at the boundary and removing the separation
		cutoff.}
In the previous step, we established the weak convergence in \eqref{eq:auxiliary-path-convergence}. We now apply the continuous mapping theorem to prove the weak convergence of the corresponding stopped processes. We first identify a condition under which the stopping map is continuous.

Recall that $J=(-c,d)$ and $J_1\Subset J$, so that
$\overline J=[-c,d]$ and $\partial J=\{-c,d\}$. For
$x=(x_1,\ldots,x_m)\in C([0,T],\mathbb R^m)$, define
\[
y_k(x)=\inf\{t\in[0,T]:x_k(t)\notin J\},
\qquad\text{with }\inf\varnothing:=T,
\]
and define the stopping map
\[
\zeta(x_1,\ldots,x_m)
=
\bigl(x_1(\cdot\wedge y_1(x)),\ldots,
x_m(\cdot\wedge y_m(x))\bigr).
\]

We first show that $\zeta$ is continuous at every $x$ such that each
coordinate starts in $J$ and, whenever $y_k(x)<T$, every right
neighbourhood of $y_k(x)$ contains some $r$ for which
$x_k(r)\notin\overline J$. Let $x^n\to x$ in
$C([0,T],\mathbb R^m)$ and fix $k\in\{1,\ldots,m\}$. We first prove
that $y_k(x^n)\to y_k(x)$.

For any $t<y_k(x)$, the path $x_k$ stays in $J$ on $[0,t]$. Since
$x_k([0,t])$ is a compact subset of $J$,
\[
\rho:=\operatorname{dist}(x_k([0,t]),J^c)>0.
\]
Uniform convergence implies that, for all sufficiently large $n$,
\[
\sup_{s\le T}|x_k^n(s)-x_k(s)|<\rho/2.
\]
Thus $x_k^n$ stays in $J$ on $[0,t]$, so $y_k(x^n)\ge t$. Letting
$t\uparrow y_k(x)$ gives
\[
\liminf_{n\to\infty}y_k(x^n)\ge y_k(x).
\]

If $y_k(x)<T$, then for every $\varepsilon>0$ there exists
$r\in(y_k(x),\min\{y_k(x)+\varepsilon,T\}]$ such that
$x_k(r)\notin\overline J$. Since $\overline J^{\,c}$ is open and
$x_k(r)\in\overline J^{\,c}$, some neighbourhood of $x_k(r)$ is
contained in $\overline J^{\,c}$. The convergence $x_k^n(r)\to x_k(r)$
then implies that $x_k^n(r)\in\overline J^{\,c}$ for all sufficiently
large $n$. Hence $y_k(x^n)\le r\le y_k(x)+\varepsilon$, and therefore
\[
\limsup_{n\to\infty}y_k(x^n)\le y_k(x).
\]
Together, these bounds show that $y_k(x^n)\to y_k(x)$. Consequently,
\begin{align*}
	\sup_{t\le T}
	\bigl|x_k^n(t\wedge y_k(x^n))-x_k(t\wedge y_k(x))\bigr|
	&\le
	\sup_{t\le T}|x_k^n(t)-x_k(t)|\\
	&\quad+
	\sup_{t\le T}
	\bigl|x_k(t\wedge y_k(x^n))-x_k(t\wedge y_k(x))\bigr|.
\end{align*}
The first term tends to $0$ by uniform convergence. The second tends
to $0$ because
\[
|t\wedge y_k(x^n)-t\wedge y_k(x)|
\le|y_k(x^n)-y_k(x)|\to0
\]
and $x_k$ is uniformly continuous on $[0,T]$. This holds for every
$i$, so $\zeta(x^n)\to\zeta(x)$ in $C([0,T],\mathbb R^m)$.

We now check that the limiting paths satisfy the stated condition
almost surely. Since $u_k\in J_1\Subset J$, we have $M_k(0)\in J$. On
$\{\sigma_k<T\}$, continuity gives $M_k(\sigma_k)\in\partial J$.
By the strong Markov property at $\sigma_k$,
\[
(M_k(\sigma_k+t)-M_k(\sigma_k))_{t\ge0}
\]
has the law of $(\sqrt2\,\widetilde{W}(t)-t)_{t\ge0}$, where $\widetilde{W}$ is a standard
Brownian motion. Almost surely,
\[
\limsup_{t\downarrow0}\frac{\sqrt2\,\widetilde{W}(t)-t}{t}=+\infty,
\qquad
\liminf_{t\downarrow0}\frac{\sqrt2\,\widetilde{W}(t)-t}{t}=-\infty.
\]
Therefore, if $M_k(\sigma_k)$ is the upper boundary point of $J$,
every right neighbourhood of $\sigma_k$ contains some $r$ such that
$M_k(r)$ lies strictly above that boundary point. If it is the lower
boundary point, every such neighbourhood contains some $r$ such that
$M_k(r)$ lies strictly below that boundary point. Thus $\zeta$ is
almost surely continuous at $(M_1,\ldots,M_m)$ under the limiting
distribution.

Setting
\[
\widehat\sigma_{k,n}
=
y_k(\widehat\xi_{\ell_k,n})
=
\inf\{t\in[0,T]:\widehat\xi_{\ell_{k},n}(t)\notin J\},
\]
the continuous mapping theorem applied to
\eqref{eq:auxiliary-path-convergence} yields
\begin{equation}\label{eq:auxiliary-stopped-convergence}
	\mathcal L\bigl(
	(\widehat\xi_{\ell_{k},n}(\cdot\wedge\widehat\sigma_{k,n}))_{k=1}^m
	\mid N_n(J_1)=m
	\bigr)
	\Rightarrow
	\mathcal L\bigl(
	(M_k(\cdot\wedge\sigma_k))_{k=1}^m
	\mid\mathcal N(J_1)=m
	\bigr).
\end{equation}

By the triangle inequality, for every bounded continuous
$F:C([0,T],\mathbb R^m)\to\mathbb R$,
\begin{align*}
	&\left|
	\mathbb E\!\left[
	F((\xi_{\ell_{k},n}(\cdot\wedge\sigma_{k,n}))_{k=1}^m)
	\mid N_n(J_1)=m\right]
	-
	\mathbb E\!\left[
	F((M_k(\cdot\wedge\sigma_k))_{k=1}^m)
	\mid\mathcal N(J_1)=m\right]
	\right|\\
	&\le
	\left|
	\mathbb E\!\left[
	F((\xi_{\ell_{k},n}(\cdot\wedge\sigma_{k,n}))_{k=1}^m)
	-
	F((\widehat\xi_{\ell_{k},n}(\cdot\wedge\widehat\sigma_{k,n}))_{k=1}^m)
	\mid N_n(J_1)=m\right]
	\right|\\
	&\quad+
	\left|
	\mathbb E\!\left[
	F((\widehat\xi_{\ell_{k},n}(\cdot\wedge\widehat\sigma_{k,n}))_{k=1}^m)
	\mid N_n(J_1)=m\right]
	-
	\mathbb E\!\left[
	F((M_k(\cdot\wedge\sigma_k))_{k=1}^m)
	\mid\mathcal N(J_1)=m\right]
	\right|.
\end{align*}
The second term tends to $0$ as $n\to\infty$ by
\eqref{eq:auxiliary-stopped-convergence}. We now bound the first term.
Recall that $\nu_k=\sigma_{k,n}\wedge\tau_{n,\delta}$. On
$\{\tau_{n,\delta}>T\}$, we have
\[
\nu_k\wedge T=\sigma_{k,n}\wedge T.
\]
By \eqref{eq:xi-xihat}, the auxiliary and original trajectories agree
on $[0,\nu_k]$, and hence on $[0,\sigma_{k,n}\wedge T]$. Therefore,
their first exit times from $J$, truncated at $T$, coincide:
\[
\widehat\sigma_{k,n}=\sigma_{k,n}\wedge T
\qquad\text{on }\{\tau_{n,\delta}>T\}.
\]
It follows again from \eqref{eq:xi-xihat} that
\[
(\widehat\xi_{\ell_{k},n}(\cdot\wedge\widehat\sigma_{k,n}))_{k=1}^m
=
(\xi_{\ell_{k},n}(\cdot\wedge\sigma_{k,n}))_{k=1}^m
\quad\text{in } C([0,T],\mathbb R^m)
\quad\text{on }\{\tau_{n,\delta}>T\}.
\]
Consequently,
\begin{align*}
	&\left|
	\mathbb E\!\left[
	F((\xi_{\ell_{k},n}(\cdot\wedge\sigma_{k,n}))_{k=1}^m)
	-
	F((\widehat\xi_{\ell_{k},n}(\cdot\wedge\widehat\sigma_{k,n}))_{k=1}^m)
	\mid N_n(J_1)=m\right]
	\right|\\
	&\le
	\mathbb E\!\left[
	\left|
	F((\xi_{\ell_{k},n}(\cdot\wedge\sigma_{k,n}))_{k=1}^m)
	-
	F((\widehat\xi_{\ell_{k},n}(\cdot\wedge\widehat\sigma_{k,n}))_{k=1}^m)
	\right|
	\mathbf 1_{\{\tau_{n,\delta}\le T\}}
	\mid N_n(J_1)=m\right]\\
	&\le
	2\|F\|_\infty\,
	\mathbb P(\tau_{n,\delta}\le T\mid N_n(J_1)=m)
	\lesssim\delta.
\end{align*}
The last inequality follows from the boundedness of 
$F$ and the estimate in equation \eqref{eq:tau-small} of step 1.
Letting $\delta\downarrow0$ proves the desired conditional weak
convergence.
\end{proof}

\section{Removal of truncations}
\label{sec:removal}
Proposition~\ref{prop:stopped-trajectories} proves convergence
for a fixed finite set of particles stopped upon exiting a large
interval.  To obtain Theorem~\ref{th:dynamic}, we must remove
three truncations: the restriction to particles starting inside
the window~$J_1$, the stopping at the boundary of the larger
interval~$J$, and the floor~$h$; the latter keeps the truncated
maximum bounded below, so that it is well defined even when no
particle is tracked.  The truncation errors on the limit side
are estimated in Subsection~\ref{subsec:limit-continuity};
Subsection~\ref{subsec:fixed-truncation} proves the convergence
of the truncated process for fixed parameters;
Subsection~\ref{subsec:uniform-entrance} estimates the
corresponding truncation errors on the matrix side; and Subsection~\ref{subsec:completion-thm1} assembles
the three pieces to prove Theorem~\ref{th:dynamic}.

\subsection{Truncation errors in the limit process}
\label{subsec:limit-continuity}

This subsection estimates, on the limit side, the truncation
errors that will be matched on the matrix side in
Subsection.  We also verify that the limiting maximum process
$M$ is a well-defined $C([0,T],\mathbb R)$-valued random element.

Recall that the limit process $M$ is constructed from a Poisson
process $\{u_j\}$ on $\mathbb R$ with intensity $e^{-u}\,du$,
where each point $u_j$ carries an independent standard Brownian motion
$W_j$. Writing
\[
M_j(t)=u_j+\sqrt2 W_j(t)-t,
\]
the process
\[
M(t)=\sup_{j\ge1}M_j(t)
\]
is a Brown--Resnick max-stable process of the form considered
in Kabluchko, Schlather and de Haan~\cite{Kabluchko2009}.
By \cite[Proposition~13]{Kabluchko2009}, $M$ is almost surely finite and
sample-continuous on $[0,T]$.  In particular,
\begin{equation}\label{eq:limit-lower-bound}
	\lim_{h\to-\infty}
	\mathbb P\bigl(\inf_{0\le t\le T}M(t)\le h\bigr)=0.
\end{equation}

\medskip
\noindent\emph{Truncation errors.}
Fix truncation parameters satisfying
\begin{equation}\label{eq:truncation-params-limit}
	0<a<c,\qquad h<b,\qquad J_1=(-a,b),\qquad J=(-c,d),\quad -c<-a<b<d.
\end{equation}
Define the truncated maximum process
\[
M^{\mathrm{tr}}(t)
=\max\big\{
h,\;
\max_{1\le i\le\mathcal N(J_1)}
M_i(t\wedge\sigma_i)
\big\},
\]
where the inner maximum runs over the particles starting in $J_1$,
and $\sigma_i$ is the first exit time of $M_i$ from $J$. The pin $\max\{h,\cdot\}$ guarantees that $M^{\mathrm{tr}}$ is a
well-defined element of $C([0,T],\mathbb R)$ even when
$\mathcal N(J_1)=0$.
\medskip

\noindent\emph{When do $M$ and $M^{\mathrm{tr}}$ differ?}
The truncated process $M^{\mathrm{tr}}$ can differ from $M$
only through one of the following mechanisms:
\begin{itemize}
	\item[(i)] the true maximum dips below the floor $h$, so the
	pin $\max\{h,\cdot\}$ raises the truncated value;
	\item[(ii)] a particle initially above $b$ contributes to the
	true maximum at some time;
	\item[(iii)] a particle initially below $-a$ rises above $h$
	at some time and thereby competes for the true maximum;
	\item[(iv)] a particle starting in $J_1$ exits $J$ through the
	lower endpoint $-c$ before time $T$;
	\item[(v)] a particle starting in $J_1$ exits $J$ through the
	upper endpoint $d$ before time $T$.
\end{itemize}
Event~(i) is controlled by \eqref{eq:limit-lower-bound}.
Events (ii)--(v) are estimated below; each contributes a term that vanishes as the truncation
parameter is sent to infinity.

Event~(ii) concerns particles with initial position above $b$.
Because the intensity of the Poisson process is $e^{-u}\,du$,
the expected number of such particles is
\begin{equation}\label{eq:E2-limit}
	\mathbb E\,\mathcal N([b,\infty))=e^{-b}\longrightarrow0
	\qquad(b\to\infty).
\end{equation}

Event~(iii) concerns particles with $u_j<-a$ whose trajectories
exceed $h$ on $[0,T]$.  Let
\[
\beta_T:=\sup_{0\le t\le T}(\sqrt2\,W(t)-t).
\]
We note the pointwise bound
$\sqrt2\,W(t)-t\le\sqrt2\,W(t)$ for every $t\in[0,T]$;
taking the supremum gives
$\beta_T\le\sqrt2\sup_{0\le t\le T}W(t)$.
By the reflection principle,
$\sup_{0\le t\le T}W(t)\overset{d}{=}|W(T)|$, where
$W(T)\sim N(0, T).$ 
An explicit computation gives
\[
\mathbb E e^{\beta_T}
\le\mathbb E e^{\sqrt2\,|W(T)|}
=2e^T\Phi(\sqrt{2T})
<\infty,
\]
where $\Phi$ is the standard normal distribution function.

By the marked Campbell formula,
\[
\mathbb E\sum_{u_j<-a}
\mathbf1_{\{\sup_{t\le T}M_j(t)>h\}}
=\int_{-\infty}^{-a}e^{-u}\,\mathbb P(u+\beta_T>h)\,du.
\]
Applying Tonelli's theorem to the non-negative integrand
$e^{-u}\mathbf1_{\{u+\beta_T>h\}}$, the integral over the whole
line is finite:
\[
\int_{-\infty}^{+\infty}e^{-u}\,\mathbb P(u+\beta_T>h)\,du
=\mathbb E[\int_{h-\beta_T}^{+\infty}e^{-u}\,du]
=\mathbb E\bigl[e^{\beta_T-h}\bigr]
=e^{-h}\,\mathbb E e^{\beta_T}
<\infty.
\]
Since the integrand $u\mapsto e^{-u}\mathbb P(u+\beta_T>h)$ is
non-negative and integrable on $\mathbb R$, its integral over
the tail region $(-\infty,-a]$ tends to zero as
$a\to+\infty$.  Hence
\begin{equation}\label{eq:E1-limit}
	\lim_{a\to+\infty}
	\mathbb E\sum_{u_j<-a}
	\mathbf1_{\{\sup_{t\le T}M_j(t)>h\}}=0.
\end{equation}
Thus particles initially far below $-a$ are asymptotically
irrelevant for the maximum.

Event~(iv) concerns particles starting in $J_1$ that hit $-c$
before time $T$.  The marked Campbell formula again yields,
\begin{equation}\label{h-}
	\mathbb E[
	\sum_{u_j\in J_1}
	\mathbf1_{\{
		\min\limits_{0\le s\le T}M_j(s)\le -c
		\}}
	]
	=
	\int_{-a}^b e^{-u}\,
	\mathbb P\{
	\inf_{0\le s\le T}(u+\sqrt2\,W(s)-s)\le -c
	\}du.
\end{equation}
Suppose $c>a+T$.  If
$\inf_{0\le s\le T}(u+\sqrt2\,W(s)-s)\le -c$ for some
$u\in[-a,b]$, then there exists $0\le s\le T$ such that
\[
\sqrt2\,W(s)\le -c-u+s\le -c+a+T,
\]
where the second inequality uses $u\ge -a$ and $s\le T$.
Consequently,
\[
\inf_{0\le s\le T}W(s)\le-\frac{c-a-T}{\sqrt2}.
\]
By the reflection principle,
$\inf_{0\le s\le T}W(s)\overset{d}{=}-|W(T)|$, so
\[
\mathbb P\{
\inf_{0\le s\le T}(u+\sqrt2\,W(s)-s)\le -c
\}
\le
\mathbb P\{
\inf_{0\le s\le T}W(s)\le-\frac{c-a-T}{\sqrt2}
\}
=
2\,\Phi(-\frac{c-a-T}{\sqrt{2T}}),
\]
valid uniformly for all $u\in[-a,b]$.
Integrating,
\begin{equation}\label{eq:E3-limit}
	\int_{-a}^b e^{-u}\,
	\mathbb P\{
	\inf_{0\le s\le T}(u+\sqrt2\,W(s)-s)\le -c
	\}du
	\le
	2(e^{a}-e^{-b})
	\Phi(-\frac{c-a-T}{\sqrt{2T}})
	\longrightarrow0
	\quad(c\to\infty).
\end{equation}

Event~(v) concerns particles starting in $J_1$ that hit $d$
before time $T$.  Similarly, by the marked Campbell formula,
\[
\mathbb E[
\sum_{u_j\in J_1}
\mathbf1_{\{
	\max\limits_{0\le s\le T}M_j(s)\ge d
	\}}
]
=
\int_{-a}^b e^{-u}\,
\mathbb P\{
\sup_{0\le s\le T}(u+\sqrt2\,W(s)-s)\ge d
\}du.
\]
If $\sup_{s\le T}(u+\sqrt2\,W(s)-s)\ge d$ for some
$u\in[-a,b]$, then
\[
\sup_{s\le T}W(s)
\ge\frac{d-u}{\sqrt2}
\ge\frac{d-b}{\sqrt2}.
\]
The reflection principle gives
\[
\mathbb P\{
\sup_{0\le s\le T}(u+\sqrt2\,W(s)-s)\ge d
\}\le \mathbb P\{
\sup_{0\le s\le T}W(s)\ge \frac{d-b}{\sqrt2}
\}
=
2\Phi(-\frac{d-b}{\sqrt{2T}}),
\]
and integrating yields
\begin{equation}\label{eq:E4-limit}
	\int_{-a}^b e^{-u}\,
	\mathbb P\{
	\sup_{0\le s\le T}(u+\sqrt2\,W(s)-s)\ge d
	\}du
	\le
	2(e^{a}-e^{-b})
	\Phi(-\frac{d-b}{\sqrt{2T}})
	\longrightarrow0
	\quad(d\to\infty).
\end{equation}

The estimates
\eqref{eq:E2-limit}, \eqref{eq:E1-limit}, \eqref{eq:E3-limit}
and \eqref{eq:E4-limit}, together with
\eqref{eq:limit-lower-bound}, show that
\begin{equation}\label{eq:limit-truncation-vanish}
	\lim_{h\to-\infty}\lim_{a\to\infty}\lim_{b\to\infty}
	\lim_{c\to\infty}\lim_{d\to\infty}
	\mathbb P\bigl(M^{\mathrm{tr}}\neq M\text{ on }[0,T]\bigr)=0.
\end{equation}

\subsection{Convergence with fixed truncations}
\label{subsec:fixed-truncation}

We now prove that, for every fixed choice of the truncation
parameters, the truncated matrix-side process converges to its
limit counterpart; the truncation errors on the two sides are
estimated in Subsections~\ref{subsec:limit-continuity}
and~\ref{subsec:uniform-entrance}, and everything is assembled
in Subsection~\ref{subsec:completion-thm1}.

We return to the initial ordering used in
Proposition~\ref{prop:stopped-trajectories}, and fix truncation
parameters as in \eqref{eq:truncation-params-limit}; recall that
$J_1$ is the observation window and $J\supset J_1$ is a larger
safety interval.  Using the exit times associated with this $J$,
define the matrix-side truncated maximum process
\[
\mathcal R_n^{\mathrm{tr}}(t)
=
\max\left\{
h,\,
\max_{1\le k\le N_n(J_1)}
\xi_{\ell_k,n}(t\wedge\sigma_{k,n})
\right\},
\]
the exact analogue of $M^{\mathrm{tr}}$ from
Subsection~\ref{subsec:limit-continuity}.
When the corresponding count is zero, the process is the constant
path $h$. Thus both processes take values in $C([0,T],\mathbb R)$.
For each fixed $m\ge1$, the map
$\Phi_m\colon C([0,T],\mathbb R^m)\to C([0,T],\mathbb R)$
defined by
\[
\Phi_m(x_1,\dots,x_m)(t)
:=
\max\left\{\,h,\;x_1(t),\dots,x_m(t)\right\}
\]
is Lipschitz continuous with constant $1$:
\[
\|\Phi_m(\mathbf x)-\Phi_m(\mathbf z)\|_\infty
\le
\max_{1\le i\le m}\|x_i-z_i\|_\infty
\le\|\mathbf x-\mathbf z\|_\infty.
\]
By Proposition~\ref{prop:stopped-trajectories} and the continuous
mapping theorem, for every fixed $m$ we have
\begin{equation}\label{eq:conditional-convergence-truncated}
	\mathcal L\bigl(\mathcal R_n^{\mathrm{tr}}\mid N_n(J_1)=m\bigr)
	\;\Rightarrow\;
	\mathcal L\bigl(M^{\mathrm{tr}}\mid\mathcal N(J_1)=m\bigr)
	\quad\text{in }C([0,T],\mathbb R).
\end{equation}

To remove the conditioning, fix a bounded continuous test function
$F\in C_b(C([0,T],\mathbb R))$ and a truncation level
$q\in\mathbb N$.  By the law of total expectation,
\[
\begin{aligned}
	\mathbb E\!\left[F\bigl(\mathcal R_n^{\mathrm{tr}}\bigr)\right]
	&=\sum_{m=0}^{q}
	\mathbb E\!\left[F\bigl(\mathcal R_n^{\mathrm{tr}}\bigr)
	\;\middle|\; N_n(J_1)=m\right]
	\mathbb P\bigl(N_n(J_1)=m\bigr)+
	\mathbb E\!\left[F\bigl(\mathcal R_n^{\mathrm{tr}}\bigr)
	\mathbf 1_{\{N_n(J_1)>q\}}\right],
\end{aligned}
\]
and analogously for $\mathbb E[F(M^{\mathrm{tr}})]$ with
$\mathcal N(J_1)$ in place of $N_n(J_1)$.

For each fixed $m\le q$, the conditional expectations converge
by \eqref{eq:conditional-convergence-truncated}, and the
probabilities converge by the static first-moment limit
$N_n(J_1)\Rightarrow\mathcal N(J_1)$.  Hence, for every fixed $q$,
\[
\begin{aligned}
	&\lim_{n\to\infty}
	\sum_{m=0}^{q}
	\mathbb E\!\left[F\bigl(\mathcal R_n^{\mathrm{tr}}\bigr)
	\;\middle|\; N_n(J_1)=m\right]
	\mathbb P\bigl(N_n(J_1)=m\bigr)=
	\sum_{m=0}^{q}
	\mathbb E\!\left[F\bigl(M^{\mathrm{tr}}\bigr)
	\;\middle|\; \mathcal N(J_1)=m\right]
	\mathbb P\bigl(\mathcal N(J_1)=m\bigr).
\end{aligned}
\]

The tail terms are controlled uniformly in $n$ by the first-moment
bound of Lemma~\ref{lem:static}:
\[
\bigl|\mathbb E[F(\mathcal R_n^{\mathrm{tr}})
\mathbf 1_{\{N_n(J_1)>q\}}]\bigr|
\le
\|F\|_\infty\,\mathbb P\bigl(N_n(J_1)>q\bigr)
\le
\|F\|_\infty\,\frac{\mathbb EN_n(J_1)}{q+1},
\]
and similarly for the limit process with
$\mathbb E\,\mathcal N(J_1)/(q+1)$.
Since $\sup_n\mathbb EN_n(J_1)<\infty$ and
$\mathbb E\,\mathcal N(J_1)<\infty$, letting $q\to\infty$
shows that the tails vanish uniformly in $n$.

Sending first $n\to\infty$ and then $q\to\infty$, we obtain
\begin{equation}\label{eq:fixed-truncation-convergence}
	\mathbb E\!\left[F\bigl(\mathcal R_n^{\mathrm{tr}}\bigr)\right]
	\longrightarrow
	\mathbb E\!\left[F\bigl(M^{\mathrm{tr}}\bigr)\right]
	\qquad\text{for all }F\in C_b(C([0,T],\mathbb R)).
\end{equation}
Since $F$ is arbitrary, this proves
\begin{equation}
	\mathcal R_n^{\mathrm{tr}}\;\Rightarrow\;M^{\mathrm{tr}}
	\quad\text{in }C([0,T],\mathbb R)
\end{equation}
for every fixed choice of the truncation parameters
\eqref{eq:truncation-params-limit}.

\subsection{Matrix-side excursion estimates and truncation errors}
\label{subsec:uniform-entrance}

This subsection controls the matrix-side truncation error.  We
first state two excursion lemmas: Lemma~\ref{lem:UE} controls
particles entering from below (mechanism~(iii) of
Subsection~\ref{subsec:limit-continuity}), its proof being
postponed to Appendix~\ref{app:maximal}, and
Lemma~\ref{lem:D4} controls exits from the safety interval
(mechanisms~(i), (iv) and~(v)); the comparison of $\mathcal R_n$
and $\mathcal R_n^{\mathrm{tr}}$ then follows.

The following lemma controls the probability that a particle
starts below the lower threshold~$-a$ and nevertheless rises
above the upper threshold~$h$ before time~$T$.  Its
proof, postponed to Appendix~\ref{app:maximal}, relies on a
maximal inequality for continuous martingales
(Appendix~\ref{app:maximal}).

\begin{lem}[Uniform entrance from below]\label{lem:UE}
	For every fixed $T>0$ and $h\in\mathbb R$,
	\[
	\lim_{a\to\infty}\varlimsup_{n\to\infty} 
	\mathbb P(
	\exists k:\ \xi_{k,n}(0)<-a,\
	\sup_{0\le t\le T}\xi_{k,n}(t)>h
	)=0.
	\]
\end{lem}

\noindent\emph{Proof idea.}
A mollified primitive $f$ of a cutoff on $(-a,h)$ turns entrance
from below into a large increment of $f(\xi_{i,n})$; by
reversibility, the drift in It\^o's formula cancels against the
drift of the time-reversed process, leaving two stopped
martingales whose maximal deviations are controlled by the
maximal inequality of Appendix~\ref{app:maximal}, the total
bracket being bounded via \eqref{eq:timeL1}.

\medskip
\noindent\emph{Exit counts and downcrossings.}

The next lemma controls downcrossings to the lower endpoint $-c$ by
particles initially above $-a$, as well as exits from $J$ by particles
starting in $J_1$. Together with Lemma~\ref{lem:UE}, it provides the
estimates needed to remove the truncations in
Subsection~\ref{subsec:completion-thm1}.

We introduce three counting variables that control the
truncation errors:
\[
C_{n,c}(T,a)=\sum_{\xi_{k,n}(0)>-a}
\mathbf 1_{\bigl\{\inf_{0\le s\le T}\xi_{k,n}(s)\le -c\bigr\}},
\]
\[
H_{n,-}=\sum_{k=1}^{N_n(J_1)}
\mathbf 1_{\bigl\{\min_{0\le s\le T}\xi_{\ell_k, n}(s\wedge\sigma_{k,n})\le -c\bigr\}},
\]
\[
H_{n,+}=\sum_{k=1}^{N_n(J_1)}
\mathbf 1_{\bigl\{\max_{0\le s\le T}\xi_{\ell_k, n}(s\wedge\sigma_{k, n})\ge d\bigr\}},
\]
where $\ell_1,\dots,\ell_{N_n(J_1)}$ are the indices of the
particles with initial position in $J_1$.  The variable
$C_{n,c}(T,a)$ counts particles initially above $-a$ whose
trajectories hit $-c$ by time $T$; $H_{n,-}$ counts particles
starting in $J_1$ whose stopped trajectories exit $J$ through the
lower endpoint $-c$; and $H_{n,+}$ counts particles starting in
$J_1$ whose stopped trajectories exit $J$ through the upper
endpoint $d$.

\begin{lem}[Exit-count and downcrossing bounds]\label{lem:D4}
	For every fixed $T>0$,
	\[
	\lim_{c\to\infty}\limsup_{n\to\infty}
	\mathbb E C_{n,c}(T,a)=0.
	\]
	Moreover, for fixed $T,a,b$,
	\[
	\lim_{c\to\infty}\limsup_{n\to\infty}\mathbb E H_{n,-}=0,
	\qquad
	\lim_{d\to\infty}\limsup_{n\to\infty}\mathbb E H_{n,+}=0.
	\]
\end{lem}

\begin{proof}
	A particle counted by $C_{n,c}(T,a)$ either starts above $b$,
	or starts in $J_1$ and exits $J$ by time $T$; in the latter case
	its stopped path first exits through either $-c$ or $d$.
	Hence, samplewise,
	\begin{equation}\label{eq:C-samplewise}
		C_{n,c}(T,a)
		\le N_n((b,\infty))+H_{n,-}+H_{n,+}.
	\end{equation}
	
	We estimate $H_{n,-}$ and $H_{n,+}$ by first conditioning on the
	number of initial particles in $J_1$.  Since $H_{n,-}$ is the
	sum over the particles started in $J_1$, we may decompose
	\begin{equation}\label{eq:H-decomp}
		\mathbb E H_{n,-}
		=\sum_{m=1}^{\infty}
		\mathbb P(N_n(J_1)=m)\,
		\mathbb E\!\left[H_{n,-}\,\middle|\,N_n(J_1)=m\right].
	\end{equation}
	For any integer $M\ge1$, with
	$C:=\sup_n\mathbb E[N_n(J_1)^2]<\infty$ by Lemma \ref{lem:static},
	\[
	\sum_{m>M}\mathbb E\!\left[H_{n,-}\mathbf 1_{\{N_n(J_1)=m\}}\right]
	\le \mathbb E\!\left[N_n(J_1)\mathbf 1_{\{N_n(J_1)>M\}}\right]
	\le \frac{1}{M+1}\mathbb E[N_n(J_1)^2]
	\le \frac{C}{M+1},
	\]
	uniformly in $n$. Next, consider the case $m\leq M.$
	On the one hand,
	Proposition~\ref{prop:stopped-trajectories} gives
	\[
	\mathcal L\!\left(
	\bigl(\xi_{\ell_k,n}(\cdot\wedge\sigma_{k,n})\bigr)_{k=1}^m
	\,\middle|\,N_n(J_1)=m
	\right)
	\Rightarrow
	\mathcal L\!\left(
	\bigl(M_k(\cdot\wedge\sigma_k)\bigr)_{k=1}^m
	\,\middle|\,\mathcal N(J_1)=m
	\right),
	\]
	and the maps $f\mapsto\min_{0\le s\le T}f(s)$ and
	$f\mapsto\max_{0\le s\le T}f(s)$ are continuous in the uniform
	topology, so the events $\{\min_{0\le s\le T}f(s)\le -c\}$ and
	$\{\max_{0\le s\le T}f(s)\ge d\}$ are closed and their indicators
	are bounded and upper semicontinuous; the Portmanteau theorem,
	applied to the sum over $k=1,\ldots,m$, therefore yields
	\begin{equation}\label{eq:cond-portmanteau}
		\limsup_{n\to\infty}
		\mathbb E\!\left[H_{n,-}\,\middle|\,N_n(J_1)=m\right]
		\le
		\mathbb E\!\left[
		\sum_{k=1}^{m}
		\mathbf 1_{\bigl\{\min_{0\le s\le T}M_k(s\wedge\sigma_k)\le -c\bigr\}}
		\,\middle|\,\mathcal N(J_1)=m
		\right].
	\end{equation}
	On the other hand, the particle counts converge:
	\begin{equation}\label{eq:count-convergence}
		\mathbb P(N_n(J_1)=m)\longrightarrow\mathbb P(\mathcal N(J_1)=m).
	\end{equation}
	It follows that
	\[
	\aligned 
	\limsup_{n\to\infty}\mathbb E H_{n,-}
	&\le
	\sum_{m=1}^{M}\mathbb P(\mathcal N(J_1)=m)\,
	\mathbb E\!\left[
	\sum_{k=1}^{m}
	\mathbf 1_{\bigl\{\min_{0\le s\le T}M_k(s\wedge\sigma_k)\le -c\bigr\}}
	\,\middle|\,\mathcal N(J_1)=m
	\right]
	+\frac{C}{M+1}\\
	&\le \mathbb E\!\left[
	\sum_{k=1}^{\mathcal N(J_1)}
	\mathbf 1_{\bigl\{\min_{0\le s\le T}M_k(s\wedge\sigma_k)\le -c\bigr\}}
	\right]+\frac{C}{M+1}.
	\endaligned 
	\]
	For the second term, we know that it tends to \(0\) as \(M\to+\infty\); Then, from \eqref{h-} and \eqref{eq:E3-limit} in subsection \ref{subsec:limit-continuity}, we can see that
	$$\limsup_{n\to\infty}\mathbb E H_{n,-}
	\le
	2(e^{a}-e^{-b})
	\Phi\!\left(-\frac{c-a-T}{\sqrt{2T}}\right)
	\xrightarrow[c\to\infty]{}0.$$
	Similarly, an analogous analysis of $H_{n,+}$ yields
	$$\limsup_{n\to\infty}\mathbb E H_{n,+}
	\le
	2(e^{a}-e^{-b})
	\Phi\!\left(-\frac{d-b}{\sqrt{2T}}\right)
	\xrightarrow[d\to\infty]{}0.$$
	Returning to \eqref{eq:C-samplewise}, Lemma~\ref{lem:static}
	gives
	\[
	\mathbb E N_n((b,\infty))\longrightarrow e^{-b}.
	\]
	Taking $\limsup_{n\to\infty}$ in \eqref{eq:C-samplewise} and then
	letting $d\to\infty$, we obtain
	\[
	\limsup_{n\to\infty}\mathbb E C_{n,c}(T,a)
	\le
	e^{-b}
	+2(e^{a}-e^{-b})
	\Phi\bigl(-\frac{c-a-T}{\sqrt{2T}}\bigr).
	\]
	Here we use the fact that the left-hand side is independent of
	$d$ and that the contribution of $H_{n,+}$ vanishes as
	$d\to\infty$.
	We next let $c\to\infty$. Since $c>a+T$ for all sufficiently
	large $c$, the Gaussian tail term converges to zero. Finally,
	letting $b\to\infty$ makes the remaining term $e^{-b}$ vanish.
	This proves the claim.
	
\end{proof}

\medskip
\noindent\emph{True versus truncated maxima on the matrix side.}
The truncated process $\mathcal R_n^{\mathrm{tr}}$ can differ
from $\mathcal R_n$ only through the five mechanisms (i)--(v)
listed in Subsection~\ref{subsec:limit-continuity}, with
$\mathcal R_n$ in place of $M$.
Consequently,
\begin{equation}\label{eq:truncation-comparison}
	\begin{aligned}
		&\quad \mathbb P\bigl(
		\mathcal R_n\ne\mathcal R_n^{\mathrm{tr}}
		\text{ on }[0,T]\bigr)\\
		&\le
		\mathbb P\!(\inf_{t\le T}\mathcal R_n(t)\le h)
		+\mathbb EN_n((b,\infty))+
		\mathbb P\!(
		\exists k:\xi_{k,n}(0)<-a,\;
		\sup_{t\le T}\xi_{k,n}(t)>h
		)
		+\mathbb EH_{n,-}+\mathbb EH_{n,+}.
	\end{aligned}
\end{equation}
We estimate the five terms on the right-hand side as the
truncation parameters tend to infinity.

\medskip
\noindent\emph{Event~(i): lower pin.}
Recall $J_1=(-a,b)$ and $J=(-c,d)$.
By Lemma~\ref{lem:D4} with the lower endpoint $-c$, we have
\begin{equation}\label{eq:downcrossing-bound}
	\lim_{c\to\infty}\limsup_{n\to\infty}
	\mathbb E C_{n,c}(T,a)=0.
\end{equation}
If $\mathcal R_n(0)>-a$ but $\mathcal R_n(t)\le -c$ for some
$t\le T$, then at least one particle initially above $-a$ has
hit $-c$, so for every $c>a$,
\[
\mathbb P\!\left(\inf_{t\le T}\mathcal R_n(t)\le -c\right)
\le
\mathbb P(\mathcal R_n(0)\le -a)
+\mathbb E C_{n,c}(T,a).
\]
Taking $\limsup_{n\to\infty}$ with $a,c$ fixed gives
\[
\limsup_{n\to\infty}
\mathbb P\!\left(\inf_{t\le T}\mathcal R_n(t)\le -c\right)
\le
\limsup_{n\to\infty}\mathbb P(\mathcal R_n(0)\le -a)
+\limsup_{n\to\infty}\mathbb E C_{n,c}(T,a).
\]
Letting $c\to\infty$ with $a$ fixed, the second term on the
right vanishes by \eqref{eq:downcrossing-bound}.  Hence
\[
\lim_{c\to\infty}\limsup_{n\to\infty}
\mathbb P\!\left(\inf_{t\le T}\mathcal R_n(t)\le -c\right)
\le
\limsup_{n\to\infty}\mathbb P(\mathcal R_n(0)\le -a).
\]
Since the left-hand side does not depend on $a$, we may let
$a\to\infty$ and use the static Gumbel limit to obtain
\begin{equation}\label{eq:minus-c-limit}
	\lim_{a\to\infty}\lim_{c\to\infty}\limsup_{n\to\infty}
	\mathbb P\!\left(\inf_{t\le T}\mathcal R_n(t)\le -c\right)=0.
\end{equation}
We note 
$h\mapsto\limsup_{n\to\infty}
\mathbb P(\inf_{t\le T}\mathcal R_n(t)\le h)$ is also
non-decreasing.  Equation \eqref{eq:minus-c-limit} shows
that this non-decreasing function tends to zero along the
sequence $h=-c\to-\infty$; therefore it tends to zero as
$h\to-\infty$:
\begin{equation}\label{eq:finite-n-lower-bound}
	\lim_{h\to-\infty}\limsup_{n\to\infty}
	\mathbb P\!\left(\inf_{t\le T}\mathcal R_n(t)\le h\right)=0.
\end{equation}
\medskip
\noindent\emph{Event~(ii):}
By Lemma~\ref{lem:static},
\[
\lim_{b\to\infty}\limsup_{n\to\infty}
\mathbb EN_n((b,\infty))=0.
\]
\medskip
\noindent\emph{Event~(iii): }
By Lemma~\ref{lem:UE}, it follows that
\[
\lim_{a\to\infty}\limsup_{n\to\infty}
\mathbb P(
\exists k: \xi_{k,n}(0)<-a,\;
\sup_{t\le T}\xi_{k,n}(t)>h
)=0.
\]

\medskip
\noindent\emph{Events~(iv) and (v)}
By Lemma~\ref{lem:D4}, we have
\[
\lim_{c\to\infty}\limsup_{n\to\infty}\mathbb EH_{n,-}=0,
\qquad
\lim_{d\to\infty}\limsup_{n\to\infty}\mathbb EH_{n,+}=0.
\]

The five estimates above show that the truncation error on the
matrix side tends to zero:
\begin{equation}\label{eq:matrix-truncation-vanish}
	\lim_{h\to-\infty}\lim_{a\to\infty}\lim_{b\to\infty}
	\lim_{c\to\infty}\lim_{d\to\infty}
	\limsup_{n\to\infty}
	\mathbb P\bigl(
	\mathcal R_n\ne\mathcal R_n^{\mathrm{tr}}
	\text{ on }[0,T]\bigr)=0.
\end{equation}
The limit-side analogue was proved in
Subsection~\ref{subsec:limit-continuity}; see
\eqref{eq:limit-truncation-vanish}.

\subsection{Proof of Theorem~\ref{th:dynamic}}
\label{subsec:completion-thm1}

\begin{proof}[Proof of Theorem~\ref{th:dynamic}]
	To compare the laws of $\mathcal R_n$ and $M$, we introduce the
	truncated processes $\mathcal R_n^{\mathrm{tr}}$ and
	$M^{\mathrm{tr}}$ with the same fixed parameters, and decompose
	the difference by the triangle inequality.  For every bounded
	continuous functional $F\in C_b(C([0,T],\mathbb R))$,
	\begin{equation}\label{eq:triangle-decomposition}
		\begin{aligned}
			|\mathbb EF(\mathcal R_n)-\mathbb EF(M)|
			\le{}&
			|\mathbb EF(\mathcal R_n)-\mathbb EF(\mathcal R_n^{\mathrm{tr}})|+
			|\mathbb EF(\mathcal R_n^{\mathrm{tr}})
			-\mathbb EF(M^{\mathrm{tr}})|+
			|\mathbb EF(M^{\mathrm{tr}})-\mathbb EF(M)|.
		\end{aligned}
	\end{equation}
	We estimate the first and third terms by the trivial bound
	$|F|\le\|F\|_\infty$.  Indeed, on the event
	$\{\mathcal R_n=\mathcal R_n^{\mathrm{tr}}\}$ the difference
	$F(\mathcal R_n)-F(\mathcal R_n^{\mathrm{tr}})$ vanishes, while on
	the complementary event it is bounded by
	$|F(\mathcal R_n)|+|F(\mathcal R_n^{\mathrm{tr}})|
	\le2\|F\|_\infty$.  Hence
	\[
	|\mathbb EF(\mathcal R_n)-\mathbb EF(\mathcal R_n^{\mathrm{tr}})|
	\le
	2\|F\|_\infty\,
	\mathbb P(\mathcal R_n\neq\mathcal R_n^{\mathrm{tr}}),
	\]
	and similarly
	\[
	|\mathbb EF(M^{\mathrm{tr}})-\mathbb EF(M)|
	\le
	2\|F\|_\infty\,
	\mathbb P(M\neq M^{\mathrm{tr}}).
	\]
	Substituting these bounds into
	\eqref{eq:triangle-decomposition} gives
	\begin{equation}\label{eq:three-terms}
		\begin{aligned}
			|\mathbb EF(\mathcal R_n)-\mathbb EF(M)|
			\le{}
			2\|F\|_\infty\,
			\mathbb P(\mathcal R_n\neq\mathcal R_n^{\mathrm{tr}})
			+
			|\mathbb EF(\mathcal R_n^{\mathrm{tr}})
			-\mathbb EF(M^{\mathrm{tr}})|
			+
			2\|F\|_\infty\,
			\mathbb P(M\neq M^{\mathrm{tr}}).
		\end{aligned}
	\end{equation}
	Taking $\limsup_{n\to\infty}$ with the truncation parameters
	fixed, the middle term vanishes by
	\eqref{eq:fixed-truncation-convergence}.  Hence
	\[
	\limsup_{n\to\infty}
	|\mathbb EF(\mathcal R_n)-\mathbb EF(M)|
	\le
	2\|F\|_\infty\,
	\limsup_{n\to\infty}
	\mathbb P(\mathcal R_n\ne\mathcal R_n^{\mathrm{tr}})
	+
	2\|F\|_\infty\,
	\mathbb P(M\ne M^{\mathrm{tr}}).
	\]
	Now let the truncation parameters tend to infinity in the
	order $d\to\infty$, $c\to\infty$, $b\to\infty$, $a\to\infty$,
	$h\to-\infty$.  By 
	\eqref{eq:limit-truncation-vanish} and \eqref{eq:matrix-truncation-vanish}, both terms on the
	right-hand side tend to zero.  Therefore
	\[
	\lim_{h\to-\infty}\lim_{a\to\infty}\lim_{b\to\infty}
	\lim_{c\to\infty}\lim_{d\to\infty}
	\limsup_{n\to\infty}
	|\mathbb EF(\mathcal R_n)-\mathbb EF(M)|
	=0,
	\]
	which proves $\mathcal R_n\Rightarrow M$ in
	$C([0,T],\mathbb R)$.
\end{proof}
\subsection{Finite-time-window maximum}
\label{subsec:finite-time-max}

We give the proof of Corollary~\ref{cor:finite-time-supremum},
which was stated in Section~\ref{sec:introduction}.

\begin{proof}[Proof of Corollary~\ref{cor:finite-time-supremum}]
	By Theorem~\ref{th:dynamic} and the continuous mapping theorem,
	$\sup_{0\le s\le T}\mathcal R_n(s)\Rightarrow\sup_{0\le s\le T}M(s)$.
	Write
	\[
	\sup_{0\le s\le T}M(s)=\sup_{j\ge1}\bigl(u_j+\beta_T^{(j)}\bigr),
	\qquad
	\beta_T^{(j)}:=\sup_{0\le s\le T}\bigl(\sqrt2\,W_j(s)-s\bigr),
	\]
	and note that the $\beta_T^{(j)}$ are i.i.d.\ copies of
	$\beta_T:=\sup_{0\le s\le T}(\sqrt2\,W(s)-s)$, where $W$ is a
	standard Brownian motion.
	
	By the marked Campbell formula and Tonelli's theorem,
	\[
	\mathbb E[\sum_{j\ge1}
	\mathbf 1_{\{u_j+\beta_T^{(j)}>x\}}]
	=\int_{\mathbb R}e^{-u}\,\mathbb P(u+\beta_T>x)\,du
	=e^{-x}\,\mathbb E e^{\beta_T}.
	\]
	For a Poisson process, the probability of having no points in a
	region equals the exponential of minus the expected number of
	points in that region.  Hence
	\[
	\mathbb P\Bigl(\sup_{0\le s\le T}M(s)\le x\Bigr)
	=\exp\{-\mathbb E[\sum_{j\ge1}
	\mathbf 1_{\{u_j+\beta_T^{(j)}>x\}}]\}
	=\exp\bigl(-e^{-x}\,\mathbb E e^{\beta_T}\bigr),
	\]
	that is, $\sup_{0\le s\le T}M(s)-\log c_T$ has the standard
	Gumbel distribution, where $c_T:=\mathbb E e^{\beta_T}$.
	
	To evaluate $c_T$, recall that the reflection principle for
	drifted Brownian motion gives
	\begin{equation}\label{eq:betaT-tail}
		\mathbb P(\beta_T>x)
		=\Phi\Bigl(-\frac{T+x}{\sqrt{2T}}\Bigr)
		+e^{-x}\,\Phi\Bigl(\frac{T-x}{\sqrt{2T}}\Bigr),
		\qquad x\ge0.
	\end{equation}
	Since $\beta_T\ge0$, we have $e^{\beta_T}\ge1$ almost surely, and the
	tail formula, split at $y=1$, gives
	\[
	\mathbb E e^{\beta_T}
	=\int_0^\infty\mathbb P(e^{\beta_T}>y)\,dy
	=\int_0^1\mathbb P(e^{\beta_T}>y)\,dy
	+\int_1^\infty\mathbb P(\beta_T>\log y)\,dy.
	\]
	The first integral on the right equals~$1$, because its
	integrand is identically~$1$ on $[0,1]$; applying the
	substitution $y=e^x$ to the second, we obtain
	\begin{equation}\label{eq:cT-tail-integral}
		c_T
		=1+\int_0^\infty e^x\,\mathbb P(\beta_T>x)\,dx.
	\end{equation}
	Inserting \eqref{eq:betaT-tail} splits the integral into $I_1+I_2$,
	where
	\[
	I_1=\int_0^\infty e^x\,
	\Phi\Bigl(-\frac{T+x}{\sqrt{2T}}\Bigr)\,dx,
	\qquad
	I_2=\int_0^\infty
	\Phi\Bigl(\frac{T-x}{\sqrt{2T}}\Bigr)\,dx.
	\]
	
	For $I_2$, write the integrand as
	$\mathbb P(\sqrt{2T}\,Z\le T-x)$ with $Z$ standard normal;
	Tonelli's theorem then gives
	\[
	I_2
	=\mathbb E\Bigl[(T-\sqrt{2T}\,Z)\,
	\mathbf 1_{\{Z\le\sqrt{T/2}\}}\Bigr]
	=T\,\Phi\Bigl(\sqrt{\frac T2}\Bigr)
	+\sqrt{\frac{T}{\pi}}\,e^{-T/4},
	\]
	where the second term uses
	$\int_{-\infty}^a z\,e^{-z^2/2}\,dz=-e^{-a^2/2}$ with
	$a=\sqrt{T/2}$.
	
	For $I_1$, integration by parts gives
	\[
	I_1
	=\Bigl[e^x\,\Phi\Bigl(-\frac{T+x}{\sqrt{2T}}\Bigr)\Bigr]_0^\infty
	+\int_0^\infty
	\frac{1}{\sqrt{4\pi T}}\,e^{\,x-(T+x)^2/(4T)}\,dx.
	\]
	The boundary term at infinity vanishes by Mills' ratio
	$\Phi(-y)\le e^{-y^2/2}/(\sqrt{2\pi}\,y)$, $y>0$, and the
	boundary term at zero equals $-\Phi(-\sqrt{T/2})$.  Completing
	the square,
	\[
	x-\frac{(T+x)^2}{4T}=-\frac{(x-T)^2}{4T},
	\]
	shows that the integrand of the remaining integral is the
	Gaussian density with mean $T$ and variance $2T$; hence that
	integral equals $\Phi(\sqrt{T/2})$.  Therefore
	\[
	I_1
	=-\Phi\Bigl(-\sqrt{\frac T2}\Bigr)+\Phi\Bigl(\sqrt{\frac T2}\Bigr)
	=2\,\Phi\Bigl(\sqrt{\frac T2}\Bigr)-1.
	\]
	Substituting $I_1$ and $I_2$ into \eqref{eq:cT-tail-integral},
	we conclude that
	\begin{equation}\label{eq:cT-general}
		c_T
		=1+I_1+I_2
		=(T+2)\,\Phi\Bigl(\sqrt{\frac T2}\Bigr)
		+\sqrt{\frac{T}{\pi}}\,e^{-T/4}.
	\end{equation}
	This completes the proof.
\end{proof}
\section{Proof of Theorem~\ref{th:noise} }
\label{sec:proof-thm2}

In this section we prove Theorem~\ref{th:noise}.
Parts~(i) and~(ii) follow from Theorem~\ref{th:dynamic} through a
continuous-mapping argument at moving times.  Part~(iii) requires
an additional autocorrelation bound for the OU semigroup.

\subsection{Subcritical and critical regimes}
\label{subsec:thm2-subcritical}

For parts~(i) and~(ii), the argument is a standard application
of the continuous-mapping theorem.  We state the required
continuity property as a lemma and then deduce the limits.

\begin{lem}\label{lem:movingtime}
	Let $\xi_n,\xi$ be random elements of $C([0,T],\mathbb R)$ with
	$\xi_n\Rightarrow\xi$, and let $s_n\in[0,T]$ be deterministic with
	$s_n\to\tau\in[0,T]$. Then
	\[
	\bigl(\xi_n(0),\xi_n(s_n)\bigr)\ \Longrightarrow\ \bigl(\xi(0),\xi(\tau)\bigr)
	\qquad\text{in }\mathbb R^2 .
	\]
\end{lem}

\begin{proof}
	Define
	\[
	\Psi:C([0,T],\mathbb R)\times[0,T]\to\mathbb R^2,\qquad
	\Psi(f,s)=(f(0),f(s)).
	\]
	This map is continuous: if $\|f_n-f\|_\infty\to0$ and $s_n\to s$, then
	\[
	|f_n(0)-f(0)|\le \|f_n-f\|_\infty\longrightarrow0,
	\]
	and
	\[
	|f_n(s_n)-f(s)|
	\le \|f_n-f\|_\infty+|f(s_n)-f(s)|
	\longrightarrow0,
	\]
	where the first term tends to zero by the convergence in the supremum
	norm and the second by the continuity of $f$. Hence
	$\Psi(f_n,s_n)\to\Psi(f,s)$, so $\Psi$ is continuous.
	Moreover, since $s_n$ are deterministic constants and $s_n\to\tau$,
	\[
	(\xi_n,s_n)\Longrightarrow(\xi,\tau)
	\quad\text{in }C([0,T],\mathbb R)\times[0,T].
	\]
	The continuous mapping theorem applied to $\Psi$ therefore yields
	\[
	(\xi_n(0),\xi_n(s_n))
	=\Psi(\xi_n,s_n)
	\Longrightarrow \Psi(\xi,\tau)
	=(\xi(0),\xi(\tau)).
	\]
\end{proof}

\begin{proof}[Proof of Theorem~\ref{th:noise} \emph{(i)} and~\emph{(ii)}]
	Recall from Section~\ref{sec:introduction} that
	$(A_n,Y_n)\overset{d}{=}(X_n(0),X_n(t_n))$ with
	$t_n=-\log(1-\varepsilon_n^2)$, and hence
	\begin{equation}\label{eq:UV-as-Rn}
		(U_n,V_n)\overset{d}{=}\bigl(\mathcal R_n(0),\mathcal R_n(s_n)\bigr),
		\qquad
		s_n:=\omega_nt_n\sim\varepsilon_n^2\sqrt{n\log n}.
	\end{equation}
	Suppose that $s_n\to\tau\in[0,\infty)$, and fix $T>\tau$, so
	that eventually $s_n\in[0,T]$.  Since
	$\mathcal R_n\Rightarrow M$ in $C([0,T],\mathbb R)$ by
	Theorem~\ref{th:dynamic}, Lemma~\ref{lem:movingtime} yields
	\begin{equation}\label{eq:twotime-conv}
		\bigl(\mathcal R_n(0),\mathcal R_n(s_n)\bigr)
		\Rightarrow
		\bigl(M(0),M(\tau)\bigr).
	\end{equation}
	
	For part~(i), the assumption
	$\varepsilon_n\ll(n\log n)^{-1/4}$ implies $s_n\to0$, so
	\eqref{eq:UV-as-Rn} and \eqref{eq:twotime-conv} with $\tau=0$
	give $(U_n,V_n)\Rightarrow(M(0),M(0))$.  $M(0)$ has the Gumbel
	distribution $G(x)=e^{-e^{-x}}$. Hence $(U_n,V_n)\Rightarrow(\Lambda,\Lambda)$
	with $\Lambda\sim G$, which is the first assertion of~(i). Moreover, since
	$(u,v)\mapsto|u-v|$ is continuous, the continuous mapping theorem gives
	\[
	|V_n-U_n|\ \Longrightarrow\ |\Lambda-\Lambda|=0,
	\]
	that is, $V_n-U_n\to0$ in probability. This proves~(i).

	For part~(ii), the assumption
	$\varepsilon_n\sim\sqrt\tau\,(n\log n)^{-1/4}$ implies
	$s_n\to\tau\in(0,\infty)$, and it remains to identify the joint
	distribution function of $(M(0),M(\tau))$.  Since $W$ is a standard Brownian motion,
$\sqrt2 W(\tau)-\tau$ is Gaussian with mean $-\tau$ and
variance $2\tau$. By the marked Campbell formula and the Poisson
void probability,
	\[
	\mathbb P\bigl(M(0)\le x,\,M(\tau)\le y\bigr)
	=\exp\biggl\{-\int_{\mathbb R}e^{-u}\,
	\mathbb P\bigl(u>x\ \text{or}\ u+\sqrt2 W(\tau)-\tau>y\bigr)\,du\biggr\},
	\]
	and evaluating the resulting Gaussian integral (by the same
	square-completion as in
	Subsection~\ref{subsec:finite-time-max}; see also
	\cite{Kabluchko2009} for the general bivariate law of the
	Brown--Resnick process) gives
	\[
	\int_{\mathbb R}e^{-u}\,
	\mathbb P\bigl(u>x\ \text{or}\ u+\sqrt2 W(\tau)-\tau>y\bigr)\,du
	=e^{-x}\,\Phi\Bigl(\frac{y-x+\tau}{\sqrt{2\tau}}\Bigr)
	+e^{-y}\,\Phi\Bigl(\frac{x-y+\tau}{\sqrt{2\tau}}\Bigr),
	\]
	which is $-\log J_\tau(x,y)$ from \eqref{eq:H}.  Hence
	$(U_n,V_n)\Rightarrow(M(0),M(\tau))$, where $(M(0),M(\tau))$
	has joint distribution function $J_\tau$; this proves
	part~(ii).
\end{proof}

\subsection{Supercritical regime}
\label{subsec:thm2-supercritical}

Part~(iii) of Theorem~\ref{th:noise} requires a bound on the
autocorrelation of the OU semigroup.  Let $\boldsymbol \mu_n$ denote the
normalized complex Ginibre law, the stationary distribution
of~\eqref{eq:OU}.  We work with real-valued functions in
$L^2(\boldsymbol \mu_n)$, equipped with the inner product
\[
\langle f,g\rangle_{\boldsymbol \mu_n}
=
\int f(A)g(A)\,\boldsymbol \mu_n(dA),
\qquad
\|f\|_{\mu_n}^2=\langle f,f\rangle_{\boldsymbol\mu_n}.
\]
For a deterministic matrix $\boldsymbol A$, let $\boldsymbol X_n^{\boldsymbol A}$ be the matrix OU
process started at~$\boldsymbol A$.  Its transition semigroup is given by
Mehler's formula
\begin{equation}\label{eq:mehler}
	(P_t^{(n)}f)(\boldsymbol A)
	:=\mathbb E[f(\boldsymbol X_n^{\boldsymbol A}(t))]
	=\int f\bigl(e^{-t/2}\boldsymbol A+\sqrt{1-e^{-t}}\,\boldsymbol Q\bigr)\,\mu_n(d\boldsymbol Q),
	\qquad t\ge0,
\end{equation}
which follows from the explicit solution of~\eqref{eq:OU}.
Here $t$ denotes the original OU time, not the rescaled time
of Theorem~\ref{th:dynamic}.
The following lemma is the key analytic input.

\begin{lem}\label{lem:OUsemigroup}
	The operators $P_t^{(n)}$ satisfy the following properties on
	$L^2(\boldsymbol\mu_n)$. For $f\in L^2(\boldsymbol\mu_n)$, define
	\[
	C_f^{(n)}(t)
	:=
	\mathbb E\bigl[f(\boldsymbol X_n(0))f(\boldsymbol X_n(t))\bigr],
	\qquad t\ge0.
	\]
	Then $C_f^{(n)}(t)$ is nonnegative and nonincreasing in
	$t$. Moreover, for any $f,g\in L^2(\boldsymbol\mu_n)$,
	\[
	\bigl|
	\mathbb E\bigl[f(\boldsymbol X_n(0))g(\boldsymbol X_n(t))\bigr]
	\bigr|
	\le
	\sqrt{C_f^{(n)}(t)C_g^{(n)}(t)}.
	\]
\end{lem}

\begin{proof}
	Fix $f,g\in L^2(\boldsymbol\mu_n)$.  Identifying $\mathbb C^{n\times n}$
	with $\mathbb R^{2n^2}$ and rescaling the real coordinates by
	$\sqrt{2n}$, the measure $\boldsymbol\mu_n$ becomes the standard Gaussian
	measure, and $P_t^{(n)}$ corresponds to the classical Gaussian
	Ornstein--Uhlenbeck semigroup at time $t/2$.  The semigroup
	property holds by construction, and by the classical theory of
	the Gaussian Ornstein--Uhlenbeck semigroup \cite{Bogachev2018},
	$P_t^{(n)}$ is self-adjoint and contractive on $L^2(\boldsymbol\mu_n)$:
	for all $f,g\in L^2(\boldsymbol\mu_n)$ and $s,t\ge0$,
	\begin{equation}\label{eq:OUsemigroup}
		P_{s+t}^{(n)}=P_s^{(n)}P_t^{(n)},
		\qquad
		\langle f,P_t^{(n)}g\rangle_{\boldsymbol\mu_n}
		=
		\langle P_t^{(n)}f,g\rangle_{\boldsymbol\mu_n},
		\qquad
		\|P_t^{(n)}f\|_{\boldsymbol\mu_n}
		\le\|f\|_{\boldsymbol\mu_n}.
	\end{equation}
	
	Next, we rewrite the two-time covariance in terms of the
	semigroup.  Since $\boldsymbol X_n(0)\sim\boldsymbol\mu_n$, Mehler's
	formula~\eqref{eq:mehler} and the defining property of
	conditional expectation give
	\begin{equation}\label{eq:Cf}
		\begin{aligned}
			\langle f,P_t^{(n)}g\rangle_{\boldsymbol\mu_n}
			&=\int f(\boldsymbol A)\,
			\mathbb E\bigl[g(\boldsymbol X_n(t))\,\big|\,\boldsymbol X_n(0)=A\bigr]\,\boldsymbol\mu_n(dA)\\
			&=\mathbb E\Bigl[f(\boldsymbol X_n(0))\,
			\mathbb E\bigl[g(\boldsymbol X_n(t))\,\big|\, \boldsymbol X_n(0)\bigr]\Bigr]
			=\mathbb E\bigl[f(\boldsymbol X_n(0))g(\boldsymbol X_n(t))\bigr],
		\end{aligned}
	\end{equation}
	where the last equality uses that $f(\boldsymbol X_n(0))$ is
	$\sigma(\boldsymbol X_n(0))$-measurable.  The special case $g=f$ reads
	$C_f^{(n)}(t)=\langle f,P_t^{(n)}f\rangle_{\boldsymbol \mu_n}$, so by the
	semigroup property and self-adjointness
	in~\eqref{eq:OUsemigroup},
	\[
	C_f^{(n)}(t)
	=\langle P_{t/2}^{(n)}f,P_{t/2}^{(n)}f\rangle_{\boldsymbol\mu_n}
	=\|P_{t/2}^{(n)}f\|_{\boldsymbol \mu_n}^2\ge0.
	\]
	For $h\ge0$, the contraction property further gives
	\[
	C_f^{(n)}(t+h)
	=\|P_{h/2}^{(n)}P_{t/2}^{(n)}f\|_{\boldsymbol\mu_n}^2
	\le\|P_{t/2}^{(n)}f\|_{\boldsymbol\mu_n}^2
	=C_f^{(n)}(t).
	\]
	Finally, combining \eqref{eq:Cf} with the semigroup property,
	self-adjointness, and the Cauchy--Schwarz inequality,
	\[
	\begin{aligned}
		\bigl|
		\mathbb E\bigl[f(\boldsymbol X_n(0))g(\boldsymbol X_n(t))\bigr]
		\bigr|
		&=
		\bigl|\langle P_{t/2}^{(n)}f,P_{t/2}^{(n)}g\rangle_{\boldsymbol\mu_n}\bigr|\\
		&\le
		\|P_{t/2}^{(n)}f\|_{\boldsymbol\mu_n}\,
		\|P_{t/2}^{(n)}g\|_{\boldsymbol\mu_n}
		=
		\sqrt{C_f^{(n)}(t)C_g^{(n)}(t)}.
		\qedhere
	\end{aligned}
	\]
\end{proof}

\begin{proof}[Proof of Theorem~\ref{th:noise}\emph{(iii)}]
	Recall from \eqref{eq:UV-as-Rn} that
	$(U_n,V_n)\overset{d}{=}(\mathcal R_n(0),\mathcal R_n(s_n))$
	with $s_n=\omega_nt_n\to\infty$.  Fix $x,y\in\mathbb R$ and let
	$G(x)=e^{-e^{-x}}$ denote the standard Gumbel distribution
	function.  Set
	\[
	p_n(x)=\mathbb P\bigl(\mathcal R_n(0)\le x\bigr),
	\qquad
	f_n(\boldsymbol A)=\mathbf 1_{\{(\rho(\boldsymbol A)-a_n)/b_n\le x\}}-p_n(x),
	\]
	and define $g_n$ in the same way with $y$ in place of $x$.  Then
	\begin{equation}\label{eq:cov-split}
		\mathbb P(U_n\le x,\,V_n\le y)-p_n(x)p_n(y)
		=\mathbb E\bigl[f_n(\boldsymbol X_n(0))\,g_n(\boldsymbol X_n(t_n))\bigr].
	\end{equation}
	Fix $T>0$.  Since $s_n\to\infty$, we have $t_n\ge T/\omega_n$
	for all sufficiently large $n$, and the monotonicity and the
	second estimate of Lemma~\ref{lem:OUsemigroup} give
	\begin{equation}\label{eq:cov-sandwich}
		\bigl|\mathbb E\bigl[f_n(\boldsymbol X_n(0))g_n(\boldsymbol X_n(t_n))\bigr]\bigr|
		\le
		\sqrt{C_{f_n}^{(n)}(t_n)\,C_{g_n}^{(n)}(t_n)}
		\le
		\sqrt{C_{f_n}^{(n)}(T/\omega_n)\,C_{g_n}^{(n)}(T/\omega_n)}.
	\end{equation}
	By stationarity of the OU dynamics,
	\[
	C_{f_n}^{(n)}(T/\omega_n)
	=\mathbb P\bigl(\mathcal R_n(0)\le x,\,\mathcal R_n(T)\le x\bigr)
	-p_n(x)^2,
	\]
	and the right-hand side converges to $J_T(x,x)-G(x)^2$ as
	$n\to\infty$: this follows from
	Theorem~\ref{th:dynamic} and the continuous mapping theorem
	applied at the fixed times $0$ and~$T$, the identification of
	the limit $J_T$ in part~(ii), and the continuity of the
	distributions of $M(0)$ and $M(T)$.  The same holds for $g_n$
	with $y$ in place of $x$.  Since $\Phi(\sqrt{T/2})\to1$ as
	$T\to\infty$, the formula~\eqref{eq:H} gives
	$J_T(x,x)\to G(x)^2$; letting $T\to\infty$
	in~\eqref{eq:cov-sandwich}, we conclude that the covariance
	in~\eqref{eq:cov-split} tends to zero.  Finally,
	$p_n(x)\to G(x)$ and $p_n(y)\to G(y)$ by
	Theorem~\ref{th:dynamic} at time~$0$, so
	\[
	\mathbb P(U_n\le x,\,V_n\le y)\longrightarrow G(x)G(y),
	\]
	which is part~(iii). The proof is completed. 
\end{proof}

\appendix

\section{Proofs of Claims~\ref{claim:log-approx} and~\ref{claim:Sz-mean2}}
\label{app:claim-proofs}

\subsection{Proof of Claim~\ref{claim:log-approx}}
\begin{proof}

Fix a bounded interval $J$; all estimates below are uniform in $z\in \mathcal W_n(J)$.
Take $\eta_j\stackrel{\mathrm{iid}}{\sim}\mathrm{Exp}(1)$ independent of the Palm
eigenvalue process. By \eqref{eq:O11-product}, conditionally on the Palm process we
may realize
\[
\log O_{11}=\sum_{j\ge2}\log\Bigl(1+\frac{\eta_j}{n|z-\lambda_j|^2}\Bigr).
\]
Recall that
$$	\mathcal B_z:=\{\exists\,j\ge2:\ |z-\lambda_j|<d_n/2\},\quad  		h_z(w)=\frac{1}{n|z-w|^2}\,
\mathbf 1_{\{|z-w|\ge d_n/2\}},
\quad
S_z=\sum_{j=2}^n\eta_j\,h_z(\lambda_j).$$ We first estimate
$\mathbb P_z(|\log O_{11}-S_z|>\epsilon)$ on $\mathcal B_z^c$, and then show that
$$\sup_{z\in \mathcal W_n(J)}\mathbb P_z(\mathcal B_z)\to0.$$

On \(\mathcal B_z^c\), we have $S_{z}=\sum_{j=2}^n\frac{\eta_j}{n|z-\lambda_j|^2}.$  Using
$0\le x-\log(1+x)\le x^2/2$ for $x\ge0$ and \eqref{eq:O11-product}, we obtain

\begin{equation}\label{eq:log-Sz-gap}
	0\le S_z-\log O_{11}\le \frac1{2}\sum_{j\ge2}\eta_j^2h_z(\lambda_j)^2
	\qquad\text{on }\mathcal B_z^c.
\end{equation}
Applying the Palm formula, the diagonal bound
\eqref{eq:palm-diagonal} together with $K_n(w,w)\le n/\pi$, and $\mathbb E\eta_j^2=2$,
\begin{align*}
	\mathbb E_z\biggl[\frac12\sum_{j\ge2}\eta_j^2h_z(\lambda_j)^2\biggr]
	&=\int_{\mathbb C}h_z(w)^2K_n^z(w,w)\,d^2w
	\le \frac{1}{\pi n}\int_{|w-z|\ge d_n/2}|z-w|^{-4}\,d^2w\\
	&=\frac{2}{n}\int_{d_n/2}^{\infty}r^{-3}\,dr
	=\frac{4}{nd_n^2}.
\end{align*}
Note that
\begin{equation}\label{eq:ndn2}
	nd_n^2\sim\tfrac14\log n.
\end{equation}
Hence by \eqref{eq:log-Sz-gap} and Markov's inequality,
\begin{equation}\label{eq:log-approx-good}
	\sup_{z\in \mathcal W_n(J)}\mathbb P_z\bigl(|\log O_{11}-S_z|>\epsilon,\,\mathcal B_z^c\bigr)
	\le \frac{4}{\epsilon\,nd_n^2}\longrightarrow0.
\end{equation}

Next, we estimate the probability of $\mathcal B_z$.
It follows from \eqref{eq:palm-diagonal} that
$$\mathbb P_z(\mathcal B_z)\leq \mathbb E_z\sum_{j=2}^n\mathbf{1}_{\{|z-\lambda_j|<d_n/2\}}\leq \int_{|w-z|<d_n/2}K_n(w,w)\,d^2w$$
Substituting the expression $K_n(w, z)=\frac{n}{\pi}\,e^{-n(|z|^2+|w|^2)/2}
\sum_{k=0}^{n-1}\frac{(nz\overline w)^k}{k!}$, we obtain
\begin{equation}\label{pb}
    \mathbb P_z(\mathcal B_z)\leq \frac{n}{\pi}\int_{|w-z|<d_n/2}e^{-n|w|^2}
\sum_{k=0}^{n-1}\frac{(n|w|^2)^k}{k!}\, d^2w
\end{equation}

For $w\in\{w||w-z|<d_n/2\}$, the triangle inequality for absolute values gives
$$|w|\geq |z|-|w-z|\geq 1+d_n(1+\frac{x}{\gamma_n})-\frac{d_n}{2}\geq 1+\frac{d_n}{3}.$$
Then, we have 
\begin{equation}\label{qn}
    q_n:=n|w|^2\geq n(1+d_n/3)^2\ge n\gg1.
\end{equation} Let $N\sim Poisson(q_n).$
Then,
$$e^{-n|w|^2}
\sum_{k=0}^{n-1}\frac{(n|w|^2)^k}{k!}=\mathbb P(N\leq n-1).$$
Then, by the Berry-Esseen bound for the central limit theorem, we obtain
$$\mathbb P(N\leq n-1)=\mathbb P(\frac{N-q_n}{\sqrt{q_n}}\leq \frac{n-1-q_n}{\sqrt{q_n}})\lesssim \Phi( \frac{n-1-q_n}{\sqrt{q_n}})+\frac{1}{\sqrt{q_n}}.$$
Here \(\Phi\) denotes the distribution function of the standard normal distribution.
We note that the above probability is monotonically decreasing in \(q_n\).  By \eqref{qn}, we have
$$\frac{n-1-q_n}{\sqrt{q_n}}\leq \frac{n-1-n(1+d_n/3)^2}{\sqrt{n}(1+d_n/3)}=-\frac{n(\frac{2d_n}{3}+\frac{d_n^2}{9}+\frac{1}{n})}{\sqrt{n}(1+d_n/3)}.$$
Then by $1+d_n/3\leq 2$, it implies that
$$\frac{n-1-q_n}{\sqrt{q_n}}\leq -\frac{\sqrt{n}d_n}{3}.$$
By the Mills ratio formula for the standard normal distribution, we obtain
$$\mathbb P(N\leq n-1)\lesssim \frac{1}{\sqrt{n}d_n}e^{-\frac{nd_n^2}{18}}+\frac{1}{\sqrt{n}}.$$
Since $nd_n^2=\gamma_n/4$, the preceding estimate gives
\[
e^{-n|w|^2}\sum_{k=0}^{n-1}\frac{(n|w|^2)^k}{k!}
\lesssim
\gamma_n^{-1/2}e^{-\gamma_n/72}+n^{-1/2},
\]
uniformly for $z\in W_n(J)$ and $|w-z|<d_n/2$.
Substituting this bound into (A.4), we obtain
\[
\sup_{z\in W_n(J)}\mathbb P_z(B_z)
\lesssim
nd_n^2\bigl(
\gamma_n^{-1/2}e^{-\gamma_n/72}+n^{-1/2}
\bigr)
\lesssim
\sqrt{\gamma_n}\,e^{-\gamma_n/72}
+\frac{\gamma_n}{\sqrt n}
\longrightarrow 0,
\]
where the convergence follows from $\gamma_n\sim\log n$.
\end{proof}

\subsection{Proof of Claim~\ref{claim:Sz-mean2}}
\begin{proof}
	We compare $\mathbb E_zS_z$ with integral
	$\frac1\pi\int_{\mathbb D}\frac{d^2w}{|z-w|^2},$ where $D$ is the unit disk in $\mathbb{C}$ and prove separately that
	\begin{equation}\label{eq:two-suprema}
		\sup_{z\in \mathcal W_n(J)}
		|
		\mathbb E_z S_z-\frac1\pi\int_{\mathbb D}\frac{d^2w}{|z-w|^2}
		|
		\longrightarrow 0
		\quad\text{and}\quad
		\sup_{z\in \mathcal W_n(J)}
		|
		\frac1\pi\int_{\mathbb D}\frac{d^2w}{|z-w|^2}-\frac12\log\frac{n}{\gamma_n}
		|
		\longrightarrow 0,
	\end{equation}
	which together yield the claim.
	
	\emph{The first supremum.}
	By the Palm formula, the kernel
	expansion \eqref{eq:palm-kernel}, and $\mathbb E\eta_j=1$,
	\[
	\mathbb E_z S_z
	=\int_{\mathbb C}h_z(w)K_n^{z}(w,w)\,d^2w
	=\int_{\mathbb C}h_z(w)K_n(w,w)\,d^2w
	-\int_{\mathbb C}h_z(w)\frac{|K_n(w,z)|^2}{K_n(z,z)}\,d^2w.
	\]
	For the second integral, the projection identity gives
	\[
	\int_{\mathbb C}\frac{|K_n(w,z)|^2}{K_n(z,z)}\,d^2w=1.
	\]
	Since
	\[
	\sup_{w\in\mathbb C}h_z(w)
	=\sup_{w\in\mathbb C}\frac{\mathbf 1_{\{|z-w|\ge d_n/2\}}}{n|z-w|^2}
	=\frac{4}{nd_n^2},
	\]
	we obtain from \eqref{eq:ndn2} that
	\begin{equation}\label{eq:palm-defect}
		0\le
		\int_{\mathbb C}h_z(w)\frac{|K_n(w,z)|^2}{K_n(z,z)}\,d^2w
		\le\frac{4}{nd_n^2}
		\longrightarrow0.
	\end{equation}
	
	It remains to compare the integral against $K_n(w,w)$ with the disk integral.
	Since both $\mathbb C$ and $\mathbb D$ are rotationally invariant, we may assume
	without loss of generality that $z$ lies on the positive real axis; this remains
	in force for the rest of the proof. Writing $x=(|z|-a_n)/b_n\in J$, for every
	$w\in\mathbb D$,
	\begin{equation}\label{eq:z-w-lower}
		|z-w|\ge |z|-|w|>1+d_n\Bigl(1+\frac{x}{\gamma_n}\Bigr)-1>\frac{d_n}{2}
	\end{equation}
	for all large $n$, uniformly in $z\in \mathcal W_n(J)$. Hence the indicator in $h_z$ is
	identically $1$ on $\mathbb D$, and substituting the explicit density
	$K_n(w, w)$ gives
	\begin{equation}\label{eq:kernel-disk}
		\begin{aligned}
			&\int_{\mathbb C}h_z(w)K_n(w,w)\,d^2w
			-\frac1\pi\int_{\mathbb D}\frac{d^2w}{|z-w|^2}\\
			=&\frac1\pi\int_{\mathbb C}
			\frac{\mathbf 1_{\{|z-w|\ge d_n/2\}}}{|z-w|^2}
			\biggl(e^{-n|w|^2}\sum_{k=0}^{n-1}\frac{(n|w|^2)^k}{k!}
			-\mathbf 1_{\{|w|\le1\}}\biggr)d^2w\\
			=&\frac1\pi\int_0^\infty\int_{-\pi}^{\pi}
			\frac{\mathbf 1_{\{|z-re^{i\theta}|\ge d_n/2\}}}{|z-re^{i\theta}|^2}\,d\theta\,
			\biggl(e^{-nr^2}\sum_{k=0}^{n-1}\frac{(nr^2)^k}{k!}
			-\mathbf 1_{\{r\le1\}}\biggr)r\,dr.
		\end{aligned}
	\end{equation}
	Taking absolute values and setting
	\begin{equation}\label{eq:I1-I2}
		I_1:=\sup_{r>0}\int_{-\pi}^{\pi}
		\frac{\mathbf 1_{\{|z-re^{i\theta}|\ge d_n/2\}}}{|z-re^{i\theta}|^2}\,d\theta,
		\qquad
		I_2:=\int_0^\infty r\,
		\biggl|e^{-nr^2}\sum_{k=0}^{n-1}\frac{(nr^2)^k}{k!}
		-\mathbf 1_{\{r\le1\}}\biggr|dr,
	\end{equation}
	we see that the modulus of \eqref{eq:kernel-disk} is at most $\frac1\pi I_1I_2$.
	We claim that
	\begin{equation}\label{eq:I1-I2-bounds}
		I_1\lesssim d_n^{-1}
		\qquad\text{and}\qquad
		I_2\lesssim n^{-1/2};
	\end{equation}
	since $\sqrt n\,d_n\sim\frac12\sqrt{\log n}\to\infty$, this implies
	$I_1I_2\to0$ and hence the first supremum in \eqref{eq:two-suprema}.
	
	To bound $I_1$, we use both the restriction imposed by the indicator and the
	angular decay of the integrand. For $r\in[1/2,2]$,
	\[
	|z-re^{i\theta}|^2=(z-r)^2+4zr\sin^2(\theta/2)\gtrsim\theta^2,
	\qquad|\theta|\le\pi,
	\]
	by Jordan's inequality $\sin(\theta/2)\ge\theta/\pi$, since $z\to1$ uniformly in
	$z\in W_n(J)$; together with the indicator, the integrand is then
	$\lesssim\min\{d_n^{-2},\theta^{-2}\}$. For $r\notin[1/2,2]$,
	\[
	|z-re^{i\theta}|\ge|z-r|\ge\tfrac14
	\]
	for all large $n$, so the angular integral is $O(1)$. Therefore
	\begin{equation}\label{eq:I1-bound}
		I_1\lesssim
		\int_{-\pi}^{\pi}\min\{d_n^{-2},\theta^{-2}\}\,d\theta+O(1)
		\lesssim\int_0^{d_n}d_n^{-2}\,d\theta+\int_{d_n}^{\pi}\theta^{-2}\,d\theta
		\lesssim d_n^{-1}.
	\end{equation}
	
	We now turn to $I_2$. Let $\Gamma_n$ be a Gamma random variable with shape
	parameter $n$ and rate parameter $1$, so that
	$\mathbb E\Gamma_n=\operatorname{Var}(\Gamma_n)=n$. By the Poisson--Gamma
	identity
	\[
	e^{-nr^2}\sum_{k=0}^{n-1}\frac{(nr^2)^k}{k!}=\mathbb P(\Gamma_n>nr^2),
	\]
	splitting the integral at $r=1$ gives
	\[
	I_2=\int_0^1 r\,\mathbb P(\Gamma_n\le nr^2)\,dr
	+\int_1^\infty r\,\mathbb P(\Gamma_n>nr^2)\,dr.
	\]
	For every $t\ge0$, the pointwise identities
	\[
	\int_0^1 r\,\mathbf 1_{\{t\le nr^2\}}\,dr
	=\frac12\Bigl(1-\frac tn\Bigr)_+,
	\qquad
	\int_1^\infty r\,\mathbf 1_{\{t>nr^2\}}\,dr
	=\frac12\Bigl(\frac tn-1\Bigr)_+
	\]
	hold, so Tonelli's theorem yields
	\begin{equation}\label{eq:I2-L1}
		I_2
		=\frac12\,\mathbb E\biggl[\Bigl(1-\frac{\Gamma_n}{n}\Bigr)_+
		+\Bigl(\frac{\Gamma_n}{n}-1\Bigr)_+\biggr]
		=\frac12\,\mathbb E\Bigl|\frac{\Gamma_n}{n}-1\Bigr|.
	\end{equation}
	By the Cauchy--Schwarz inequality,
	\begin{equation}\label{eq:I2-bound}
		I_2
		\le\frac12\biggl(\mathbb E\Bigl(\frac{\Gamma_n}{n}-1\Bigr)^2\biggr)^{1/2}
		=\frac12\sqrt{\frac{\operatorname{Var}(\Gamma_n)}{n^2}}
		=\frac{1}{2\sqrt n}.
	\end{equation}
	Combining \eqref{eq:palm-defect}, \eqref{eq:kernel-disk}, \eqref{eq:I1-I2-bounds},
	\eqref{eq:I1-bound} and \eqref{eq:I2-bound} proves the first supremum in
	\eqref{eq:two-suprema}.
	
	\emph{The second supremum.} Recall that $z>1$ lies on the positive real axis.
	Using
	\[
	\int_{-\pi}^{\pi}\frac{d\theta}{z^2+r^2-2zr\cos\theta}
	=\frac{2\pi}{z^2-r^2},
	\qquad 0\le r\le1,
	\]
	we obtain
	\[
	\frac1\pi\int_{\mathbb D}\frac{d^2w}{|z-w|^2}
	=2\int_0^1\frac{r\,dr}{z^2-r^2}
	=\log\frac{z^2}{z^2-1}.
	\]
	Since $\kappa_n^{-1}=2d_n$,
	\[
	\log\frac{z^2}{z^2-1}-\log\kappa_n
	=\log\frac{2d_nz^2}{(z-1)(z+1)}.
	\]
	Uniformly for $z\in \mathcal W_n(J)$,
	\[
	\frac{d_n}{z-1}
	=\Bigl(1+\frac{x}{\gamma_n}\Bigr)^{-1}\longrightarrow1,
	\qquad
	\frac{2z^2}{z+1}\longrightarrow1,
	\]
	and hence
	\[
	\sup_{z\in \mathcal W_n(J)}
	\left|
	\frac1\pi\int_{\mathbb D}\frac{d^2w}{|z-w|^2}-\frac12\log\frac{n}{\gamma_n}
	\right|
	=\sup_{z\in \mathcal W_n(J)}
	\left|\log\frac{2d_nz^2}{(z-1)(z+1)}\right|
	\longrightarrow0.
	\]
	Combining the two suprema in \eqref{eq:two-suprema} completes the proof.
\end{proof}

\section{SDE for the rescaled radial dynamics}
\label{app:SDE}

This appendix contains the derivation of the SDE satisfied by
the rescaled radial processes~$\xi_{k, n}$.  The computation is
straightforward but lengthy; we include the details for completeness.

\begin{proof}
We first derive the dynamics of the radii
$\rho_k(t)=|\lambda_k(t)|$.
Write
\[
\lambda_k=x_k+iy_k,
\qquad
Z_k=U_k+iV_k.
\]
Taking $k=j$ in \eqref{eq:eig-bracket} gives
\[
d\langle Z_k,\overline{Z_k}\rangle_t
=
\frac{O_{kk}(t)}{n}\,dt,
\qquad
d\langle Z_k, Z_k\rangle_t=0.
\]
Since
$d\langle Z_k,\overline{Z_k}\rangle_t
=
d\langle U_k\rangle_t+d\langle V_k\rangle_t$
and
$d\langle Z_k, Z_k\rangle_t
=
d\langle U_k\rangle_t-d\langle V_k\rangle_t
+2i\,d\langle U_k,V_k\rangle_t$,
this yields
\[
d\langle U_k\rangle_t
=
d\langle V_k\rangle_t
=
\frac{O_{kk}(t)}{2n}\,dt,
\qquad
d\langle U_k,V_k\rangle_t=0.
\]

Substituting $\lambda_k=x_k+iy_k$ and $Z_k=U_k+iV_k$ into
\eqref{eq:eig-SDE} and comparing the real and imaginary parts,
we obtain
\[
dx_k=dU_k-\frac12x_k\,dt,
\qquad
dy_k=dV_k-\frac12y_k\,dt.
\]

It remains to apply the two-dimensional It\^o formula to
\[
f(x, y)=\sqrt{x^2+y^2}.
\]
Writing $\rho=\sqrt{x^2+y^2}$, we have
\[
f_x=\frac{x}{\rho},
\qquad
f_y=\frac{y}{\rho},
\]
and
\[
f_{xx}=\frac{y^2}{\rho^3},
\qquad
f_{yy}=\frac{x^2}{\rho^3},
\qquad
f_{xy}=-\frac{xy}{\rho^3}.
\]
Since the drift parts of $dx_k$ and $dy_k$ are of finite
variation, the brackets of $(x_k, y_k)$ coincide with those of
$(U_k, V_k)$; in particular
$d\langle x_k,y_k\rangle_t=d\langle U_k,V_k\rangle_t=0$ by the
above, so the cross term in the It\^o formula drops out.
Therefore
\[
\begin{aligned}
d\rho_k(t)
&=
f_x\,dx_k+f_y\,dy_k
+\frac12\Bigl(
f_{xx}\,d\langle x_k\rangle_t
+f_{yy}\,d\langle y_k\rangle_t
\Bigr)
\\
&=
\frac{x_k}{\rho_k}\,dU_k
+
\frac{y_k}{\rho_k}\,dV_k
-\frac12\rho_k\,dt+
\frac12
\biggl(
\frac{y_k^2}{\rho_k^3}\,d\langle U_k\rangle_t
+
\frac{x_k^2}{\rho_k^3}\,d\langle V_k\rangle_t
\biggr),
\end{aligned}
\]
where we used $x_k^2+y_k^2=\rho_k^2$ in the drift term.
Since $d\langle U_k\rangle_t=d\langle V_k\rangle_t
=O_{kk}(t)\,dt/(2n)$, the It\^o correction equals
\[
\frac12\cdot\frac{x_k^2+y_k^2}{\rho_k^3}\cdot\frac{O_{kk}(t)}{2n}\,dt
=
\frac{O_{kk}(t)}
{4n\rho_k(t)}\,dt,
\]
and the martingale part satisfies
\[
\frac{x_k}{\rho_k}\,dU_k
+
\frac{y_k}{\rho_k}\,dV_k
=
\operatorname{Re}
\biggl(
\frac{\overline{\lambda_k}}{\rho_k}\,dZ_k
\biggr)
=
dH_k,
\]
because
$\dfrac{\overline{\lambda_k}}{\rho_k}\,dZ_k
=
\dfrac{x_k-i y_k}{\rho_k}\bigl(dU_k+i\,dV_k\bigr)$
has real part
$\frac{x_k}{\rho_k}dU_k+\frac{y_k}{\rho_k}dV_k$.
Combining the two parts, we conclude that
\begin{equation}\label{eq:radial-SDE}
d\rho_k(t)
=
dH_k(t)
+
\biggl(
-\frac12\rho_k(t)
+
\frac{O_{kk}(t)}
{4n\rho_k(t)}
\biggr)\,dt.
\end{equation}

To compute the quadratic covariation, set
$c_k(t)=\frac{\lambda_k(t)}{\rho_k(t)}.$
Then
\[
dH_k
=
\frac12
\bigl(
\overline{c_k}\,dZ_k
+
c_k\,d\overline{Z_k}
\bigr).
\]
Using \eqref{eq:eig-bracket} and
$d\langle Z_k, Z_j\rangle_t=0$, we obtain
\begin{equation}\label{eq:radial-bracket}
    d\langle H_k,H_j\rangle_t
=
\frac1{2n}
\operatorname{Re}
\bigl(
\overline{c_k(t)}c_j(t)O_{kj}(t)
\bigr)\,dt=
\frac1{2n}
\operatorname{Re}
\biggl(
\frac{\overline{\lambda_k(t)}\lambda_j(t)}
{\rho_k(t)\rho_j(t)}
O_{kj}(t)
\biggr)\,dt.
\end{equation}
When $k=j$, we have
\begin{equation}\label{eq:radial-diagonal-bracket}
d\langle H_k\rangle_t
=
\frac{O_{kk}(t)}{2n}\,dt.
\end{equation}

It remains to rescale. Recall that
\[
b_n=\frac1{2\omega_n},
\qquad
\omega_n\kappa_n=n,\]
whence 
\[
\frac1{b_n\omega_n}=2,
\qquad
\frac{b_n^{-2}}{2n\omega_n}
=
\frac2{\kappa_n}.
\]
Applying the time change $t=s/\omega_n$ to \eqref{eq:radial-SDE} and
dividing by $b_n$, we obtain
\[
\begin{aligned}
d\xi_{k,n}(s)
&=
dH_{k,n}(s)
+
\frac1{b_n\omega_n}
\biggl(
-\frac12r_k(s)
+
\frac{O_{kk}(s/\omega_n)}
{4nr_k(s)}
\biggr)\,ds
\\
&=
dH_{k,n}(s)
+
\biggl(
-r_k(s)
+
\frac{O_{kk}(s/\omega_n)}
{2nr_k(s)}
\biggr)\,ds,
\end{aligned}
\]
which proves (i).

Similarly, the time change $t=s/\omega_n$, that is, $dt=ds/\omega_n$, applied
to \eqref{eq:radial-diagonal-bracket} gives
\[
d\langle H_{k,n}\rangle_s
=
b_n^{-2}\,\frac{O_{kk}(s/\omega_n)}{2n}\,\frac{ds}{\omega_n}
=
\frac{b_n^{-2}}{\omega_n}\,
\frac{O_{kk}(s/\omega_n)}{2n}\,ds
=
\frac{2O_{kk}(s/\omega_n)}{\kappa_n}\,ds,
\]
where the last equality uses $b_n^{-2}=4\omega_n^2$ and
$\omega_n\kappa_n=n$.
For $k\ne j$, \eqref{eq:radial-bracket} with
$|\operatorname{Re}(z)|\le|z|$ and $|\overline{c_k}\,c_j|=1$ gives
\[
|d\langle H_{k, n},H_{j,n}\rangle_s|
\le
\frac{b_n^{-2}}{2n\omega_n}
|O_{kj}(s/\omega_n)|\,ds
=
\frac{2|O_{kj}(s/\omega_n)|}{\kappa_n}\,ds.
\]
This proves (ii).

Finally, if $\xi_{k, n}(s)\in J$, then
$r_k(s)=a_n+b_n\xi_{k,n}(s)$. Since $J$ is bounded,
$a_n\to1$ and $b_n\to0$,
\[
\sup_{u\in J}|a_n+b_nu-1|
\le
|a_n-1|
+
b_n\sup_{u\in J}|u|
\longrightarrow0.
\]
Thus $r_k(s)\to1$ uniformly while $\xi_{k,n}(s)\in J$,
and in particular $r_k(s)\ge1/2$ for all sufficiently large $n$.
This proves (iii).
\end{proof}

\section{A maximal inequality for continuous martingales and the proof of Lemma~\ref{lem:UE}}
\label{app:maximal}

This appendix first establishes a maximal inequality for
continuous martingales, which is needed in
Subsection~\ref{subsec:uniform-entrance}, and then proves
Lemma~\ref{lem:UE}.

\begin{lem}\label{lem:maximal-bracket}
	Let $N$ be a continuous martingale with $N_0=0$, and let $T>0$.
	If $\langle N\rangle_T\le v$ for some deterministic $v>0$, then
	for every $a>0$,
	\begin{equation}\label{eq:maximal-bracket}
		\mathbb P(\sup_{0\le t\le T}|N_t|\ge a)
		\le
		\frac{8}{a^2}
		\exp\left(-\frac{a^2}{8v}\right)
		\mathbb E\langle N\rangle_T.
	\end{equation}
\end{lem}

\begin{proof}
We split the argument at the first time $|N_t|$ reaches $a/2$,
as in the first-passage argument of
Kikuchi~\cite[pp.~55--56, inequality~$(3')$]{Kikuchi1989}.
A second-moment estimate bounds the probability of reaching $a/2$
by time $T$. Conditional on this first passage, an exponential
martingale estimate bounds the probability of a further displacement
of at least $a/2$ before time $T$. Combining the two estimates gives
\eqref{eq:maximal-bracket}.
	
	\medskip
	\noindent\emph{Step 1. A second-moment bound for the first stage.}
	Define the stopping time
	\[
	\tau=\inf\{t\in[0,T]:|N_t|\ge a/2\},
	\qquad \inf\varnothing=T.
	\]
	Because $N$ is continuous, if $\tau\le T$ then $|N_\tau|=a/2$ exactly,
	and if $\tau>T$ then $|N_t|<a/2$ for all $t\le T$.
	Consequently, on the event $\{\tau\le T\}$ we have $N_\tau^2=a^2/4$,
	while on $\{\tau>T\}$ we have $N_{T\wedge\tau}^2=N_T^2\ge 0$.
	Therefore
	\[
	N_{T\wedge\tau}^2\ge\frac{a^2}{4}\mathbf 1_{\{\tau\le T\}}.
	\]
	Taking expectations yields the left-hand inequality of
	\begin{equation}\label{eq:first-stage}
		\frac{a^2}{4}\,\mathbb P(\tau\le T)
		\le
		\mathbb E\bigl[N_{T\wedge\tau}^2\bigr]
		\le
		\mathbb E\langle N\rangle_T.
	\end{equation}
	For the right-hand inequality, recall that $N$ is a continuous
	square-integrable martingale, so $N_t^2-\langle N\rangle_t$ is a
	martingale.  Since $T\wedge\tau$ is a bounded stopping time,
	the optional stopping theorem gives
	$\mathbb E[N_{T\wedge\tau}^2-\langle N\rangle_{T\wedge\tau}]=0$.
	Since the bracket process is non-decreasing,
	$\langle N\rangle_{T\wedge\tau}\le\langle N\rangle_T$,
	and the right-hand inequality of \eqref{eq:first-stage} follows.
	
	\medskip
	\noindent\emph{Step 2. An exponential bound for the second stage.}
	Fix $\theta>0$ and consider the process
	\[
	w_t
	=\exp\!
	\left\{
	\theta\bigl(N_t-N_\tau\bigr)
	-\frac{\theta^2}{2}\bigl(\langle N\rangle_t-\langle N\rangle_\tau\bigr)
	\right\},
	\qquad t\ge\tau.
	\]
	By Itô's formula,
	$dw_t=\theta w_t\,dN_t$, so $w$ is a local martingale after $\tau$.
	Since $\langle N\rangle_t-\langle N\rangle_\tau\le v$
	and $w_\tau=1$, standard integrability conditions
	(the boundedness of the bracket) ensure that $w$ is a genuine
	martingale on $[\tau,T]$.
	
	Define the stopping time
	\[
	\sigma=\inf\{t\in[\tau,T]:N_t-N_\tau\ge a/2\},
	\qquad \inf\varnothing=\infty.
	\]
	On $\{\sigma\le T\}$ we have $N_\sigma-N_\tau=a/2$ and
	$\langle N\rangle_\sigma-\langle N\rangle_\tau\le v$,
	hence
	\[
	w_\sigma
	\ge
	\exp\!
	\left(
	\frac{\theta a}{2}-\frac{\theta^2 v}{2}
	\right).
	\]
	Applying the optional stopping theorem to the bounded stopping time
	$\sigma\wedge T$ and using $w_\tau=1$ gives
	$\mathbb E[w_{\sigma\wedge T}\mid\mathcal F_\tau]=1$.
	Split the expectation in
	$\mathbb E[w_{\sigma\wedge T}\mid\mathcal F_\tau]=1$ over
	$\{\sigma\le T\}$ and its complement.  The contribution of
	$\{\sigma>T\}$ is nonnegative since $w\ge0$ everywhere; on
	$\{\sigma\le T\}$ we have $\sigma\wedge T=\sigma$, so the lower
	bound on $w_\sigma$ above applies.  Hence
	\[
	1
	\ge
	\mathbb E\bigl[w_{\sigma}\mathbf 1_{\{\sigma\le T\}}
	\,\big|\,\mathcal F_\tau\bigr]
	\ge
	e^{\theta a/2-\theta^2 v/2}\,
	\mathbb P(\sigma\le T\mid\mathcal F_\tau),
	\]
	and dividing by the constant factor gives
	\[
	\mathbb P(\sigma\le T\mid\mathcal F_\tau)
	\le
	\exp\!
	\left(-\frac{\theta a}{2}+\frac{\theta^2 v}{2}\right).
	\]
	The event $\{\sigma\le T\}$ is exactly
	$\{\sup_{\tau\le t\le T}(N_t-N_\tau)\ge a/2\}$.
	The right-hand side is minimized at $\theta=a/(2v)$, yielding
	\[
	\mathbb P\!
	\left(
	\sup_{\tau\le t\le T}(N_t-N_\tau)\ge\frac a2
	\;\middle|\;
	\mathcal F_\tau
	\right)
	\le
	\exp\!
	\left(-\frac{a^2}{8v}\right).
	\]
	The same argument applied to $-N$ (which has the same bracket and
	is again a continuous martingale) gives the symmetric bound for the
	decreasing direction:
	\[
	\mathbb P
	(
	\sup_{\tau\le t\le T}(N_\tau-N_t)\ge\frac a2
	\;
	\mathcal F_\tau
	)
	\le
	\exp
	(-\frac{a^2}{8v}).
	\]
	We obtain
	\begin{equation}\label{eq:second-stage}
		\mathbb P\!
		(
		\sup_{\tau\le t\le T}|N_t-N_\tau|\ge\frac a2
		\;|\;
		\mathcal F_\tau
		)
		\le
		2\exp\!
		\left(-\frac{a^2}{8v}\right).
	\end{equation}
	
	\medskip
	\noindent\emph{Step 3. Combination.}
	We claim the inclusion
	\begin{equation}\label{eq:decomposition}
		\{\sup_{0\le t\le T}|N_t|\ge a\}
		\subset
		\{\tau\le T\}
		\cap
		\{\sup_{\tau\le t\le T}|N_t-N_\tau|\ge\frac a2\}.
	\end{equation}
	Indeed, if $\sup_{t\le T}|N_t|\ge a$ then the first passage to
	level $a/2$ must occur before time $T$, so $\tau\le T$; and once
	$|N_\tau|=a/2$, reaching absolute value $a$ at a later time requires
	a further increment of at least $a/2$ in absolute value.
	
	Taking probabilities in \eqref{eq:decomposition} and conditioning on
	$\mathcal F_\tau$, we have by the tower property of conditional
	expectation
	\[
	\mathbb P\!
	(
	\sup_{0\le t\le T}|N_t|\ge a
	)
	\le
	\mathbb E\!
	[
	\mathbf 1_{\{\tau\le T\}}
	\,\mathbb P
	(
	\sup_{\tau\le t\le T}|N_t-N_\tau|\ge\frac a2
	|\;
	\mathcal F_\tau
	)
	].
	\]
	Substituting the conditional bound \eqref{eq:second-stage}, whose right-hand side is a
	deterministic constant, gives
	\[
	\mathbb P
	(
	\sup_{0\le t\le T}|N_t|\ge a
	)
	\le
	2\exp\!
	\left(-\frac{a^2}{8v}\right)
	\mathbb P(\tau\le T).
	\]
	Finally, substituting the first-stage bound $\mathbb P(\tau\le T)
	\le(4/a^2)\,\mathbb E\langle N\rangle_T$ from \eqref{eq:first-stage}, we obtain
	\[
	\mathbb P(
	\sup_{0\le t\le T}|N_t|\ge a
	)
	\le
	\frac{8}{a^2}
	\exp\!
	\left(-\frac{a^2}{8v}\right)
	\mathbb E\langle N\rangle_T,
	\]
	which is \eqref{eq:maximal-bracket}.
\end{proof}

We now turn to the proof of the uniform-entrance lemma
stated in Subsection~\ref{subsec:uniform-entrance}.  We
repeatedly use \eqref{eq:timeL1} below.

\begin{proof}[Proof of Lemma~\ref{lem:UE}]
	In this proof, we label the initial eigenvalues uniformly at
	random, independently of the matrix process, rather than ordering
	them by modulus, and follow these labels continuously along the
	trajectories. Conditional on the matrix path, transporting the
	labels to the terminal time preserves their uniform distribution.
	Thus, by reversibility of the matrix OU process, the labeled
	eigenvalue trajectories, together with their diagonal overlaps,
	are invariant in law under time reversal. All events and sums
	below are invariant under relabeling.
	
	Assume $h+a>2$. Choose a smooth function $\chi$ such that
	\[
	0\le\chi\le1,\qquad
	\operatorname{supp}\chi\subset(-a,h),\qquad
	\chi=1\quad\text{on }[-a+1,h-1],
	\]
	and define
	\[
	f(x)=\int_{-\infty}^x\chi(u)\,du,
	\qquad
	D=\int_{-a}^h\chi(u)\,du.
	\]
	Thus $f=0$ on $(-\infty,-a]$, $f=D$ on $[h,\infty)$,
	$0\le f'\le1$, and $D\ge h+a-2$.
	
	If a particle satisfies $\xi_{k,n}(0)<-a$ and
	$\sup_{0\le t\le T}\xi_{k,n}(t)>h$, then
	\[
	\sup_{0\le t\le T}
	\bigl[f(\xi_{k,n}(t))-f(\xi_{k,n}(0))\bigr]=D,
	\]
	since $f(\xi_{k,n}(0))=0$, $f=D$ on $[h,\infty)$,
	and $0\le f\le D$. It therefore suffices to show that
	\begin{equation}\label{show}
		\lim_{a\to\infty}\varlimsup_{n\to\infty} 
		\mathbb P(
		\exists k:\ 
		\sup_{0\le t\le T}
		\bigl[f(\xi_{k,n}(t))-f(\xi_{k,n}(0))\bigr]\ge D
		)=0.
	\end{equation}
	To estimate this probability,
	we use reversibility to express the increment of $f$
	through forward and backward martingales, with the
	drift terms canceling. A martingale maximal inequality,
	combined with control of the total expected quadratic
	variation, then bounds the probability that any particle
	produces an increment of size $D$.
	
	\noindent\emph{Step 1: forward decomposition.}
	Itô's formula and Lemma \ref{lem:eigenvalue-dynamics} give
	\begin{equation}\label{eq:UE-forward}
		f(\xi_{k,n}(t))-f(\xi_{k,n}(0))
		=
		Y_{k,n}(t)+\int_0^t Q_{k,n}(s)\,ds,
	\end{equation}
	where
	\begin{equation}\label{eq:UE-martingale-def}
		Y_{k,n}(t)
		=
		\int_0^t f'(\xi_{k,n}(s))\,dH_{k,n}(s)
	\end{equation}
	and
	\[
	\begin{aligned}
		Q_{k,n}(s)
		={}&
		f'(\xi_{k,n}(s))
		\big(
		-r_{k,n}(s)
		+\frac{O_{kk}(s/\omega_n)}{2nr_{k,n}(s)}
		\big)+
		f''(\xi_{k,n}(s))
		\frac{O_{kk}(s/\omega_n)}{\kappa_n}.
	\end{aligned}
	\]
	
	Since $f'=\chi$ and $f''=\chi'$ are supported in $[a,h]$,
	the terms in It\^o's formula that involve the radial drift or
	quadratic variation vanish unless
	$\xi_{i,n}(t)\in[-a,h]$. On this set,
	\[
	2\ge a_n+b_nh\geq r_{k,n}(t)=a_n+b_n\xi_{k,n}(t)
	\ge a_n-b_na\ge \frac12
	\]
	for all sufficiently large $n$, because $a$ is fixed and
	$b_n\to0$. Thus the factor $1/r_{i,n}(t)$ in the radial SDE
	is bounded wherever it contributes to It\^o's formula.
	
	In particular, by \eqref{eq:scaled-radial-bracket}, we have
	\begin{equation}\label{eq:UE-bracket}
		\langle Y_{k,n}\rangle_t
		=
		2\int_0^t f'(\xi_{k, n}(s))^2
		\frac{O_{kk}(s/\omega_n)}{\kappa_n}\,ds.
	\end{equation}
	Let $J_2=(-a,h).$
	Since $|f'|\le 1$ and $\operatorname{supp}f'\subset J_2$,
	\begin{equation}\label{upEY}
		\begin{aligned}
			\sum_{k=1}^n\mathbb E\langle Y_{k,n}\rangle_T
			&\le
			2\mathbb E\int_0^T
			\sum_{\xi_{k,n}(s)\in J_2}
			\frac{O_{kk}(s/\omega_n)}{\kappa_n}\,ds\\
			&\le
			2T\,\mathbb E N_n(J_2)
			+
			2\mathbb E\int_0^T
			\sum_{\xi_{k,n}(s)\in J_2}
			\left|
			\frac{O_{kk}(s/\omega_n)}{\kappa_n}-1
			\right|ds.
		\end{aligned}
	\end{equation}
	The second term tends to zero by \eqref{eq:timeL1},
	and $\sup_n\mathbb E N_n(J_2)<\infty$ by
	Lemma~\ref{lem:static}(ii), so the left-hand side is bounded
	uniformly in $n$; in particular
	$\mathbb E\langle Y_{k,n}\rangle_T<\infty$.
	If $(\tau_k)$ is a localizing sequence for $Y_{k, n}$, then
	\[
	\mathbb E\bigl[Y_{k,n}(T\wedge\tau_k)^2\bigr]
	=
	\mathbb E\langle Y_{k,n}\rangle_{T\wedge\tau_k}
	\le
	\mathbb E\langle Y_{k,n}\rangle_T.
	\]
	Thus $(Y_{k, n}(T\wedge\tau_k))_k$ is bounded in $L^2$, and
	localization yields that $Y_{k, n}$ is a square-integrable
	martingale with
	\[
	\mathbb E Y_{k,n}(T)^2
	=
	\mathbb E\langle Y_{k,n}\rangle_T.
	\]

Moreover, Lemma~\ref{lem:static}(ii) gives
\[
\mathbb E N_n(J_2)
\longrightarrow \int_{-a}^{h} e^{-u}\,du
= e^a-e^{-h}.
\]
Hence, by \eqref{upEY}, we have
\begin{equation}\label{eq:UE-total-bracket}
	\limsup_{n\to\infty}
	\sum_{k=1}^n \mathbb E\langle Y_{k,n}\rangle_T
	\le 2T(e^a-e^{-h}).
\end{equation}
	
	The definition of $Q_{k,n}$ gives
	\[
	\begin{aligned}
		|Q_{k,n}(s)|
		&\le
		\mathbf 1_{\{\xi_{k,n}(s)\in J_2\}}
		\left[
		\|f'\|_\infty
		\left(r_{k,n}(s)
		+\frac{O_{kk}(s/\omega_n)}{2n r_{k,n}(s)}\right)
		+\|f''\|_\infty\frac{O_{kk}(s/\omega_n)}{\kappa_n}
		\right]\\
		&\lesssim
		\mathbf 1_{\{\xi_{k,n}(s)\in J_2\}}
		\left(1+\frac{O_{kk}(s/\omega_n)}{\kappa_n}\right).
	\end{aligned}
	\]
	Indeed,
	\[
	\frac{O_{kk}(s/\omega_n)}{2n r_{k,n}(s)}
	=
	\frac{\kappa_n}{2n r_{k,n}(s)}
	\frac{O_{kk}(s/\omega_n)}{\kappa_n}=\frac{1}{2\sqrt{n\gamma_n} r_{k,n}(s)}
	\frac{O_{kk}(s/\omega_n)}{\kappa_n}\ll \frac{O_{kk}(s/\omega_n)}{\kappa_n}.
	\]
	Consequently, by Lemma \ref{lem:static} and \eqref{eq:timeL1}, we have
	\[
	\begin{aligned}
		\sum_{k=1}^n\mathbb E\int_0^T|Q_{k,n}(s)|\,ds
		&\lesssim
		\mathbb E\int_0^T
		\sum_{\xi_{k,n}(s)\in J_2}
		\left(1+\frac{O_{kk}(s/\omega_n)}{\kappa_n}\right)ds\\
		&\le
		2T\,\mathbb EN_n(J_2)
		+
		\mathbb E\int_0^T
		\sum_{\xi_{k,n}(s)\in J_2}
		\left|
		\frac{O_{kk}(s/\omega_n)}{\kappa_n}-1
		\right|ds
		<\infty.
	\end{aligned}
	\]
	
	Thus the drift integral in It\^o's formula is integrable, so
	the forward and reversed decompositions are well defined and
	their drift terms can be compared and canceled.
	
	\noindent\emph{Step 2: Time reversal and drift cancellation.}
	Define the reversed path
	\[
	\widehat\xi_{k,n}(s)=\xi_{k,n}(T-s),
	\qquad 0\le s\le T.
	\]
	By stationarity and reversibility, the reversed labeled
	process has the same law as the forward process; in particular,
	it solves the same eigenvalue SDE in the reversed filtration
	$(\mathcal F_{T-s})_{0\le s\le T}$, so It\^o's formula applies
	to $f(\widehat\xi_{k, n})$ pathwise, with drift density
	$Q_{k,n}(T-\,\cdot\,)$.  Let $\widehat Y_{k,n}$ denote its
	martingale part; its bracket satisfies
	$\langle\widehat Y_{k,n}\rangle_T=\langle Y_{k,n}\rangle_T$
	by the change of variable $r=T-s$.  Then
	\[
	f(\xi_{k,n}(T-s))-f(\xi_{k,n}(T))
	=
	\widehat Y_{k,n}(s)
	+\int_0^s Q_{k,n}(T-r)\,dr.
	\]
	Evaluating at $s=T$ and $s=T-t$, and subtracting, yields
	\begin{equation}\label{eq:UE-backward}
		f(\xi_{k,n}(0))-f(\xi_{k,n}(t))
		=
		\widehat Y_{k,n}(T)-\widehat Y_{k,n}(T-t)
		+\int_0^t Q_{k,n}(r)\,dr.
	\end{equation}
	Comparing \eqref{eq:UE-backward} with the forward decomposition
	\eqref{eq:UE-forward}, the drift terms cancel. Hence
	\begin{equation}\label{eq:UE-forward-backward}
		f(\xi_{k,n}(t))-f(\xi_{k,n}(0))
		=
		\frac12Y_{k,n}(t)
		-\frac12\bigl(
		\widehat Y_{k,n}(T)-\widehat Y_{k,n}(T-t)
		\bigr).
	\end{equation}
	This representation reduces the path increment of $f$ to
	forward and reversed martingale increments.
	
	\medskip
	\noindent\emph{Step 3: stopping and the union bound.}
	Set $v=2(T+1)$ and define
	\[
	\tau_{k,n}^v
	=
	\inf\{t\ge0:\langle Y_{k,n}\rangle_t\ge v\},
	\qquad
	\widehat\tau_{k,n}^v
	=
	\inf\{t\ge0:\langle\widehat Y_{k,n}\rangle_t\ge v\}.
	\]
	Let
	\[
	Y_{k,n}^v(t)=Y_{k,n}(t\wedge\tau_{k,n}^v),
	\qquad
	\widehat Y_{k,n}^v(t)
	=\widehat Y_{k,n}(t\wedge\widehat\tau_{k,n}^v).
	\]
	By \eqref{eq:UE-bracket},
	$|f'|\le1$, and $\operatorname{supp}f'\subset J_2$,
	\[
	\begin{aligned}
		\max_{1\le k\le n}\langle Y_{k,n}\rangle_T
		&=
		2\max_{1\le k\le n}\int_0^T
		f'(\xi_{k,n}(s))^2
		\biggl[1+
		\biggl(\frac{O_{kk}(s/\omega_n)}{\kappa_n}-1\biggr)\biggr]\,ds\\
		&\le
		2T+
		2\max_{1\le k\le n}\int_0^T
		\mathbf 1_{\{\xi_{k,n}(s)\in J_2\}}
		\biggl|\frac{O_{kk}(s/\omega_n)}{\kappa_n}-1\biggr|\,ds\\
		&\le
		2T+
		2\int_0^T\sum_{j:\,\xi_{j,n}(s)\in J_2}
		\biggl|\frac{O_{jj}(s/\omega_n)}{\kappa_n}-1\biggr|\,ds.
	\end{aligned}
	\]
	Since $v=2T+2$, the preceding bracket bound and Markov's
	inequality give
	\begin{equation}\label{maxYv}
		\aligned 
		\mathbb P(
		\max_{1\le k\le n}\langle Y_{k,n}\rangle_T\ge v
		)
		&\le
		\mathbb P\!\left(
		\int_0^T\sum_{\xi_{j,n}(s)\in J_2}
		\biggl|\frac{O_{jj}(s/\omega_n)}{\kappa_n}-1\biggr|\,ds
		\ge 1
		\right)\\
		&\le
		\mathbb E\int_0^T\sum_{\xi_{j,n}(s)\in J_2}
		\biggl|\frac{O_{jj}(s/\omega_n)}{\kappa_n}-1\biggr|\,ds
		=o(1),
		\endaligned
	\end{equation}
	where the last step follows from \eqref{eq:timeL1}.
	On the event that no stopping occurs by time $T$, we have
	$\tau_{k, n}^v>T$ and $\widehat\tau_{k,n}^v>T$ for every $k$.
	Hence, for every $s\in[0,T]$,
	\[
	Y_{k,n}^v(s)=Y_{k,n}(s\wedge\tau_{k,n}^v)=Y_{k,n}(s),
	\qquad
	\widehat Y_{k,n}^v(s)
	=\widehat Y_{k,n}(s\wedge\widehat\tau_{k,n}^v)
	=\widehat Y_{k,n}(s).
	\]
	Substituting these identities into \eqref{eq:UE-forward-backward}
	and applying the triangle inequality gives
	\begin{equation}\label{fsupy}
		\begin{aligned}
			\bigl|f(\xi_{k,n}(t))-f(\xi_{k,n}(0))\bigr|
			&=\tfrac12\Bigl|
			Y_{k,n}^v(t)
			-\bigl(\widehat Y_{k,n}^v(T)-\widehat Y_{k,n}^v(T-t)\bigr)
			\Bigr|\\
			&\le \tfrac12|Y_{k,n}^v(t)|
			+\tfrac12\bigl|\widehat Y_{k,n}^v(T)-\widehat Y_{k,n}^v(T-t)\bigr|\\
			&\le \tfrac12\sup_{0\le s\le T}|Y_{k,n}^v(s)|
			+\sup_{0\le s\le T}|\widehat Y_{k,n}^v(s)|.
		\end{aligned}
	\end{equation}
	We note the union bound
	\begin{align*}
		&\quad \mathbb P\Bigl(
		\exists k:\ 
		\sup_{0\le t\le T}
		\bigl[f(\xi_{k,n}(t))-f(\xi_{k,n}(0))\bigr]\ge D
		\Bigr)\\
		&
		\le{}
		\mathbb P\Bigl(
		\max_{1\le k\le n}\langle Y_{k, n}\rangle_T\ge v
		\Bigr)+\sum_{k=1}^{n}\mathbb P\Bigl(
		\sup_{0\le t\le T}
		\bigl[f(\xi_{k,n}(t))-f(\xi_{k,n}(0))\bigr]\ge D,\ 
		\langle Y_{k,n}\rangle_T\le v
		\Bigr).
	\end{align*}
	On the event $\{\langle Y_{k, n}\rangle_T\le v\}$ we also have
	$\langle\widehat Y_{k,n}\rangle_T\le v$ (the forward and reverse
	terminal brackets agree), so $Y_{k,n}^v=Y_{k,n}$ and
	$\widehat Y_{k,n}^v=\widehat Y_{k,n}$ on $[0,T]$; from
	\eqref{fsupy}, if the event in the second probability term is
	to hold, then at least one of
	$\sup_{0\le s\le T}|Y_{k,n}^v(s)|$ and
	$\sup_{0\le s\le T}|\widehat Y_{k,n}^v(s)|$ must exceed $D/2$.
	Hence
	\begin{align*}
		&\quad\mathbb P\Bigl(
		\exists k:\ 
		\sup_{0\le t\le T}
		\bigl[f(\xi_{k,n}(t))-f(\xi_{k,n}(0))\bigr]\ge D
		\Bigr)\\
		&\le 
		\mathbb P\Bigl(
		\max_{1\le k\le n}\langle Y_{k,n}\rangle_T\ge v
		\Bigr)+\sum_{k=1}^{n}\biggl(
		\mathbb P\Bigl(\sup_{0\le s\le T}|Y_{k,n}^v(s)|\ge \frac{D}{2}\Bigr)
		+\mathbb P\Bigl(\sup_{0\le s\le T}|\widehat Y_{k,n}^v(s)|\ge \frac{D}{2}\Bigr)
		\biggr).
	\end{align*}
	Applying
	the maximal inequality of Appendix~\ref{app:maximal} to the stopped martingales
	with threshold $D/2$ and $v=2(T+1)$, we obtain
	\[
	\begin{aligned}
		&
		\quad\sum_{k=1}^{n} (\mathbb P(\sup_{0\le s\le T}|Y_{k,n}^v(s)|\ge \frac{D}{2})+\mathbb P(\sup_{0\le s\le T}|\widehat Y_{k,n}^v(s)|\ge \frac{D}{2}) )
		\\
&		\le  \frac{32}{D^2} e^{-\frac{D^2}{64(T+1)}}
		\sum_{k=1}^n
		\bigl(
		\mathbb E\langle Y_{k,n}\rangle_T
		+\mathbb E\langle\widehat Y_{k,n}\rangle_T
		\bigr),
	\end{aligned}
	\]
	where we also used the monotonicity of the quadratic variation $\langle\widehat Y_{k, n}\rangle_{\widehat\tau_{k, n}^v\wedge T}
	\le \langle\widehat Y_{k, n}\rangle_T.$
	Since the forward and reverse terminal brackets
	agree, the sum is twice the forward bracket sum estimated in
	Step~1. Taking the upper limit as $n\to\infty$, noting that the term in \eqref{maxYv} vanishes in the limit, and using $D\ge h+a-2$, we conclude that 
	\[
	\begin{aligned}
		\varlimsup_{n\to\infty} 
		\mathbb P\left(
		\exists k:\ 
		\sup_{0\le t\le T}
		\bigl[f(\xi_{k,n}(t))-f(\xi_{k,n}(0))\bigr]\ge D
		\right)\le
		\frac{128Te^{a}}{(h+a-2)^2}
		\exp\!\left(-\frac{(h+a-2)^2}{64(T+1)}\right).
	\end{aligned}
	\]
	For fixed $T,h$, the right-hand side tends to zero as
	$a\to\infty$. This proves the lemma.
\end{proof}
\begin{rmk}
	The union bound following \eqref{fsupy} involves the crossing
	probabilities of $n$ forward and $n$ reverse stopped martingales.
	At level $D/2$, the standard exponential maximal inequality bounds
	their sum by
	\[
	4n\exp (-\frac{D^2}{8v}).
	\]
	For fixed $a$, $h$, and $T$, both $D$ and $v$ are independent of $n$,
	so this bound diverges as $n\to\infty$.
	
	Doob's maximal inequality, applied to the square of each stopped
	martingale, bounds its crossing probability by $4/D^2$ times its
	expected terminal quadratic variation. Since the forward and reverse
	terminal quadratic variations agree before stopping,
	\eqref{eq:UE-total-bracket} bounds the limit superior of the sum
	of these probabilities by
	\[
	\frac{16T(e^a-e^{-h})}{D^2}.
	\]
	For fixed $h$ and $T$, this bound grows like $e^a/a^2$ as
	$a\to\infty$, since $a+h-2\le D\le a+h$.
	
	Inequality~\eqref{eq:maximal-bracket} retains both factors needed
	for these successive limits. The expected quadratic variation
	allows us to sum over the particles using \eqref{eq:UE-total-bracket}.
	The additional factor $\exp(-D^2/(64(T+1)))$ then makes the
	resulting bound tend to zero as $a\to\infty$.
\end{rmk}

\end{document}